\documentclass[12pt]{amsart}

\usepackage{amsthm}
\usepackage[english]{babel}
\usepackage{amsmath}
\usepackage{amssymb}
\usepackage[]{hyperref}
\hypersetup{pdfborder={0 0 0}} %
\usepackage{booktabs}
\usepackage{enumerate}
\usepackage[left = 25mm, top = 40mm, bottom = 35mm, right = 25mm]{geometry}
\usepackage{multicol}
\usepackage{bbm}
\usepackage[]{todonotes}
\usepackage{setspace}
\usepackage{mathtools}
\usepackage{url}
\usepackage{xcolor}
    \usepackage{wasysym}
\usepackage{etoolbox}
\usepackage{makecell}
\newcount\EPPAMarkerMode
\newif\ifEPPAAuditMarks
\EPPAAuditMarksfalse

\newcommand{\EPPALeanSHA}{a5fbf1b226c18fc4327bac7c6ffabea266232416}
\newcommand{\EPPALinkMarker}[6]{%
  \ifcase\EPPAMarkerMode\relax
  \or
    \marginpar{\raggedright\href{https://github.com/janhubicka/EPPA-III/blob/\EPPALeanSHA/#5\#L#6}{%
      \textcolor{#2}{\sffamily\bfseries\scriptsize #4}}}%
  \or
    \todo[inline,color=#3]{\textbf{#1.}~\href{https://github.com/janhubicka/EPPA-III/blob/\EPPALeanSHA/#5\#L#6}{\textbf{Lean statement}}}%
  \fi
}
\newcommand{\EPPALocalMarker}[5]{%
  \ifcase\EPPAMarkerMode\relax
  \or
    \ifEPPAAuditMarks
      \marginpar{\raggedright\textcolor{#2}{\sffamily\bfseries\scriptsize #4}}%
    \fi
  \or
    \todo[inline,color=#3]{\textbf{#1.} #5}%
  \fi
}
\newcommand{\leanverifiedat}[2]{\EPPALinkMarker{Verified Lean statement}{green!45!black}{green!9}{Lean\,\ensuremath{\checkmark}}{#1}{#2}}
\newcommand{\leaninterfaceat}[2]{\EPPALinkMarker{Relative Lean verification}{green!55!black}{green!7}{Lean\,rel.}{#1}{#2}}
\newcommand{\leanpartialat}[2]{\EPPALinkMarker{Partial Lean verification}{orange!70!black}{yellow!12}{Lean\,part}{#1}{#2}}

\newcommand{\leanexternal}[1]{\EPPALocalMarker{External input}{violet!80!black}{violet!10}{E}{#1}}

\newcommand{\rehurekprioritylimit}{4}

\newcommand{\rehurek}[2]{%
  \ifnum#1>\rehurekprioritylimit\relax
  \else
    \ifcase#1\relax
      \todo[inline,color=gray!18]{Řehůřek P0: #2}%
    \or
      \todo[inline,color=red!18]{Řehůřek P1: #2}%
    \or
      \todo[inline,color=orange!20]{Řehůřek P2: #2}%
    \or
      \todo[inline,color=yellow!22]{Řehůřek P3: #2}%
    \or
      \todo[inline,color=gray!22]{Řehůřek P4: #2}%
    \else
      \todo[inline,color=gray!18]{Řehůřek P#1: #2}%
    \fi
  \fi
}

\newcounter{proofdepth}
\AtBeginEnvironment{proof}{%
  \addtocounter{proofdepth}{1}%
  \ifnum\value{proofdepth}>1
  \fi
}
\AtEndEnvironment{proof}{%
  \addtocounter{proofdepth}{-1}%
}

\theoremstyle{definition}
\newtheorem{definition}{Definition}
\newtheorem{Remark}[definition]{Remark}
\newtheorem{Example}[definition]{Example}

\newtheorem{Assumption}[definition]{Hypothesis}

\theoremstyle{plain}
\newtheorem{theorem}[definition]{Theorem} 
\newtheorem{lemma}[definition]{Lemma}
\newtheorem{claim}[definition]{Claim}
\newtheorem{Proposition}[definition]{Proposition}
\newtheorem{Corollary}[definition]{Corollary}
\newtheorem{Conjecture}[definition]{Conjecture}

\newtheorem*{Question*}{Question}

\newtheorem*{theorem*}{Theorem}

\newcommand\extrafootertext[1]{%
	\bgroup
	\renewcommand\thefootnote{\fnsymbol{footnote}}%
	\renewcommand\thempfootnote{\fnsymbol{mpfootnote}}%
	\footnotetext[0]{#1}%
	\egroup
}

\numberwithin{definition}{section}
\numberwithin{equation}{section}

\DeclareMathOperator{\Aut}{Aut}
\DeclareMathOperator{\Sym}{Sym}
\DeclareMathOperator{\GL}{GL}
\DeclareMathOperator{\AGL}{AGL}
\newcommand{\bx}{\mathbin{\square}}
\DeclareMathOperator{\AGammaL}{A\Gamma L}
\DeclareMathOperator{\Gal}{Gal}
\DeclareMathOperator{\PSL}{PSL}
\DeclareMathOperator{\PSigmaL}{P\Sigma L}

\DeclareMathOperator{\GammaL}{\Gamma L}
\DeclareMathOperator{\PGammaO}{P\Gamma O}

\DeclareMathOperator{\Sp}{Sp}
\DeclareMathOperator{\PSp}{PSp}

\DeclareMathOperator{\VSz}{VSz}
\DeclareMathOperator{\VO}{VO}
\DeclareMathOperator{\NU}{NU}
\DeclareMathOperator{\VD}{VD}
\DeclareMathOperator{\NO}{NO}

\DeclareMathOperator{\PGL}{PGL}
\DeclareMathOperator{\PGammaL}{P\Gamma L}
\DeclareMathOperator{\PGammaSp}{P\Gamma Sp}

\newcommand{\grid}{R_n}
\newcommand{\gridth}{R_3}
\newcommand{\gridf}{R_4}
\newcommand{\gridfi}{R_5}
\DeclareMathOperator{\eppa}{eppa}
\DeclareMathOperator{\er}{er}
\newcommand{\N}{\mathbb{N}}
\newcommand{\Z}{\mathbb{Z}}
\newcommand{\F}{\mathbb{F}}

\newcommand{\dcup}{\mathbin{\dot{\cup}}}
\newcommand{\ep}{\mathcal{EP}}

\newcommand{\dom}{\mathop{\mathrm{dom}}}
\newcommand{\ran}{\mathop{\mathrm{ran}}}
\newcommand{\hc}{\widetilde{H}}
\newcommand{\gc}{\widetilde{G}}
\newcommand{\vc}{\tilde{v}}


\begin{document}
\title{Graphs with small EPPA witnesses}
\authors{
\author[D. Bradley-Williams]{David Bradley-Williams}
\address{Institute of Computer Science (I\'UUK)\\Charles University\\ Prague, Czech Republic\\
and Institute of Algebra\\ TU Dresden\\Germany\\
and Department of Theoretical Computer Science\\Czech Technical University (\v CVUT)\\Prague, Czech Republic\\
and Institute of Mathematics\\Czech Academy of Sciences\\
Prague, Czech Republic.}
\email{david.bradley-williams@tu-dresden.de}
\author[S. Brenner]{Sofia Brenner}
\address{Faculty of Mathematics and Computer Science\\ University of Leipzig\\ Germany}
\email{sofia.brenner@uni-leipzig.de}
\author[P. J. Cameron]{Peter J. Cameron}
\address{School of Mathematics and Statistics\\University of St Andrews\\ UK}
\email{pjc20@st-andrews.ac.uk}
\author[J. Hubi\v cka]{Jan Hubi\v cka}
\address{Department of Applied Mathematics (KAM)\\ Charles University\\ Prague, Czech Republic}
\email{hubicka@kam.mff.cuni.cz}
}

\begin{abstract}
A finite graph is homogeneous if every isomorphism between two of its induced subgraphs extends to an automorphism of the whole graph. 
More generally, a graph~$H$ is an \emph{EPPA witness} for an induced subgraph~$G$ if every isomorphism between induced subgraphs of~$G$ extends to an automorphism of~$H$. 
Generalising Gardiner's 1976 classification of finite homogeneous graphs, we classify all finite vertex-transitive EPPA witnesses~$H$ of order at most $2|G|$, and hence determine all finite graphs admitting an EPPA witness of at most twice their order. 
At the same time, this is a natural regime as the corresponding graphs are highly symmetric: we show that they are rank~3 graphs, certain small imprimitive double covers, or extensions of homogeneous graphs.
Our classification relies on the classification of rank~3 graphs. 
Along the way, we find a new family of graphs with small EPPA witnesses, and, in particular, disprove a conjecture by Bradley-Williams, Cameron, Hubi\v{c}ka, and Kone\v{c}ný on the minimal size of an EPPA witness of a non-homogeneous graph. 
\end{abstract}

\maketitle

\tableofcontents

\part{Introduction and background}

\section{Introduction}

Homogeneity is a classical notion of symmetry at the intersection of model theory, permutation group theory, and combinatorics, originating in Fra\"{\i}ss\'e's foundational work in the 1950s.
A structure is \emph{homogeneous} if every isomorphism of finite induced substructures can be extended to an automorphism of the entire structure (in other words, if the structure is its own EPPA witness).
The Cherlin--Lachlan classification programme provides classifications of the homogeneous structures for numerous classes, including graphs, hypergraphs, directed graphs, or partially ordered sets (see \cite{CHE22,MAC11} for a detailed overview). 
For other classes of structures, such as vertex-coloured graphs, the classification is still incomplete and there is active research to close the remaining gaps (see~\cite{UHGraphs,HEI25,JEN12,LOC14}).

In particular, the finite homogeneous graphs were classified by Gardiner~\cite{Gardiner}. 
In the following, $R_n$ denotes the line graph of the complete bipartite graph $K_{n,n}$, called the \emph{rook's graph}, and $C_n$ is the $n$-cycle graph.

\begin{theorem}[Gardiner, 1976]\label{thm:gardiner}
The finite homogeneous graphs are $C_5$, the $3 \times 3$-rook's graph~$\gridth$, disjoint unions of cliques of equal size, and the complements of these graphs.
\end{theorem}
\leanexternal{Gardiner classification (external)}%

\begin{figure}
    \centering
    \includegraphics{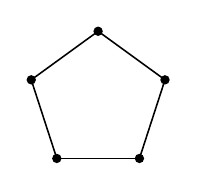}
    \includegraphics{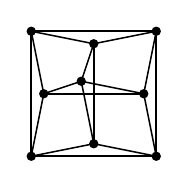}
    \includegraphics{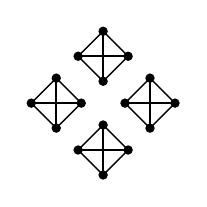}
    \caption{Finite homogeneous graphs}
    \label{fig:uhgraphs}
\end{figure}

A fundamental notion generalising homogeneity is the \emph{extension property for partial automorphisms} (EPPA). 
A finite structure $H$ is called an \emph{EPPA witness} for an induced substructure $G$ if every isomorphism between induced substructures of $G$ extends to an automorphism of~$H$.

Originally studied by Hrushovski~\cite{HRU92} and used by Hodges, Hodkinson, Lascar, and Shelah~\cite{HOD93} to prove the \emph{small index conjecture}, EPPA has rapidly evolved into an independent research direction, with its own classification program as well as deep structural results (for instance, see~\cite{EVA21,HER00,HUB22}). 
In the course of the former, EPPA has been studied for numerous classes of relational structures such as (hyper-)graphs, partially ordered sets or groups (for instance, see~\cite{ARA17,EVA20,EVA21,EVA19, HUB24,SIN17,SIN20}). We refer to the recent survey~\cite{HUB25} for an overview of existing results. 
EPPA lies at the intersection of model theory, combinatorics, group theory and topological dynamics. It has strong links to other topics in model theory, such as Fra\"{\i}ss\'e theory and Ramsey theory. Especially the latter connection has been a focus of intense research in recent years (for instance, see~\cite{EVA21,HUB22}). Applications of EPPA to the \emph{finite model property} of the \emph{guarded fragment of first-order logic} have been explored and established in \cite{BCOlics10,BGOlmcs14,Graedel,ottolics2010,ottoacm12}. EPPA also plays a role for constraint satisfaction problems (see~\cite{BOD21}). Finally, it is closely related to topological dynamics and has been studied from this point of view (see~\cite{SIN17,SIN20}).

A parameter that has recently received attention is the \emph{EPPA number} of a graph $G$, denoted $\eppa(G)$. It is the smallest order (i.e., number of vertices) of an EPPA witness of $G$ (see~\cite{BW25}). 
To generalise Gardiner's result, we define the \emph{EPPA ratio} 
\[\er(G) \coloneqq \frac{\eppa(G)}{|G|}.\]
By definition, $\er(G) \geq 1$ for all finite graphs $G$ and the finite graphs attaining equality are precisely the homogeneous graphs.
Bradley-Williams et al.~\cite{EPPAII} prove that any graph $G$ with $\er(G) \leq \frac{5}{4}$ is an induced subgraph of a homogeneous graph.
In fact, they made the following much stronger conjecture:

\begin{Conjecture}[{\cite[Conjecture~4.15]{BW25}}]\label{con:eppa}
Let $G$ be a finite graph on $n$ vertices. 
Then~$G$ is an induced subgraph of a homogeneous graph or $\eppa(G) \in \Omega(n^2)$, that is, $\er(G) \in \Omega(n)$.
\end{Conjecture}

\subsection{Our results} In this work, we determine the finite graphs $G$ that admit an EPPA witness of at most twice their order, that is, graphs with $\er(G) \leq 2$.
This is a natural generalisation of Theorem~\ref{thm:gardiner}. 
Since every EPPA witness of minimal order is vertex-transitive (see~\cite[Section~4]{BW25}), we restrict our attention to vertex-transitive graphs.
More precisely, we classify all pairs $(H,G)$ where $H$ is a finite vertex-transitive EPPA witness for an induced subgraph~$G$ with $|H| \leq 2|G|$.

The bound $\er(G) \leq 2$ is a structural threshold beyond which the symmetry properties of minimal EPPA witnesses change abruptly.
First, for $|H| < 2|G|$, we show that $H$ is complete, empty, or a rank~3 graph, by using Neumann's separation lemma.
This also holds for $|H| = 2|G|$ if $H$ is \emph{primitive}, i.e., its automorphism group does not preserve a nontrivial partition of the vertex set.
For $|H| > 2 |G|$, this reduction fails and higher rank witnesses appear.
Second, because nontrivial blocks of imprimitivity have size at least~2, imprimitive witnesses with $|H| = 2 |G|$ (aside from homogeneous covers) have blocks of imprimitivity of size $2$. 
With this, we can reduce their classification to Taylor doubles and two-graphs. 
Third, our strategy relies on passing the condition $|G| \geq |H|/2$ to one of the two subconstituents of $H$ (i.e., the subgraphs of $H$ induced by all neighbours or all non-neighbours of a fixed vertex) and using induction. 
This is no longer possible for $|H| > 2 |G|$. 

\begin{figure}
    \centering
    \includegraphics{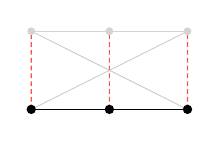}
    \caption{Taylor double of the path on three vertices.
    Here and in the subsequent figures, the induced subgraph is drawn in black, while red dashed lines (when shown) indicate non-adjacent pairs forming blocks of imprimitivity of size~$2$.}
    \label{fig:taylor_double_path}
\end{figure}

\subsection{Classification}\label{introsec:classification} To state the classification, we first introduce the occurring graphs.
Let $T(n)$ denote the line graph of the complete graph $K_n$, called the \emph{triangular graph}. 
For $r,s \in \N$, let $L_{r, s}$ denote the $r \times s$ lattice graph, i.e., the Cartesian product $K_r \bx K_s$ (i.e., for $n \in \N$, we have $L_{n,n} = R_n$).
For $\ell \in \N$, the \emph{$\ell$-clique extension} of a graph $G$ is the lexicographic product $G[K_\ell]$, i.e., the graph obtained from $G$ by replacing every vertex by an $\ell$-clique and connecting two such cliques homogeneously if and only if the underlying vertices in $G$ are adjacent.
As customary, $G \dcup H$ denotes the disjoint union of the graphs $G$ and $H$, and, for $\ell \in \N$, $\ell G$ denotes the disjoint union of $\ell$ copies of $G$.
The \emph{Taylor double} of a graph~$G$ is the graph on vertices $\{x_i \colon i \in \{0,1\},\, x \in V(G)\}$ with edges $\{x_i,y_j\}$ if $i = j$ and $x$ and~$y$ are adjacent in~$G$, or $i \neq j$ and $x$ and~$y$ are distinct and non-adjacent in~$G$.
See Figure~\ref{fig:taylor_double_path} for an illustration. 
An important graph construction used in the classification are \emph{generalised clique covers}, which will be discussed in detail below (see Definition~\ref{def:generalizedcover}).

\begin{figure}
    \centering
    \includegraphics{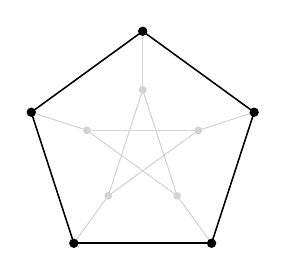}
    \includegraphics{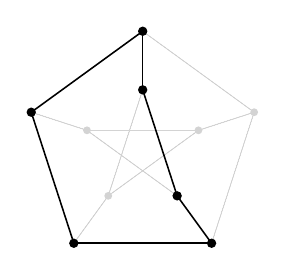}
	\caption{Maximal subgraphs of order at least $5$ of the Petersen graph for which it is an EPPA witness.
	Note that the Petersen graph is the complement of the triangular graph $T(5)$.}
    \label{fig:petersen}
\end{figure}

\begin{figure}
    \centering
    \includegraphics{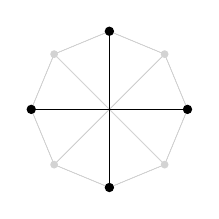}
    \caption{Wagner graph with a maximal subgraph it extends}
    \label{fig:g8}
\end{figure}

\begin{figure}
    \centering
    \includegraphics{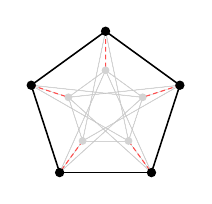}
    \includegraphics{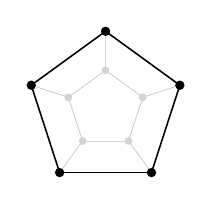}
    \includegraphics{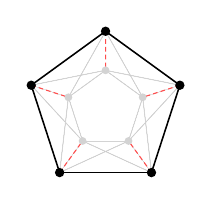}
    \caption{EPPA extensions of $C_5$ with 10 vertices.}
    \label{fig:C5}
\end{figure}

\begin{figure}
    \centering
    \includegraphics{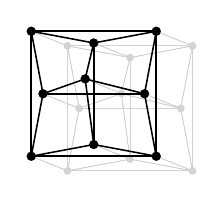}
    \includegraphics{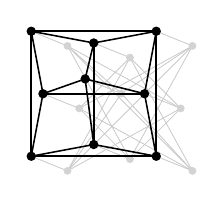}
    \includegraphics{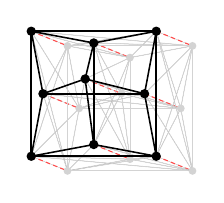}\\
    \includegraphics{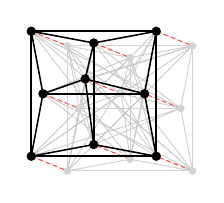}
    \caption{EPPA extensions on 18 vertices of rook's graph $\gridth$.}
    \label{fig:R3}
\end{figure}

\begin{figure}[htbp]
    \centering
    \includegraphics{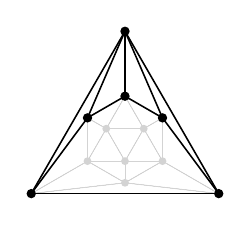}
    \includegraphics{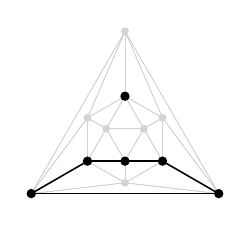}\\[2ex]
    \includegraphics{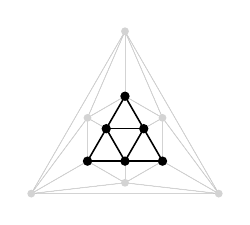}
    \includegraphics{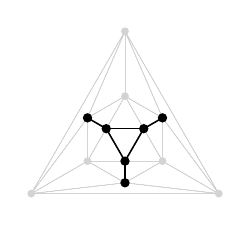}
    \caption{Maximal subgraphs on at least six vertices for which the icosahedron is an EPPA witness.}
    \label{fig:icosahedron}
\end{figure}

\begin{figure}[htbp]
    \centering
    \includegraphics{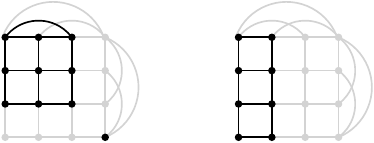}
    \caption{The graph $\gridf$ and the maximal EPPA subgraphs with at least eight vertices. All vertices in the same row and column are adjacent, but for clarity not all edges are drawn.}
    \label{fig:gridf}
\end{figure}

\begin{figure}[htbp]
    \centering
    \includegraphics[width=0.32\textwidth]{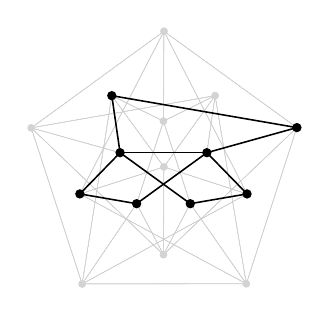}\hfill
    \includegraphics[width=0.32\textwidth]{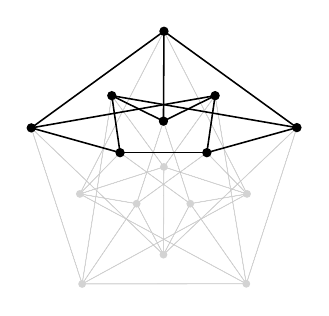}\hfill
    \includegraphics[width=0.32\textwidth]{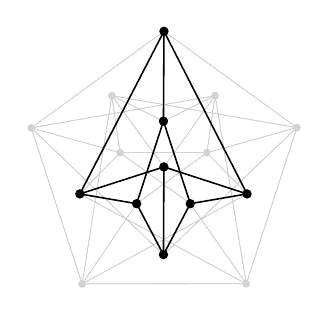}\\[2ex]
    \includegraphics[width=0.32\textwidth]{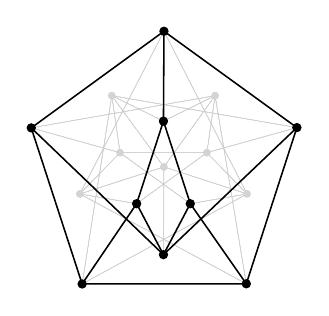}\hspace{0.05\textwidth}
    \includegraphics[width=0.32\textwidth]{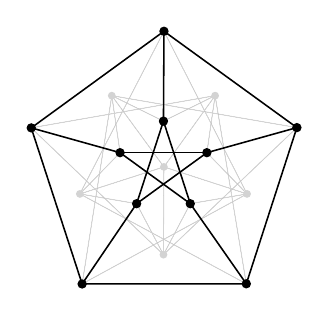}
	\caption{Maximal subgraphs with at least 8 vertices for which the Clebsch graph is an EPPA witness.}
    \label{fig:chlebsch}
\end{figure}

\begin{figure}
    \centering
    \includegraphics{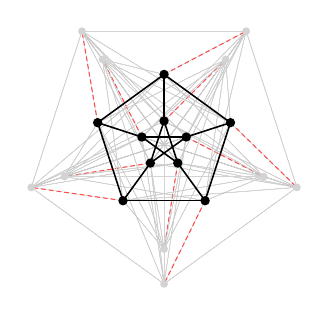}%
    \includegraphics{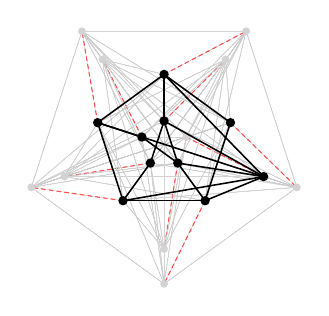}%
    \includegraphics{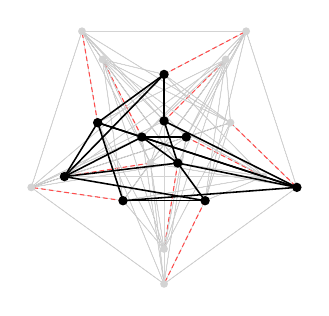}\\[-0.8cm]
    \includegraphics{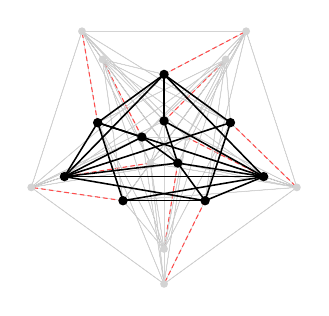}%
    \includegraphics{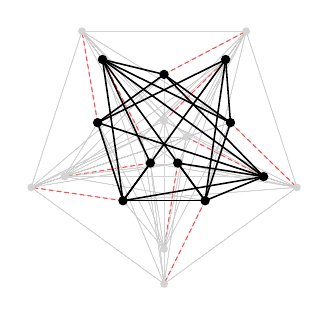}\\[-0.8cm]
    \includegraphics{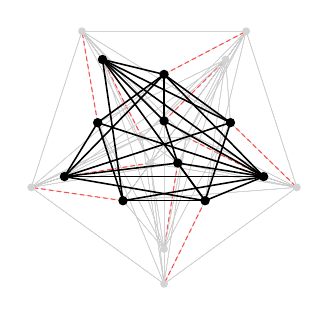}%
    \includegraphics{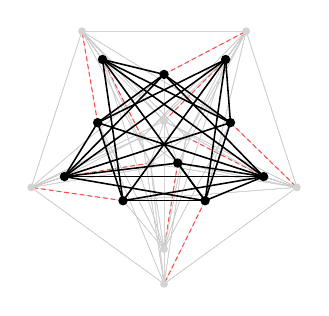}%
    \includegraphics{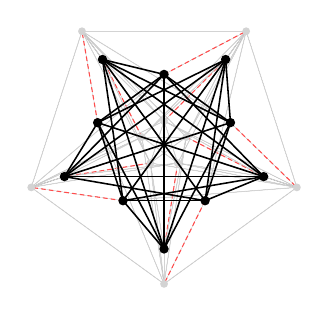}\\[-0.8cm]
    \includegraphics{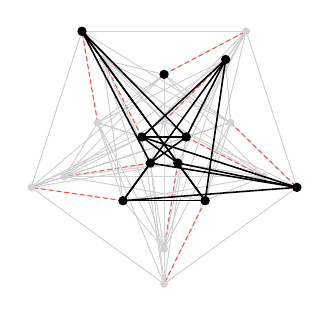}%
    \includegraphics{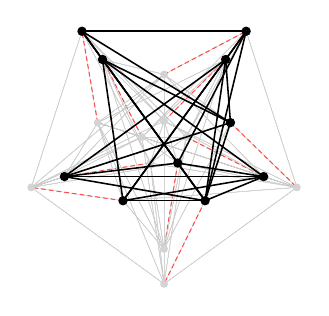}
	\caption{Maximal subgraphs with at least 10 vertices for which the Johnson graph $J(6,3)$ is an EPPA witness (switchings of the Petersen graph).}
    \label{fig:johnson}
\end{figure}

\begin{figure}[htbp]
    \centering
    \includegraphics[width=0.32\textwidth]{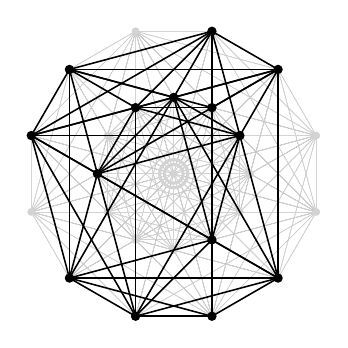}\hfill
    \includegraphics[width=0.32\textwidth]{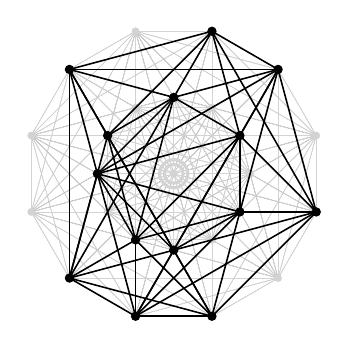}\hfill
    \includegraphics[width=0.32\textwidth]{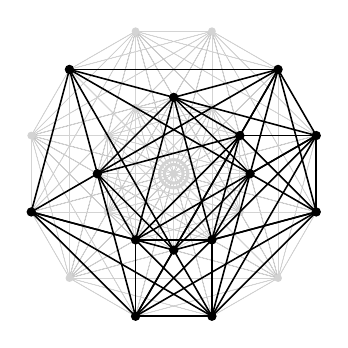}\\[2ex]
    \includegraphics[width=0.32\textwidth]{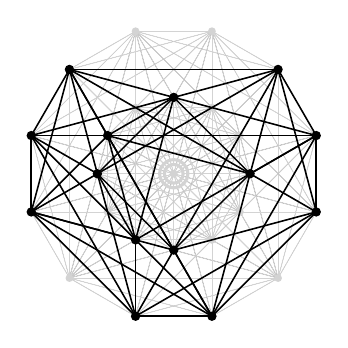}\hfill
    \includegraphics[width=0.32\textwidth]{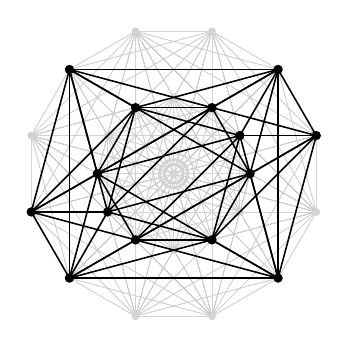}\hfill
    \includegraphics[width=0.32\textwidth]{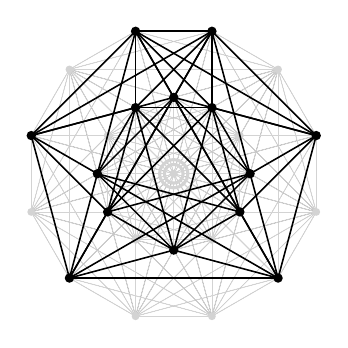}\\[2ex]
    \includegraphics[width=0.32\textwidth]{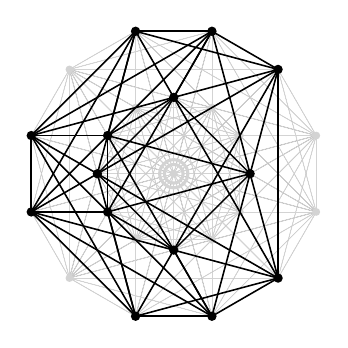}\hfill
    \includegraphics[width=0.32\textwidth]{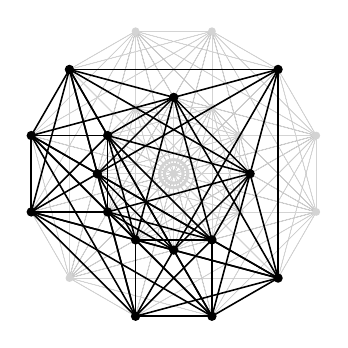}\hfill
    \includegraphics[width=0.32\textwidth]{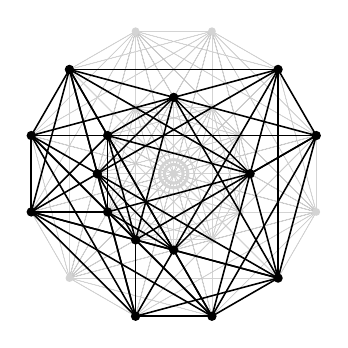}
	\caption{Maximal subgraphs with at least 14 vertices for which the Schläfli graph is an EPPA witness (part 1).
	The Schläfli graph is seen as a 1-skeleton of the $2_{21}$ polytope. This symmetric projection contains 2 rings of 12 vertices, and 3 vertices coinciding at the center (indicated by a dot and two circles).}
    \label{fig:schlaefli1}
\end{figure}

\begin{figure}[htbp]
    \centering
    \includegraphics[width=0.32\textwidth]{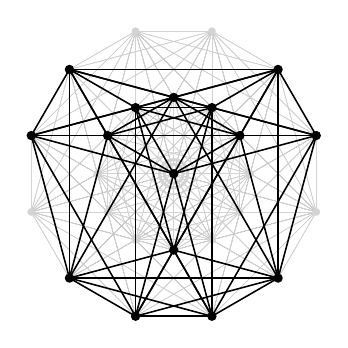}\hfill
    \includegraphics[width=0.32\textwidth]{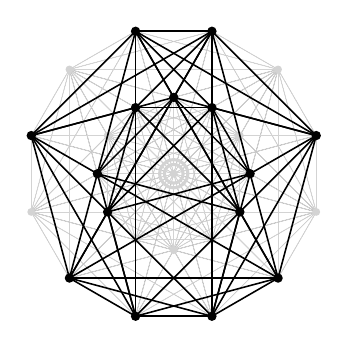}\hfill
    \includegraphics[width=0.32\textwidth]{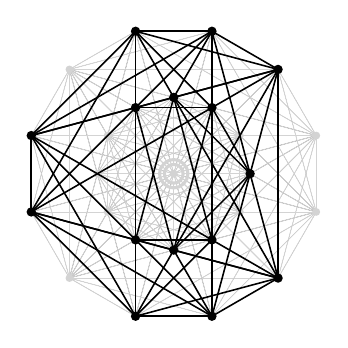}\\[2ex]
    \includegraphics[width=0.32\textwidth]{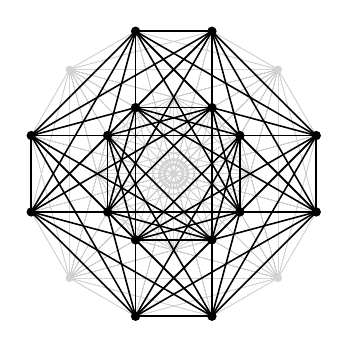}\hspace{0.05\textwidth}
    \includegraphics[width=0.32\textwidth]{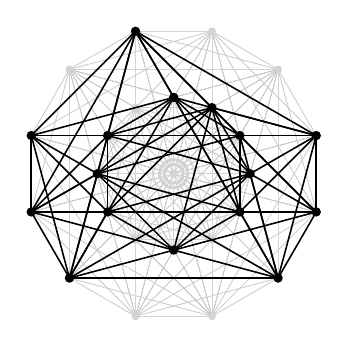}
	\caption{Maximal subgraphs with at least 14 vertices for which the Schläfli graph is an EPPA witness (part 2).}
    \label{fig:schlaefli2}
\end{figure}

Our main result is the following classification:

\begin{theorem}\label{thmintro:classification}
Let $H$ be a finite vertex-transitive graph and let $G$ be an induced subgraph of~$H$ with $|G| \geq |H|/2$. 
Then $H$ is an EPPA witness for $G$ if and only if one of the following holds, up to taking complements:
\begin{enumerate}
\item $H$ is homogeneous (i.e., isomorphic to $C_5$, $\gridth$, or $sK_t$ for some $s, t \in \N$), and $G$ is any induced subgraph of $H$;
\item $H$ is a triangular graph $T(n)$ for some $n \geq 5$, and $G$ is the line graph of a triangle-free graph on $n$ vertices; consequently, $|H|=n(n-1)/2$ and $|G|\leq \lfloor n^2 / 4 \rfloor$
	(see Figure~\ref{fig:petersen} for a complementary illustration of the case $n = 5$);
\item $|H| = 2|G|$, the graph $G$ is either a homogeneous graph or a disjoint union of cliques, and one of the following holds:
	\begin{enumerate}
		\item $G$ is homogeneous, and $H$ is either $2G$ or the Taylor double of $G$,
		\item $G \cong sK_t$ (which is homogeneous), and $H$ is a generalised clique cover of $G$ (see Definition~\ref{def:generalizedcover} below), or
		\item $G \cong K_l \dcup K_k$ for some $l, k \ge 1$ ($l \neq k$), and $H$ is $2K_{l+k}$ connected by a perfect matching (note that $H$ is also a generalised clique cover of $K_{l+k}$);
	\end{enumerate}
\item $H$ is one of the following sporadic examples:
\begin{enumerate}
    \item $H$ is the Wagner graph and $G \cong 2K_2$ (see Figure~\ref{fig:g8}),
    \item $H$ is the prism $C_5 \bx K_2$ (i.e., $2C_5$ joined by a perfect matching) and $G \cong C_5$ (see Figure~\ref{fig:C5}),
    \item $H$ is the complement of the 2-clique extension of $C_5$ and $G \cong C_5$ (see Figure~\ref{fig:C5}),
    \item $H \cong \gridth \bx K_2$ (i.e., $2\gridth$ joined by a perfect matching) and $G \cong \gridth$ (see Figure~\ref{fig:R3}),
    \item $H$ is $\gridth \dcup \overline{\gridth}$ connected by a perfect matching that induces an isomorphism between $\gridth$ and the complement of $\overline{\gridth}$, and $G \cong \gridth$ (see Figure~\ref{fig:R3}),
    \item $H$ is the complement of the 2-clique extension of $\gridth$ and $G \cong \gridth$ (see Figure~\ref{fig:R3}),
    \item $H$ is the icosahedron on 12 vertices and $G$ is $C_5 \dcup K_1$, its complement, the legged triangle, or its complement (see Figure~\ref{fig:icosahedron}),    
    \item $H = \gridf$ and $G$ is an induced subgraph of $\gridth \dcup K_1$ or $L_{4,2}$ (see Figure~\ref{fig:gridf}),
    \item $H$ is the Clebsch graph on 16 vertices and $G$ is an induced subgraph of one of the graphs depicted in Figure~\ref{fig:chlebsch},
    \item $H$ is the Johnson graph $J(6,3)$ on 20 vertices and $G$ is switching-equivalent to the Petersen graph (see Figure~\ref{fig:johnson}), or
    \item $H$ is the Schläfli graph on 27 vertices and $G$ is an induced subgraph of one of the graphs depicted in Figures~\ref{fig:schlaefli1} and~\ref{fig:schlaefli2}.
\end{enumerate}
\end{enumerate}
\end{theorem}
\leaninterfaceat{EPPAIII/Primitive/PublishedRecognitionAssembly.lean}{36}%



As a special case of Theorem~\ref{thmintro:classification}\,(2), we obtain that the triangular graph $T(2n)$ on $2n^2-n$ vertices is an EPPA witness for the rook's graph $R_n$ for every $n \in \N$. 
Note that $|R_n| = n^2$.
This provides an infinite family of counterexamples to Conjecture~\ref{con:eppa}. 

\subsection{Exploiting symmetries}
The proof of Theorem~\ref{thmintro:classification} crucially relies on the observation that graphs $H$ which are EPPA witnesses for large induced subgraphs exhibit strong symmetry properties. 
Throughout, we assume that $H$ is a (vertex-) transitive graph which is an EPPA witness for an induced subgraph $G$ such that $|H| \leq 2 |G|$.
We distinguish two cases: 

\begin{itemize}
\item \textbf{Rank~3 case} Assume that $|H| < 2 |G|$ or $H$ is primitive.
In this case, we show that $H$ is a rank~3 graph, a complete graph or an empty graph.
Via the classification of rank~3 groups, the rank~3 graphs are classified into multiple infinite families, together with numerous sporadic examples (see, for instance,~\cite[Chapter~11]{BRO22}). 
Exploiting this classification, we determine all graphs $G$ and corresponding EPPA witnesses $H$ in this case.
In Theorem~\ref{thmintro:classification}, the resulting pairs $(H,G)$ are described in the cases (1), (2) as well as (h), (i) and (k) of case (4).
\item \textbf{Imprimitive double cover case} 
Assume that $|H| = 2|G|$ and $H$ is non-homogeneous and \emph{imprimitive} (i.e., not primitive). 
Here, we further distinguish two cases: 
\begin{enumerate}
    \item If $G$ is not homogeneous, we show that $H$ is a Taylor double of $G$, possibly with an additional matching within the blocks.
    \item If $G$ is homogeneous, we show that $H$ is a generalised clique cover of $G$ (see Definition~\ref{def:generalizedcover} below) or one of the imprimitive sporadic cases arises.
\end{enumerate}
In Theorem~\ref{thmintro:classification}, the resulting graphs are described in case (3) as well as in cases (a)-(g) and (j) of case (4).
\end{itemize}

\subsection{The imprimitive double cover case}
We now discuss the imprimitive double cover case in detail. 
That is, we assume that $H$ is an imprimitive transitive EPPA witness for an induced subgraph~$G$ with $|H| = 2 |G|$. 

If $G$ is not homogeneous, the argument relies on analysing two-graphs. 
A \emph{two-graph} is a pair $(X,\Delta)$ consisting of a set~$X$ and a collection~$\Delta$ of $3$-subsets of $X$ such that any $4$-subset of $X$ contains an even number of members of~$\Delta$~\cite{SEI73}. 
Associated to a two-graph is a class of graphs, called its \emph{switching class} (see Section~\ref{background:two-graphs} for a precise definition).
One can show that all graphs in the switching class have the same Taylor double, and thus refer to the \emph{Taylor double} (defined above in Section~\ref{introsec:classification}) associated to a two-graph (again see Section~\ref{background:two-graphs} for more details). A two-graph is \emph{non-trivial} if it is non-empty and not complete.
Our main result in this case is a characterisation of the two-graphs $(X,\Delta)$ for which
the associated Taylor double is simultaneously an EPPA witness of every graph in the switching class: 

\begin{theorem}\label{theorem:imprimitive}
Let $(X,\Delta)$ be a two-graph with $|X| \geq 3$, and let $H$ be the associated Taylor double.
Then the following are equivalent:
\begin{enumerate}
\item $H$ is an EPPA witness for some non-homogeneous graph in the switching class associated with $\Delta$,
\item $H$ is an EPPA witness for every graph in the
switching class associated with $\Delta$,
\item $(X,\Delta)$ is homogeneous,
\item $(X,\Delta)$ is the complete or empty two-graph, or the unique homogeneous two-graph on~6 or 10 vertices.
\end{enumerate}
\end{theorem}
\leaninterfaceat{EPPAIII/TwoGraphs/FourWayAllOrders.lean}{56}%
\leanexternal{The fourth named-model alternative uses the external homogeneous two-graph classification; the internal EPPA equivalence is Lean-verified separately}%
\leanverifiedat{EPPAIII/TwoGraphs/SwitchingClassNonhomogeneous.lean}{161}%

With respect to our classification, the cases associated to non-trivial homogeneous two-graphs give rise to two possible sporadic cases for the EPPA witness~$H$: the icosahedron and the Johnson graph $J(6,3)$ on 20 vertices. 
They are listed in cases~(g) and~(j) of Theorem~\ref{thmintro:classification}\,(4) and depicted in Figures~\ref{fig:icosahedron} and~\ref{fig:johnson}, respectively. Meanwhile the cases arising from trivial two-graphs are those where $G$ is a disjoint union of two cliques (or the complement of such), and for $G \cong K_l \dcup K_k$ with $l,k \geq 1$, an EPPA witness is listed in cases~(b) or (c) of Theorem~\ref{thmintro:classification}\,(3).

Now we assume that $G$ is homogeneous. 
For $G = C_5$ or $G = \gridth$, we obtain various sporadic EPPA witnesses listed in case (4) of Theorem~\ref{thmintro:classification}.
Now assume that $G$ is $sK_t$ or the complement for some $s,t \in \N$.
In this case, $H$ is a \emph{generalised clique cover} of~$G$, a notion that we now introduce.
In the classification, the resulting pairs $(H,G)$ are listed in  
case (3) of Theorem~\ref{thmintro:classification}.

\begin{definition}\label{def:connection_matrix}
Let $H$ be a graph whose vertices are partitioned into $2s$ cliques of size $t$, divided into two sets: $C_1, \dots, C_s$ and $D_1, \dots, D_s$. 
Fix an ordering of the vertices within each clique.
The \emph{connection matrix} of $H$ is an $s \times s$ matrix $A$ recording the cross-edge connection type $A_{i,j}$ between $C_i$ and $D_j$:
$0$ denotes no edges, $1$ denotes all possible edges, $M$ denotes the perfect matching pairing the $k$-th vertex of $C_i$ with the $k$-th vertex of $D_j$, $\overline{M}$ denotes its complement, and $*$ denotes any other bipartite graph.
\end{definition}
\begin{definition}\label{def:generalizedcover}
	Suppose that $G \cong s K_t$ ($s \ge 1, t \ge 1$).
We call $H$ a \emph{generalised clique cover} (of~$G$) if there is a partition into $2s$ cliques of size $t$, consisting of the maximal cliques $C_1, \dots, C_s$ of $G$ and the maximal cliques $D_1, \dots, D_s$ of $H \setminus G$, as in Definition~\ref{def:connection_matrix}, together with an ordering of the vertices within each clique such that the connection matrix $A$ of $H$
	has all diagonal entries equal to some $X \in \{0, 1, M, \overline{M}\}$ and all off-diagonal entries equal to some $Y \in \{0, 1\}$.
\end{definition}

The cliques in Definition~\ref{def:connection_matrix} need not be maximal in $H$.  
In Definition~\ref{def:generalizedcover}, maximality is required only in the two induced subgraphs $G$ and $H \setminus G$.  This distinction is necessary because an entry $1$ in the connection matrix fuses the cliques $C_i$ and $D_j$ into a single clique in $H$.  
Requiring the $C_i$ and $D_i$ to be the maximal cliques of $G$ and $H \setminus G$ respectively makes the two decompositions canonical up to reordering.

This paper has three parts. 
We conclude the first (introductory) part with Section~\ref{sec:prelims}, in which we collect preliminary results as well as the notation used in this paper. 
Part~\ref{part:II} concerns our results on small EPPA witnesses. 
After an overview of the remaining paper given in Section~\ref{sec:ranks}, we study triangular EPPA witnesses in Section~\ref{sec:triangular} and the imprimitive cases in Section~\ref{sec:imprimitive}.
Part~\ref{part:III} is devoted to the proof of the classification. 
We first give the classification in the imprimitive double cover case (Section~\ref{sec:imprimitive_class}). 
Next, we introduce some auxiliary techniques (Section~\ref{sec:generaltechniques}), which are used in the classification for the primitive case (Section~\ref{sec:classification}). 
This completes the proof of Theorem~\ref{thmintro:classification}. 
We conclude with some further remarks in Section~\ref{sec:conclusion}.

\section{Preliminaries and notation}\label{sec:prelims}

In this section, we present our notation and collect some preliminary results. Throughout, we write $\N = \{1, 2, \dots\}$ and $[n] = \{1, \dots, n\}$ for $n \in \N$. 

\subsection{Groups} 
Let $\Gamma$ be a finite group (all groups in this paper are finite). 
A \emph{normal subgroup}~$\Delta$ of $\Gamma$ is a subgroup with the property that for all $g \in \Gamma$ and $d \in \Delta$, we have $g^{-1} d g \in \Delta$. A \emph{section} of $\Gamma$ is a group $\Pi$ that is isomorphic to a quotient of a subgroup of $\Gamma$, i.e., there exist a subgroup $\Theta$ of $\Gamma$ and a normal subgroup $\Delta$ of $\Theta$ such that $\Pi$ is isomorphic to $\Theta/\Delta$. 
As customary, $\Gamma \wr \Delta$ denotes the \emph{wreath product} of two groups $\Gamma$ and $\Delta$, and $\Gamma \rtimes \Delta$ a \emph{semidirect product} of $\Gamma$ and $\Delta$ (whose structure depends on the action of $\Delta$ on $\Gamma$).
We write $\Gamma.\Delta$ for any extension of $\Gamma$ by $\Delta$, i.e., $\Gamma$ is a normal subgroup of $\Theta = \Gamma.\Delta$ and $\Theta/\Gamma \cong \Delta$.

For a set $M$, let $\Sym(M)$ be the symmetric group on $M$, i.e., the group of all permutations of $M$. For $n \in \N$, let $S_n = \Sym([n])$, and let $A_n$ denote the alternating group of degree $n$.
We write $C_n$ for the cyclic group of order $n$ (it will be clear from the context whether the cyclic group or the cycle (graph) of length $n$ is meant).

An \emph{action} of $\Gamma$ on a finite set $\Omega$ is a homomorphism from $\Gamma$ to
$\Sym(\Omega)$. 
The image of the action is a \emph{permutation group} on
$\Omega$. 
In other words, a permutation group is a subgroup of a symmetric
group, but we abuse notation and say that a group~$\Gamma$ is a permutation
group of~$\Omega$ if it acts \emph{faithfully} on~$\Omega$, i.e., if the above homomorphism is injective. 

For a point $\omega \in \Omega$, its \emph{orbit} is $\{g\omega \colon g \in \Gamma\}$, that is, all images of $\omega$ under elements of $\Gamma$. 
The group $\Gamma$ is \emph{transitive} if it has a single orbit, i.e., for any two elements $\omega_1, \omega_2 \in \Omega$, there exists $g \in \Gamma$ with $g\omega_1 = \omega_2$.
The group $\Gamma$ is $2$-transitive if it acts transitively on the set $\{(\omega_1, \omega_2) \in \Omega \times \Omega \colon \omega_1 \neq \omega_2\}$ of distinct pairs from $\Omega$. 
It is \emph{primitive} if it is transitive and the only partitions $\Omega = \Omega_1 \dcup \dots \dcup \Omega_k$ of $\Omega$ that are fixed by $\Gamma$ (in the sense that for every $g \in \Gamma$ and $i \in [k]$, there exists $j \in [k]$ such that $g\Omega_i = \Omega_j$) are the partition into singletons and the one with a single part. It is easy to see that $2$-transitivity implies primitivity, which in turn implies transitivity. A group is \emph{imprimitive} if it is not primitive. If $\Omega = \Omega_1 \dcup \dots \dcup \Omega_k$ is a partition that is preserved by $\Gamma$, then $\{\Omega_1, \dots, \Omega_k\}$ is called a \emph{system of imprimitivity} or \emph{block system}, and the sets $\Omega_1, \dots, \Omega_k$ are called \emph{blocks}.

For $\omega \in \Omega$, we write $\Gamma_\omega = \{g \in \Gamma \colon g\omega = \omega\}$ for the \emph{point stabiliser} of $\omega$ in $\Gamma$, that is, all group elements that fix the point $\omega$. 
It can be shown that $\Gamma_\omega$ is a subgroup of $\Gamma$. 
Similarly, for $\omega_1, \dots, \omega_k \in \Omega$, we let $\Gamma_{(\omega_1, \dots, \omega_k)} = \Gamma_{\omega_1} \cap \dots \cap \Gamma_{\omega_k}$ be the pointwise stabiliser of the sequence $(\omega_1, \dots, \omega_k)$. For $U \subseteq \Omega$, let $\Gamma_{(U)} = \bigcap_{u \in U} \Gamma_u$.

\subsection{Graphs} All graphs studied in this paper are assumed to be simple and finite. 
As customary, we write $V(G)$ and $E(G)$ for the vertex and the edge set of a graph $G$, and let $|G|$ and $|E(G)|$ be the \emph{order} and \emph{size} of~$G$, respectively.
For $u,v \in V(G)$, we write $u \sim v$ if~$u$ and $v$ are adjacent in~$G$.
For $v \in V(G)$, we write $N_G(v)$ for the set of \emph{neighbours} of~$v$ in~$G$, that is, the vertices of $G$ adjacent to $v$. The complement of~$G$ is denoted by $\overline{G}$. For $U \subseteq V(G)$, let $G[U]$ be the subgraph of $G$ induced by $U$; for an induced subgraph $F$ of $G$ (or $U \subseteq V(G)$), we also write $G \setminus F$ (or $G \setminus U$) for $G[V(G) \setminus V(F)]$ (or $G[V(G) \setminus U]$, respectively).
We call $G$ \emph{$k$-regular} for some integer $k \geq 0$ if every vertex in $G$ has precisely $k$ neighbours, and \emph{regular} if it is $k$-regular for some $k \geq 0$.
\begin{definition}\label{def:srg}
A graph $G$ is \emph{strongly regular} with parameters $(v,k,\lambda,\mu)$ if it is $k$-regular of order $v$, and two distinct vertices $u,w$ have precisely $\lambda$ common neighbours if $u$ and~$w$ are adjacent, and precisely $\mu$ common neighbours if they are non-adjacent.  
We write $\operatorname{SRG}(v,k,\lambda,\mu)$ for the set of strongly regular graphs with parameters $(v,k,\lambda,\mu)$.
\end{definition}

The parameters satisfy the relation 
\begin{equation}\label{eq:stronglyregular}
k (k-\lambda-1) = (v-k-1) \mu.        
\end{equation}
In particular, for fixed $k$, this yields an upper bound on $v$.
A strongly regular graph has diameter 2, unless it is $sK_t$ for $s > 1$ or $t > 1$.
Strongly regular graphs were extensively studied in the literature. 
We refer to~\cite{BRO22} for a comprehensive overview.

Given a graph $G$, we write $\Aut(G)$ for its automorphism group. 
The graph $G$ is \emph{(vertex-) transitive} if $\Aut(G)$ acts transitively on $V(G)$, i.e., if for all $v,w \in V(G)$, there exists an automorphism of $G$ that maps $v$ to $w$. 
A \emph{rank~3 graph} is a transitive graph such that for every $v \in V(G)$, the point stabiliser $\Aut(G)_v$ of $v$ in $\Aut(G)$ has precisely three vertex orbits. 
These are then given by $\{v\}$, $N_G(v)$ and $V(G) \setminus (\{v\} \cup N_G(v))$.
By means of the classification of finite rank 3 groups, the finite rank 3 graphs are classified (see~\cite{BRO22,rk3}).

For a rank~3 graph $G$ of diameter$~2$ and $v \in V(G)$, the \emph{local graph} or \emph{first subconstituent} of $G$ at $v$ is the subgraph $G_1^v$ of $G$ induced by $N_G(v)$. 
We also say that $G$ is \emph{locally $G_1^v$}. 
The subgraph $G_2^v$ induced by the vertices at distance $2$ from $v$ is called the \emph{second subconstituent} of~$G$. 
By construction, we have $V(G) = \{v\} \dcup V(G_1^v) \dcup V(G_2^v)$. 
Moreover, the isomorphism type of $G_1^v$ and $G_2^v$ does not depend on the choice of $v$, so we usually omit the superscript.

For graphs $G$ and $F$, the \emph{lexicographic product} $G[F]$ has vertex set $V(G) \times V(F)$, with $(v,i)$ adjacent to $(w,j)$ if $v \sim w$ in $G$, or $v = w$ and $i \sim j$ in $F$. In particular, for $\ell \in \N$, the \emph{$\ell$-clique extension} of~$G$ is the graph $\hat{G} \cong G[K_\ell]$ with vertex set $[\ell] \times V(G)$ and $(i,v)$ adjacent to $(j,w)$ if $v \sim w$ or $i \neq j$ and $v = w$. That is, we replace every vertex by an $\ell$-clique and put all possible edges between two such cliques if the underlying vertices in $G$ are adjacent. 

\begin{definition}[Taylor double]\label{def:doubles}
The \emph{Taylor double} $D(G)$ of a graph $G$ is the graph on vertices $VD(G) := \{x_i \colon i \in \{0,1\},\, x \in V(G)\}$ and edges $\{x_i,y_j\}$ if $i = j$ and $x$ and $y$ are adjacent in $G$, or $i \neq j$ and $x$ and~$y$ are distinct and non-adjacent in~$G$.   
See Figure~\ref{fig:taylor_double_path} for an illustration.
Given a strongly regular graph $H$ with $k = 2 \mu$, its \emph{Taylor extension} $TH$ is the Taylor double of $H \dcup K_1$.
\end{definition}

For $n \in \N$, let $K_n$ denote the complete graph on $n$ vertices as is customary.
Let $\grid$ denote the \emph{$n \times n$ rook's graph} (or \emph{$n \times n$ lattice graph}), that is, the Cartesian product $K_n \bx K_n$. 
More generally, for $r,s \in \N$, let $L_{r,s}$ denote the \emph{$r \times s$ lattice graph} $K_r \bx K_s$, the line graph of the complete bipartite graph $K_{r,s}$.
For $m \geq 2$, let $T(m)$ denote the \emph{triangular graph}, the line graph of $K_{m}$.
Note that this graph has as vertices the subsets of size 2 of $[m]$ and two sets $S_1$ and $S_2$ are connected by an edge if $|S_1 \cap S_2| = 1$. 
The graph $T(m)$ is strongly regular with parameters $(m(m-1)/2, 2(m-2), m-2,4)$.
For simplicity, we call a graph \emph{complement-triangular} if its complement is a triangular graph.
The \emph{Clebsch graph} is the unique strongly regular graph with parameters $(16,5,0,2)$, the \emph{Schläfli graph} the unique strongly regular graph with parameters $(27,16,10,8)$.

\subsection{Two-graphs, switching, and Taylor doubles}
\label{background:two-graphs}
Graphs $G_1$ and $G_2$ on the same vertex set $X$ are \emph{switching equiva\-lent} if there is a subset~$Y$ of $X$ such that $G_1$ and $G_2$ have the same edges within or outside~$Y$ and complementary edges between $Y$ and
$X\setminus Y$. 
This is an equivalence relation whose equivalence classes are called \emph{switching classes} on $X$. 

A \emph{two-graph} is a pair $(X,\Delta)$ consisting of a set~$X$ and a collection~$\Delta$ of $3$-subsets of $X$ such that any $4$-subset of $X$
contains an even number of members of $\Delta$. 
If $G$ is a graph on the vertex set $X$,
and~$\Delta = \Delta(G)$ is the set of $3$-subsets of~$X$ which contain an odd number of edges of~$G$, then $(X,\Delta)$ is a two-graph (as with graphs, we sometimes commit a slight abuse of notation in simply writing $\Delta(G)$ for the two-graph $(X,\Delta(G))$, dropping explicit mention of the vertex set). 
It follows from this definition (and a clear yet insightful parity calculation) that graphs $G$ and $G^\prime$ on $X$ yield the same two-graph by this construction if and only if they are switching equivalent. A two-graph is \emph{non-trivial} if it is non-empty and not complete.

Switching-equivalent graphs also have the same Taylor double (see Definition~\ref{def:doubles} above) up to graph isomorphism. In fact, a graph $G$ can be considered as naturally embedded into its Taylor double $D(G)$ under the embedding $\delta: V(G) \rightarrow VD(G)$ with $x \mapsto x_0$. The image $\delta(G)$ is an induced copy of $G$ embedded transversally to the fibres of the canonical projection. As a useful notation we will refer to this transversal as $T_\emptyset := \delta(G) \subseteq VD(G)$. Meanwhile, by extension of the notation to any subset $S \subseteq X$, any associated transversal will be denoted by $T_S:=\{x_1 : x \in S\} \cup \{x_0 : x \notin S\}$. Then any switching of $G$ with respect to a subset $S \subseteq X$ obtaining a switching equivalent graph $G^\prime$ corresponds to selecting the transversal $T_S$, inducing a copy of $G^\prime$ in $D(G)$, in place of $T_\emptyset$, which induces a copy of $G$. In particular the graph induced on $T_X$ by $D(G)$ is an isomorphic copy of $G$ with the canonical involutive automorphism $\tau$ interchanging $x_0$ and $x_1$ for each $x$ in $X$ between these disjoint copies of $G$ in $D(G)$.

Also, the triples of $\Delta(G)$ correspond to triples of pairs in the Taylor double $D(G)$ on which the subgraph induced in $D(G)$ consists of two triangles (rather than a $6$-cycle, which in turn corresponds to non-edges of $\Delta(G)$). There is a canonical projection $\nu: VD(G) \rightarrow X$ given by $x_i \mapsto x$ for each $x \in X$, with fibers $\widetilde x$, from the Taylor double to $\Delta$.

This thus yields a correspondence between two-graphs on $X$, switching classes of graphs with vertex set $X$, and Taylor doubles of graphs with vertex set $X$. General background regarding two-graphs and switching classes can be found, e.g., in~\cite{Cam2gr1977,SEI73,taylor}.

Let $(X,\Delta)$ be a two-graph and $x\in X$.
There is a unique graph~$\Gamma_x$ on $X$ in the corresponding switching class in which
$x$ is an isolated vertex. This graph has an edge $\{y,z\}$ if and only if
$\{x,y,z\}\in \Delta$; it is obtained from an arbitrary graph in the switching
class by switching with respect to the set of neighbours of $x$.
Let $\Delta(x)$ be the graph induced on $X \setminus \{x\}$ by $\Gamma_x$.
Any partial automorphism of $(X,\Delta)$ which fixes the vertex $x$ induces
a partial automorphism of $\Delta(x)$, and conversely any partial automorphism of
$\Delta(x)$, extended to fix $x$, is a partial automorphism of $(X,\Delta)$.

\subsection{Geometries defined by forms}\label{sec:geometries}
Many rank~3 graphs stem from finite geometries. 
In our treatment, however, we mostly work with the parameter sets and some special properties rather than with the detailed geometric description of the graph.
Nevertheless, we include a short overview on vector spaces and their geometries for completeness, but it will be kept rather brief.

Let $V$ be a vector space over a field $F$. 
For a subset $S$ of $F$ and $M \subseteq V$, set $\langle M \rangle_S$ to be the set of finite linear combinations of the elements in~$M$ with coefficients in~$S$.
The corresponding \emph{projective space} $P(V)$ is the geometry whose points are the $1$-di\-men\-sional subspaces of $V$, and whose subspaces are the point sets corresponding to subspaces of
arbitrary dimension.

As customary, $\GL(V)$ denotes the general linear group of $V$, i.e., the group of invertible linear maps. 
We are mainly concerned with the case $V = \F_q^n$ for a prime power $q$ and $n \in \N$. 
As customary, we write $\GL_n(q) = \GL(\F_q^n)$. 
Let $\AGL_n(q)$ denote the affine linear group, i.e., the group generated by $\GL_n(q)$ together with the translations $t \colon \F_q^n \to \F_q^n,\, x \mapsto x +b$ for $b \in \F_q^n$.
Let $\GammaL_n(q)$ denote the general semilinear group, that is, the group $\GL_n(q)$ extended by the field automorphisms of $\F_q$, and
$\AGammaL_n(q)$ the affine semilinear group. 
Denote by $\PGL_n(q)$, $\PSL_n(q)$, and $\PGammaL_n(q)$ the corresponding projective linear, special linear, and semilinear groups, respectively.
The group $\PSigmaL_n(q)$ is $\PSL_n(q)$, extended by the field automorphisms of $\F_q$.
For a description of these groups, we refer to~\cite{HUP67} and~\cite{TAY92}.

Now let $V$ be an arbitrary vector space over a field $F$. 
A \emph{bilinear form} on $V$ is a function $b \colon V\times V\to F$ which is linear
in each variable. It is \emph{non-degenerate} if the condition that $b(v,w) =0$ for all $w \in V$ implies that $v = 0$, and
similarly with $v$ and $w$ interchanged.
It is \emph{alternating} if $b(v,v) = 0$ for all $v \in V$.
A non-degenerate alternating bilinear form is called a \emph{symplectic form}. 
A vector space carrying a symplectic form has even dimension.
If $b$ is a symplectic form on a vector space $V$, then $\Sp(V)$ denotes the \emph{symplectic group} on $V$, that is, all elements $f \in \GL(V)$ such that $b(f(u),f(v)) = b(u,v)$ for all $u,v \in V$.
For a prime power $q$, we let $\Sp_{2m}(q)$ be the symplectic group in dimension~$2m$ over $\F_q$, and $\PSp_{2m}(q)$ the corresponding projective group. 

A symplectic form defines a symplectic geometry as follows: The points are
those of $P(V)$, and the subspaces are those corresponding to subspaces of $V$
on which the form $b$ is identically zero. The \emph{symplectic graph} has
the points as vertices, with an edge $\{v,w\}$ if $\langle v,w\rangle$ is a
subspace of the symplectic geometry (equivalently, $b(v,w)=0$). It is a
rank~$3$ graph (its automorphism group contains the group induced by invertible
linear maps on $V$ which preserve the form $b$).
We denote the symplectic graph defined on $\F_q^{2m}$ by $\Sp_{2m}(q)$.
It will be clear from the context whether the graph or the group is meant.
For further details on symplectic geometries and groups, we refer, for instance, to~\cite[Section~8]{TAY92} and~\cite[Section~2.5]{BRO22}.

Unitary and orthogonal geometries and graphs can be defined by a similar
procedure. 
Instead of an alternating bilinear form, in the unitary space we
use a \emph{Hermitian form} (one which is linear in the first argument and
semilinear in the second, meaning $b(v,cw)=c^\sigma b(v,w)$, where $\sigma$ is
an automorphism of $F$ of order $2$). 
In the finite case, this requires $|F|$
to be a square, say $q=r^2$, and $\sigma$ is the $r$th power map. 
For the geometry, we restrict to points $\langle v\rangle$ of projective space for
which $b(v,v)=0$; again we obtain a rank~$3$ graph, called the \emph{unitary graph} and denoted by $U_n(r)$ (so $U_n(r)$ is defined over the field $\F_{r^2}$).
For a description of these graphs, we refer to~\cite[Section~2.7]{BRO22}.
For $r = 2$, we similarly obtain another family of rank~3 graphs called $\NU_n(2)$ by instead considering the points $v$ with $b(v,v) \neq 0$.
See~\cite[Section~3.1.6]{BRO22} for a description of these graphs.

Orthogonal geometries are a little more complicated. We take a \emph{quadratic
form} $Q$ on $V$: this is a function $Q \colon V\to F$ such that
\begin{itemize}
\item[(a)] $Q(cv)=c^2Q(v)$;
\item[(b)] $Q(v+w)=Q(v)+Q(w)+b(v,w)$, where $b$ is bilinear.
\end{itemize}
We say that $Q$ is \emph{non-singular} if, whenever for $v \in V$, we have $Q(v)=0$ as well as $b(v,w) = 0$ for all $w \in V$, it follows that $v = 0$.
In odd characteristic, the projective quadrics are of one type in odd dimension and two types, $+$ and $-$, in even dimension.
See~\cite[Section~2.6]{BRO22} for further details.
In the case $|F|=3$, we obtain further rank~$3$ graphs by using instead the points $\langle v\rangle$ with $Q(v)=1$, or with
$Q(v)=2$.
The corresponding graph defined over $\F_3^n$ is denoted by $\NO_n(3)$ (or $\NO_n^\varepsilon(3)$ with $\varepsilon \in \{+,-\}$ in even dimension $n$). 
We refer to~\cite[Sections~3.1.3 and~3.1.4]{BRO22} for a description of its properties.

Characteristic $2$ behaves a little differently. 
In this case, the form $b$ obtained by polarisation (as in (b) above) is alternating, and we require it to be non-degenerate, obtaining
two geometries and graphs for every even dimension (there are two inequivalent quadratic forms for each
symplectic form $b$) which are subgraphs of the symplectic graph.
The corresponding graphs defined over $\F_q^{2m}$ will be denoted by $O^+_{2m}(q)$ and $O^-_{2m}(q)$, respectively.
For $q \in \{4,8\}$ and $m \geq 1$, we obtain an additional family $\NO_{2m+1}^\varepsilon(q)$ ($\varepsilon \in \{+,-\}$) of rank~3 graphs. 
Again, let $Q$ be a quadratic form on $\F_q^{2m+1}$. 
The set of non-singular hyperplanes splits into two parts. 
The graph $\NO_{2m+1}^\varepsilon(q)$ is defined on one part, and two hyperplanes $x,y$ are adjacent if the restriction $Q|_{x \cap y}$ is degenerate. 
See~\cite[Section~3.1.4]{BRO22} for a precise description (and~\cite[Section~3.1.2]{BRO22} for the related binary family $\NO_{2m}^\varepsilon(2)$).

Associated to a non-singular quadratic form $Q$ defined over $\F_q^{2m}$ (where $q$ is an arbitrary prime power and $m \geq 1$) of type $\varepsilon \in \{+,-\}$, there is another family of rank~3 graphs, called $\VO_{2m}^\varepsilon(q)$ (and $\VO_{2m+1}(2)$ in odd dimension over $\F_2$).
In contrast to the above graphs, whose vertex sets are subsets of the underlying projective geometry, the vertex set of $\VO_{2m}^\varepsilon(q)$ is the full vector space $\F_q^{2m}$.
Two vertices $u,w \in \F_q^{2m}$ are adjacent if $Q(u-w) = 0$.
See~\cite[Section~3.3.1]{BRO22} for a description of these graphs. 

\subsection{EPPA witnesses and Ramsey numbers} 
Let $G$ be a finite graph. 
An isomorphism between induced subgraphs of~$G$ is called a \emph{partial automorphism}.
A graph $H$ is called an \emph{EPPA witness} for~$G$ if~$G$ is isomorphic to an induced subgraph of $H$ and every partial automorphism of that copy of $G$ extends to an automorphism of~$H$.
\leaninterfaceat{EPPAIII/EPPA/Definitions.lean}{41}%
For a graph $H$, let $\kappa(H)$ denote the maximal order of an induced subgraph $G$ of $H$ for which $H$ is an EPPA witness. 
We write~$\ep$ for the class of finite graphs~$H$ with $\kappa(H) \geq |H|/2$. 
A graph that is its own EPPA witness is called \emph{homogeneous} (some authors also use the term \emph{ultrahomogeneous}).  
Similarly, a two-graph $(X,\Delta)$ is \emph{homogeneous} if every partial automorphism of $(X,\Delta)$ can be extended to an automorphism.

We also require bounds for some Ramsey numbers (see~\cite{ramsey_survey}). 
In the table below, a graph on at least $R(k)$ vertices contains a clique or independent set of size $k$.

\[\begin{array}{|c|rrr|}
\hline
k & 3 & 4 & 5 \\
\hline
R(k) & 6 & 18 & 48 \\
\hline
\end{array}\]

The use to which we put this is as follows. 

\begin{Remark}\label{rem:Ramsey}
Let $H$ be a graph which is an EPPA witness for an induced subgraph $G$ on~$n$ vertices. If $G$ contains either a clique or an independent set of size $k$, then the group of automorphisms of this subgraph is the symmetric group  $S_k$; its elements are partial automorphisms of~$G$, and
so extend to automorphisms of~$H$. 
Thus $\Aut(H)$ contains a section isomorphic to $S_k$, so $k!$ divides $|\Aut(H)|$.
If $n \geq R(k)$, then $G$ contains a clique or an independent set of size $k$ by Ramsey's Theorem. 
\end{Remark}

\begin{Remark}\label{rem:sectionwreath}
Assume that $H$ is an EPPA witness on $2m$ vertices of a subgraph $G$ on~$m$ vertices and assume that $G$ is a disjoint union of $t$ cliques of size $s$ or the complement thereof. 
As in Remark~\ref{rem:Ramsey}, it follows that $\Aut(H)$ contains a section isomorphic to $S_s \wr S_t$. 
Note that $\max\{s,t\} \geq \sqrt{m}$ and thus $\Aut(H)$ contains a section isomorphic to $S_{\lfloor \sqrt{m} \rfloor}$. 
In particular, $\lfloor \sqrt{m} \rfloor!$ divides $|\Aut(H)|$.
\end{Remark}

\subsection{Computational techniques}\label{sec:computer}
For small candidate EPPA witnesses $H$, we use a computer program to determine the subgraphs $G$ for which $H$ is an EPPA witness. 
The program takes as input the graph $H$ (optionally annotated with vertex coordinates for visualisation) and the generators of its automorphism group $\Aut(H)$. Induced subgraphs are represented internally as bitsets (bitmaps).
The program maintains the following data structures:
\begin{itemize}
    \item A queue $Q$ of subgraphs to be processed, facilitating a breadth-first search (BFS).
    \item A set $\mathcal{V}$ of visited subgraphs known to satisfy the EPPA property, implemented as a hash table.
    \item A set $\mathcal{F}$ of subgraphs known to fail the EPPA property, implemented as a hash table.
    \item A list $\mathcal{R}$ of unique subgraphs satisfying the EPPA property, stored as a vector.
\end{itemize}
Exploiting the vertex-transitivity of $H$, the search is initialized by adding the singleton subgraph induced by $\{0\}$ to $Q$ and $\mathcal{V}$. Subgraphs in $Q$ are processed in increasing order of size. For a given subgraph $G \in Q$, the program considers every one-vertex extension $G' = G \cup \{v\}$ for $v \notin G$ and performs the following:
\begin{enumerate}
    \item \textbf{Isomorphism Filtering:} If $G'$ is already present in $\mathcal{V}$, it is ignored. This check rules out duplicates up to the action of $\Aut(H)$.
    \item \textbf{Failure Inheritance:} The program checks if any subset of $G'$ containing the new vertex $v$ is present in the failure set $\mathcal{F}$. If so, $G'$ cannot satisfy the EPPA property, and the program proceeds to the failure handling step (Step 5).
    \item \textbf{Extension Property Check:} The program verifies if every partial automorphism of $G'$ extends to $\Aut(H)$. This is done by recursively attempting to complete a partial mapping $f$. For each mapping:
    \begin{itemize}
        \item The program first attempts to extend $f$ to a larger mapping using only vertices within $G'$. If such an extension exists, the check recurses.
        \item If the current partial mapping cannot be extended further within $G'$, the program checks whether the subgraph of $H$ induced by the union of its domain and image is in $\mathcal{V}$. If so, the mapping extends to an automorphism of $H$.
        \item Otherwise, the program performs a global backtracking search on $H$ to find a valid extension.
    \end{itemize}
    If any partial automorphism fails to extend to $\Aut(H)$, $G'$ is sent to Step 5.
    \item \textbf{Success Handling:} If $G'$ satisfies the property, it is added to $\mathcal{R}$ and $Q$. The graph~$G'$ and all its images under $\Aut(H)$ are added to $\mathcal{V}$.
    \item \textbf{Failure Handling:} If $G'$ fails, it and its images under $\Aut(H)$ are added to $\mathcal{F}$ to prune future search branches. \label{step:failed}
\end{enumerate}
Once $Q$ is exhausted, the program prunes $\mathcal{R}$ to identify inclusion-maximal subgraphs. The final output consists of unique representatives for these maximal subgraphs, filtered up to isomorphism. The source code of the solver, the input data, and scripts reproducing our computational checks and figures are available in the accompanying repository~\cite{EPPAIIILean2026}.
The \href{https://github.com/janhubicka/EPPA-III/wiki/Computational-Tools}{computational tools wiki page} documents the tester, its input formats, regression tests, and instructions for reproducing the figures and catalogue checks.
The \href{https://janhubicka.github.io/EPPA-III/}{interactive EPPA witness catalogue} provides access to the computed inclusion-maximal EPPA subgraphs of vertex-transitive hosts and supports searches by induced subgraph and occupancy. The website displays the current range of verified orders.

The ancillary files accompanying the arXiv version include both C++ EPPA testers, a Python script for recognising the cases of Theorem~\ref{thmintro:classification} for a given pair $(H,G)$, tools for processing the AllTrans catalogue~\cite{HoltRoyle2020,RoyleHoltAllTrans2020}, and a snapshot of the computed catalogue through the orders listed in its index. The accompanying \texttt{README.txt} describes the use of these tools, and \texttt{PROVENANCE.txt} records the exact software and data revisions.
\subsubsection{Performance and Scalability}
The program is practical for graphs up to approxima\-tely~72 vertices. The primary limitation is the memory required for the hash table $\mathcal{V}$, which grows rapidly with the size of $\Aut(H)$. For the Schläfli graph, the program completes the search in approximately 1m 20s on an AMD Ryzen 7 PRO 4750U. In this case, $\mathcal{R}$ contains 1,068 subgraphs, $\mathcal{F}$ contains 2, and $\mathcal{V}$ reaches 8,585,178 entries.
The pruning optimizations are highly effective: the check against $\mathcal{F}$ prevents exhaustive searches 17,131 times, and the $\mathcal{V}$ cache inside the extension check succeeds over 153 million times. The search is most demanding for highly symmetric graphs where $\mathcal{F}$ grows slowly; however, the program remains practical for larger, less symmetric graphs where the EPPA condition $2|G| \geq |H|$ is not necessarily satisfied.

We used Gemini AI to produce vertex coordinates aiding visualisations of Johnson and Schläfli graphs.

\part{All those small EPPA witnesses}\label{part:II}

\section{The roadmap}\label{sec:ranks}

The following result sets the scene for the landscape of our classification of small EPPA witnesses and the strategy of its proof. %

\begin{Proposition}
\label{prop:rank3}
Let $G$ be a graph on $n$ vertices, and $H$ a transitive EPPA witness for~$G$. 
Suppose that $H$ has at most $2n$ vertices and that, if~$H$ has precisely $2n$ vertices, $H$ is primitive. Then $H$ is a clique, an independent set, or a rank~3 graph.
\end{Proposition}
\leanverifiedat{EPPAIII/BlockSystems/SmallHostRankThreeStatement.lean}{29}%

\begin{proof} 
First assume $|H| < 2n$.
We use an argument analogous to the proof of \cite[Theorem~1.2]{BW25}, employing the following variant of Neumann's Separation Lemma \cite{nsl}:

\emph{Let $A$ and $B$ be subsets of the domain of a transitive permutation group $\Gamma$ of degree $m$. If $|A|\cdot|B|<m$, there exists $g\in \Gamma$ such that $gA\cap B=\emptyset$.}

In the given situation, we have $|V(H)\setminus V(G)|<|H|/2$. 
By the above, if $A \subseteq V(H)$ with $|A|\le 2$, there exists $g\in\Aut(H)$ such that $gA \cap (V(H)\setminus V(G))=\emptyset$; in other words, $gA\subseteq V(G)$.
Now let $X$ and $Y$ be subsets of $V(H)$ with $|X|\le 2$, and $f \colon X\to Y$ be a partial automorphism. 
By the above, there exist $g_x, g_y \in \Aut(H)$ with $g_x X \subseteq V(G)$ and $g_y Y \subseteq V(G)$. 
Consider the partial automorphism $g_y fg_x^{-1} \colon g_xX \to g_yY$ of $G$ and let $\alpha \in \Aut(H)$ be an extension. 
Then $g_y^{-1} \alpha g_x \in \Aut(H)$ extends $f$.
Thus $H$ is transitive on ordered edges and non-edges. 
In particular, if $H$ is not a clique or an independent set, it is a rank~3 graph.

Now assume $|H| =2n$. 
In this case, we additionally assume that $\Aut(H)$ acts primitively.
We may assume that $H$ is neither a clique nor an independent set. 
It is easily seen that the ordered edges of $G$ lie in a single orbit of $\Aut(H)$, similarly for the ordered non-edges.
Assume that~$H$ has an orbit $E$ on unordered edges with no edge contained in $G$. 
As~$H$ is transitive, the vertices in~$G$ are incident to edges in $E$, and each of these edges must have the other end vertex in $V(H) \setminus V(G)$. 
As~$G$ contains precisely half of the vertices in $H$, by a counting argument, every edge of $E$ has one end in $V(G)$ and the other in $V(H) \setminus V(G)$.
This means that the spanning subgraph $H_E = (V(H), E)$ is bipartite.
But then any automorphism of $H$ preserves the resulting partition if $H_E$ is connected, and otherwise the connected components of $H_E$, which is a contradiction to $\Aut(H)$ acting primitively.
Thus~$H$ has a single orbit on ordered edges.
Similarly, we argue for the ordered non-edges, so $H$ is a rank~3 graph.
\end{proof}

\begin{Remark}
In the situation of Proposition~\ref{prop:rank3}, the assumption that~$H$ is transitive is automatically satisfied if~$H$ is an EPPA witness of minimal order for $G$ (see~\cite[Section~4]{BW25}).
\end{Remark}

Proposition~\ref{prop:rank3} suggests distinguishing two cases: 

\begin{itemize}
\item \textbf{Rank~3 case} Here, we assume that $|H| < 2 |G|$ or $H$ is \emph{primitive}.
In this case, we exploit the classification of the primitive rank~3 graphs to determine all possibilities.
\item \textbf{Imprimitive double cover case} 
Here, we require that $|H| = 2|G|$ and that $H$ is non-homogeneous and \emph{imprimitive} (i.e., not primitive). 
We further distinguish two subcases: 
\begin{enumerate}
    \item If $G$ is not homogeneous, we show that $H$ is a Taylor double of $G$, possibly with an additional matching within the blocks.
    \item If $G$ is homogeneous, we show that $H$ is a generalised clique cover of $G$ (see Definition~\ref{def:generalizedcover}) or one of the imprimitive sporadic cases arises.
\end{enumerate}
\end{itemize}

In the remainder of Part II, we study the different small (non-homogeneous) EPPA witnesses that appear in Theorem~\ref{thmintro:classification}. 
Apart from small sporadic examples, the rank~3 case boils down to studying EPPA witnesses that are triangular graphs, which we do in Section~\ref{sec:triangular}. 
In Section~\ref{sec:imprimitive}, we study the corresponding graphs in the imprimitive double cover case.
In Part III, we then show that the list of graphs described in Part II is exhaustive. 
Again, we distinguish between the imprimitive double cover case (Section~\ref{sec:imprimitive_class}) and the rank~3 case (Sections~\ref{sec:generaltechniques} and~\ref{sec:classification}).

\section{Triangular EPPA witnesses}\label{sec:triangular}

In this section, we study graphs admitting a triangular graph $T(n)$ as an EPPA witness. 
Throughout, we assume $n \geq 2$. 
Recall that the vertices of $T(n)$ are the 2-sets from $[n]$ such that $u,v \in \binom{[n]}{2}$ are adjacent if and only if $|u \cap v| = 1$.  

The graph $T(n)$ is the line graph of the complete graph $K_n$, and every induced subgraph~$G$ of $T(n)$ is the line graph of a graph $G'$ on $n$ vertices.
There are two possible types of triangles $uvw$ in $G$: either we have $u \cap v \cap w = \emptyset$, or $|u \cap v \cap w| = 1$.
If $G'$ contains a triangle $abc$, then~$G$ contains the triangle $uvw$, where $u = \{a,b\}$, $v = \{b,c\}$, and $w =  \{a,c\}$, and $u \cap v \cap w = \emptyset$. 
Conversely, it is easily seen that every triangle $uvw$ of $G$ with $u \cap v \cap w = \emptyset$ arises in this way from a triangle in $G'$. 

If $G$ is an induced subgraph of $T(n)$ for which $T(n)$ is an EPPA witness, then $G$ cannot contain triangles $uvw$ and $u'v'w'$ with $u \cap v \cap w = \emptyset$ and $|u' \cap v' \cap w'| = 1$ as one cannot be mapped to the other by an automorphism of $T(n)$. 

In the following, we therefore distinguish between the case where $G'$ contains a triangle and the case where $G'$ is triangle-free.
We begin with the case that $G'$ contains a triangle.

\begin{Remark}[Line graphs of graphs containing a triangle]\label{rem:unfocussed}
Let $G$ be a subgraph of $T(n)$ for which $T(n)$ is an EPPA witness, and suppose that $G$ is a line graph of a graph containing a triangle.
By the above, $G$ does not contain a triangle $uvw$ with $u \cap v \cap w\neq \emptyset$. 
Hence for every $i \in [n]$, there exist at most two vertices of~$G$ whose corresponding sets contain $i$.
This implies $|G| \leq n$.
\end{Remark}

In the following, we therefore focus on the case that $G$ is the line graph of a triangle-free graph.
We first prove the following theorem:

\begin{theorem}\label{thm:triangularsubgraphs}
\label{thm:foctri}
Let $n \geq 2$.
 Suppose $G$ is an induced subgraph of $T(n)$ that is a line graph of a triangle-free graph.
 Then $T(n)$ is an EPPA witness for $G$.
\end{theorem}
\leanpartialat{EPPAIII/Primitive/Triangular.lean}{145}%

Note that induced subgraphs of line graphs of (triangle-free) graphs on $n$ vertices are themselves line graphs of (triangle-free) graphs on $n$ vertices.
In the proof, we use the following folklore result.

\begin{lemma}\label{lemma:auxlemma}
Let $A_1,\ldots,A_n$ and $B_1,\ldots,B_n$ be subsets of a finite set~$X$.
Suppose that $\left|\bigcap_{i\in I}A_i\right|=\left|\bigcap_{i\in I}B_i\right|$
for all $I\subseteq [n]$. Then there is a permutation of $X$ mapping
$A_i$ to $B_i$ for $1\le i\le n$. 
\end{lemma}
\leanverifiedat{EPPAIII/Primitive/IntersectionProfiles.lean}{82}%

\begin{proof}[Proof of Theorem~\ref{thm:triangularsubgraphs}]
We call a clique on vertices $u_1, \dots, u_k$ in $T(n)$ \emph{focussed} if $u_1 \cap \dots \cap u_k \neq \emptyset$. 
By the above, $G$ contains only focussed triangles since it is the line graph of a triangle-free graph.
 Suppose that $p \colon A \to B$ is a partial automorphism of $G$.
 Let $a_1,...,a_k$ be an enumeration of $A$ and $b_1=p(a_1),...,b_k=p(a_k)$ the respective enumeration of $B$. 
 As~$G$ has only focussed triangles, note that for any $I \subseteq [k]$ of cardinality at least~2, $\left|\bigcap_{i\in I}a_i\right| = 1$ only if $\{a_i\}_{i\in I}$ induces a focussed clique in $G$. 
 Otherwise $\left|\bigcap_{i\in I}a_i\right| = 0$ and $\{a_i\}_{i\in I}$ does not induce a clique. 
 Both conditions are preserved by the partial automorphism~$p$ as all the cliques in $G$ are focussed. So $\left|\bigcap_{i\in I}a_i\right| = \left|\bigcap_{i\in I}b_i\right|$. 
 The same equality holds for $|I| \in \{0,1\}$.
 By Lemma~\ref{lemma:auxlemma} there is a permutation of $[n]$ extending~$p$, and this yields an automorphism of $T(n)$.
\end{proof}

An important family of subgraphs with this property are lattice graphs:

\begin{lemma}\label{lemma:latticeintriangular}
For $n,r,s \in \N$ with $r+s \leq n$, $T(n)$ has an induced subgraph isomorphic to $L_{r,s}$ for which it is an EPPA witness.
\end{lemma}
\leaninterfaceat{EPPAIII/Primitive/Triangular.lean}{145}%

\begin{proof}
It is easy to see that the subgraph $G$ of $T(n)$ induced by the vertices $\{a,b\}$ with $a \in [r]$ and $b \in \{r+1,\dots,r+s\}$ is isomorphic to $L_{r,s}$.
As $G$ is the line graph of $K_{r,s}$, $T(n)$ is an EPPA witness for~$G$ by Theorem~\ref{thm:triangularsubgraphs}.
\end{proof}

An important consequence of Lemma~\ref{lemma:latticeintriangular} is the following family of EPPA witnesses for $n \times n$-rook's graphs:

\begin{Corollary}\label{cor:counterexamplerooks}
Let $n \in \N$. 
The graph $T(2n)$ is an EPPA witness for the $n\times n$ rook's graph~$R_n$.
\end{Corollary}
\leaninterfaceat{EPPAIII/Primitive/Triangular.lean}{145}%

Note that $T(2n)$ has $2n^2-n$ vertices, whereas $R_n$ has $n^2$ vertices. 
In particular, for $n \geq 4$, the $n \times n$-rook's graphs form an infinite family of counterexamples to the following conjecture:

\begin{Conjecture}[{\cite[Conjecture~4.15]{BW25}}]
Every finite graph on $n$ vertices is a subgraph of a homogeneous graph, or its minimal EPPA witness has $\Omega(n^2)$ vertices.  
\end{Conjecture}

As a converse of Lemma~\ref{lemma:latticeintriangular}, the next theorem shows that if~$G$ is a sufficiently large triangle-free induced subgraph of $T(n)$, then $G$ is an induced subgraph of a lattice graph in $T(n)$. 
In this sense, the (induced) lattice graphs in $T(n)$ are the maximal graphs for which $T(n)$ is an EPPA witness.

\begin{theorem}\label{thm:latticesintriangular}
Let $G$ be an induced subgraph of $T(n)$ of order at least $\lfloor n^2/4 \rfloor - \lfloor n/2 \rfloor + 2$. 
If~$G$ is the line graph of a triangle-free graph, then $G$ is an induced subgraph of a lattice graph $L_{r,s}$ with $r+s \leq n$ in $T(n)$. 
\end{theorem}
\leanexternal{the density-to-bipartiteness step uses the cited KOR21 theorem; the embedding-specific triangular representation is separate}%

\begin{proof}
Let $G'$ be the triangle-free graph whose line graph is $G$.
Then~$G'$ has at least $\lfloor n^2/4 \rfloor - \lfloor n/2 \rfloor + 2$ edges. 
By \cite[Theorem~1.1]{KOR21}, $G'$ is bipartite, so a subgraph of a complete bipartite graph $K' \cong K_{r,s}$ with $r+s \leq n$.
It follows that~$G$ is an induced subgraph of the line graph of $K'$, that is, of $L_{r,s}$.
\end{proof}

\begin{Remark}
Theorem~\ref{thm:latticesintriangular} is false without the bound on the number of edges in $G$. 
As an example, consider the triangular graph $T(5)$, the complement of the Petersen graph. 
The subgraph $G$ induced by the vertices $\{1,2\}$, $\{2,3\}$, $\{3,4\}$, $\{4,5\}$ and $\{1,5\}$ is a 5-cycle, which is not an induced subgraph of a lattice graph in $T(5)$.
\end{Remark}

This yields the following characterisation:

\begin{Corollary}\label{cor:triangulartrianglefree}
Let $n \geq 5$, $H = T(n)$, and let $G$ be a subgraph of $H$ with $|G| \geq |H|/2$. 
Then~$H$ is an EPPA witness for $G$ if and only if $G$ is the line graph of a triangle-free graph on $n$ vertices.
\end{Corollary}
\leanverifiedat{EPPAIII/Primitive/TriangularAbstract.lean}{310}%

\begin{proof}
If $G$ is the line graph of a triangle-free graph, then $H$ is an EPPA witness for $G$ by Theorem~\ref{thm:triangularsubgraphs}. 
Now assume that $H$ is an EPPA witness for $G$. 
If $n \geq 6$, then $|G| > n$ and thus~$G$ is the line graph of a triangle-free graph by Remark~\ref{rem:unfocussed}.
For $n = 5$, $H$ is the complement of the Petersen graph, and we check directly that the maximal graphs on at least 5 vertices for which $H$ is an EPPA witness are $C_5$ and the complement of $C_6$ (see Figure~\ref{fig:petersen}), both of which are line graphs of triangle-free graphs on $5$ vertices.
\end{proof}

This settles the triangular case (case (2)) of Theorem~\ref{thmintro:classification}.

\begin{Example}\label{ex:kappatriangular}
Lemma~\ref{lemma:latticeintriangular} and Theorem~\ref{thm:latticesintriangular} yield 
\[
\kappa(T(n)) = \begin{cases}
|T(n)| = n (n-1)/2 &n \in \{2,3,4\},\\
m^2 & n = 2m \text{ for some } m \geq 3,\\
m(m+1) & n = 2m+1 \text{ for some } m \geq 2.
\end{cases}
\]
\end{Example}

\section{The imprimitive case}\label{sec:imprimitive}

In this section, we consider the imprimitive case (see Lemma~\ref{lemma:doublecover} in Section~\ref{sec:when_taylor_double} below) and prove Theorem~\ref{theorem:imprimitive}.
In Section~\ref{sec:uh2graphs}, we prove the equivalence of (2), (3), and (4) in Theorem~\ref{theorem:imprimitive}. 
In particular, we classify the finite homogeneous two-graphs. 
In Section~\ref{sec:doublecoveriseppawitness} we prove via considering the associated two-graph, that if a Taylor double $H$ is an EPPA witness for some non-homogeneous $G$ in its associated switching class, it is in fact an EPPA witness for every graph in the switching class.
This establishes the equivalence of (1) and the remaining statements. 

\subsection{Homogeneous two-graphs}\label{sec:uh2graphs}

All two-graphs in this section are finite.
Our first result shows that the homogeneous two-graphs have an important role in the theory of EPPA witnesses. The main tool is an extension of a result of Mallows and Sloane~\cite{ms}. They
showed that the number of two-graphs on $n$ points is equal to the number of even graphs on~$n$ vertices (up to isomorphism). A key result in the proof was the following rather surprising theorem (see also~\cite[Theorem~3.4]{Cam2gr1977} for a direct conceptual proof of it).

\begin{theorem}[Mallows and Sloane \cite{ms}]\label{thm:mallowssloane}
Let $f$ be an automorphism of a two-graph $(X,\Delta)$. Then there is a graph
$G$ in the switching class associated with $\Delta$ such that $f$ is an
automorphism of $G$.
\label{t:ms}
\end{theorem}
\leanverifiedat{EPPAIII/TwoGraphs/PartialSwitchInjection.lean}{59}%

The result we need is an extension of this to partial automorphisms:

\begin{lemma}
Let $f$ be a partial automorphism of a two-graph $(X,\Delta)$. Then there is a graph~$G$ in the switching class associated with~$\Delta$ on the set $X$ such that $f$ is a partial automorphism of $G$.
\label{lemma:gtg}
\end{lemma}
\leanverifiedat{EPPAIII/TwoGraphs/PartialSwitchInjection.lean}{24}%

\begin{proof}
We consider the structure on $X$ given by iteration of~$f$, an oriented graph with edges $(f^{i}x, f^{i+1}x)$ for any $x \in X$ and  $i \geq 0$. This consists of
a number of disjoint paths and cycles of the form $(x,fx,f^2x,\ldots)$, the latter occurring when the image of an iterate of $f$ always lies in the domain of $f$, whereas the end of a path occurs when some image under iterating $f$ leaves the domain. We handle the cycles first using Theorem~\ref{thm:mallowssloane}, and add the
remaining points one at a time.

For each $x\in X$, we let $\widetilde x$ be the
set of two vertices of the Taylor double above $x$. 
For $x\ne y$,
both edges and non-edges form matchings between $\widetilde x$ and~$\widetilde y$.
The graphs in the switching class are all those induced on the set consisting
of one of each pair $\widetilde x$ for $x\in X$: each graph appears twice,
corresponding to complementary choices.

Let $Y$ be the set of periodic points of $f$ (those lying in cycles). Then, as $Y \subseteq \dom{f} \cap \ran{f}$, we see that $f$
is an automorphism of the induced two-graph on $Y$; so by Theorem~\ref{t:ms},
there is a graph in the switching class of $(Y,\Delta|_Y)$ which admits $f$
as an automorphism.
Now suppose that $(x^0,x^1,\ldots,x^m)$ is a directed path with $fx^{i-1}=x^i$.
We add these points one at a time ensuring that the resulting graph is in the
switching class induced on the corresponding set of points of $X$.
For $x^0$, we are free to choose either of the points in $\widetilde{x^0}$.

Suppose that we have chosen the representatives in $x^0,\ldots,x^{i-1}$. Put
$x=x^{i-1}$ and $y=x^i$, so that $fx=y$. We have to choose which of the two
vertices in $\widetilde y$ to add. If the domain of the partial map constructed so far is empty, either representative works and the induction step is immediate; otherwise proceed as follows.
Choose a vertex $u$ in the domain of $f$ (as so far defined). Now of the two points in $\widetilde y$, one of them has the
same relation to $fu$ as $x$ does to $u$; we choose this one to be our
representative for $y$. We have to show that, if $z$ is any other vertex in
the domain of $f$, then $y$ has the same relation to $fz$ as $x$ does to~$z$.
To show this, consider the $3$-sets $\{x,u,t\}$ and $\{y,fu,ft\}$. Since $f$
acting on~$X$ is a partial automorphism of the two-graph, either both of these
triples belong to $\Delta$, or neither does.

Suppose first that both triples belong to $\Delta$. Since the graph so far
constructed lies in the switching class of the induced subgraph, we see that
an odd number of the edges $\{x,u\}$, $\{x,t\}$ and $\{u,t\}$ belong to the
graph $G$, and similarly for the edges $\{y,fu\}$, $\{y,ft\}$ and $\{fu,ft\}$.
But since $f$ is a partial automorphism of the graph so far constructed, we
see that the edge/nonedge status of $\{u,t\}$ and $\{fu,ft\}$ are the same.
Also, the edge/nonedge status of $\{x,u\}$ and $\{y,fu\}$ are the same, by
choice of $u$. So the edge/nonedge status of $\{x,t\}$ and $\{y,ft\}$ are 
the same. But this means that extending the partial automorphism to map $x$ to~$y$ preserves edges containing $y$, so is still a partial automorphism.

The argument is almost identical if $\{x,u,t\}$ and $\{y,fu,ft\}$ are
non-edges. So the inductive step works. Repeat this for each directed path in the action of $f$.

Finally, we have chosen one of each pair $\widetilde x$ for $x$ in the domain or
range of $f$; we extend by arbitrary choices to the remaining points $x\in X$.
We finally obtain a graph $G$ in the switching class of $\Delta$ for which $f$
is a partial automorphism.
\end{proof}

Two distinct vertices of a graph $H$ are called \emph{true twins} if they have the same closed neighbourhood. It is clear that equality of closed neighbourhoods is an equivalence relation, that its classes are cliques of vertices all having the same neighbours outside the class, and that true-twin classes are preserved under automorphisms of $H$. So if $Q$ is the quotient of $H$ by classes of this equivalence relation then $H$ is the graph $Q$ with corresponding cliques of twins in place of vertices of $Q$ with edges homogeneously between the cliques corresponding to each edge of $Q$. %

\begin{lemma}\label{lem:fibre-rigidity}
Suppose that $G$ is a non-homogeneous graph with associated two-graph $\Delta(G)$ non-trivial and assume that its Taylor double $H = D(G)$ is an EPPA witness for $G$. Then every pair $\{x,y\}\subseteq X$ is contained in a triple outside $\Delta(G)$. Consequently, the fibres of the canonical projection $\nu: H \rightarrow \Delta(G)$ consist precisely of pairs of vertices at distance three in $H$.
\end{lemma}
\leanverifiedat{EPPAIII/TwoGraphs/TaylorFibreRigidity.lean}{27}%

\begin{proof}
First note that $H$ is vertex-transitive. Indeed any map between one-vertex induced subgraphs of $G$ extends by EPPA to an automorphism of $H$, so all vertices of the natural transversal copy of~$G$ on $T_\emptyset$ lie in one orbit under $\Aut(H)$, and the canonical involutive automorphism $\tau$ brings the other half of $H$ in the same orbit.

Suppose, for a contradiction, that some pair $\{x,y\}$ is contained only in triples belonging to $\Delta(G)$. Choose a pair of adjacent vertices of $D(G)$ from the fibres $\widetilde x$ and $\widetilde y$ of $\nu$ above $x$ and $y$ respectively, say $x_i\sim y_j$. Considering also any third fibre $\widetilde z$, a triple in $\Delta(G)$ lifts to two disjoint triangles induced on $\widetilde x \cup \widetilde y \cup \widetilde z$. Thus $x_i$ and $y_j$ have exactly the same (unique) neighbour in $\widetilde z$. They also have the same adjacency to the two vertices in $\widetilde x\cup\widetilde y$ apart from themselves. Hence $x_i$ and $y_j$ are true twins.

Since $H$ is vertex-transitive, all true-twin classes have the same size $t\ge2$ so by the comments preceding the lemma, they are all cliques $K_t$. Let $Q$ be the quotient graph on these classes. It is clear that $H=Q[K_t]$. The involution $\tau$ sends each true-twin class to a different true-twin class, because $x_0$ and $x_1$ are non-adjacent for each $x\in X$, whereas a true-twin class is a clique. Hence~$Q$ has $2m$ vertices for some $m$. Since $|V(H)|=2|X|=2mt$, we have
$|X|=mt$.
Every vertex of a Taylor double has degree $|X|-1=mt-1$. As $H=Q[K_t]$ is transitive, so is $Q$ and if $d$ is the uniform degree of $Q$, by considering the degree of any vertex of $H$ we have $(t-1)+dt=mt-1$, giving us that $d=m-1$. 

If $m=1$, then $Q$ is edgeless and $H=2K_t$. In this case the involution $\tau$ pairs the two disjoint cliques forming true-twin classes, and the fibres of $\nu$ identify $H=2K_t$ as the Taylor double of $K_t$; hence the associated two-graph is complete and therefore trivial, a contradiction. 

Hence we assume that $m>1$, so that $|Q| = 2m > 2$ with uniform degree $d > 0$, and consider how the natural transversal copy of $G$, induced on the subset $T_\emptyset$, meets the set $\mathcal{I} := \{K_t^i\}_{i\in I}$ of true-twin classes.

In case some true-twin class of $H$ contains at least two vertices of $G$, i.e. some true-twin class $K_t$ has $|K_t \cap G | \geq 2$, then those two vertices form an edge of $G$. As every edge of $G$ can be mapped to this edge by a partial automorphism of $G$, and any automorphism of $H$ that extends this partial automorphism preserves true-twin classes, we have that every edge of $G$ is contained in some orbit of true-twin class under $\Aut(H)$. Now if $\{x,y\} \in E(G)$ and $\{a,b\} \in E(G)$ are distinct and lying in the true-twin classes $K_t^1$ and $K_t^2$ respectively, if we assume that $K_t^1$ and $K_t^2$ are adjacent in $Q$, we see that $\{x,a\} \in E(G)$ must be in a true-twin class meeting both $K_t^1$ and  $K_t^2$; as they are classes of an equivalence relation we must have $K_t^1 = K_t^2$. Thus the set $\mathcal{J} \subseteq \mathcal{I}$ of true-twin classes meeting $G$ (on the subset~$T_\emptyset$) is independent in the quotient graph $Q$. Considering that $Q$ is regular of degree $d=(m-1)$ on $2m$ vertices, we have
\(
 |\mathcal{J}|(m-1)\le (2m-|\mathcal{J}|)(m-1),
\)
and hence $|\mathcal{J}|\le m$. Therefore, as some subset of the vertices of $G$ are those that meet some true-twin class and each true-twin class (a copy of $K_t$) meets at most $t$ vertices of $G$, we have
\(
 mt=|G|\le t|\mathcal{J}|\le tm.
\)
So equality holds throughout. Thus $|\mathcal{J}|=m$ and we have that every true-twin class meeting $G$ lies entirely in~$G$. Hence $G\cong mK_t$, which is homogeneous, a contradiction.

So we continue under the assumption that $G$ meets every true-twin class of $H$ in at most one point. Indeed since $G$ has $mt$ vertices and there are $2m$ true-twin classes, we get $mt \le 2m$, so $t=2$ and $G$ meets every class precisely once. Hence $G\cong Q$, the quotient of $H$ by the relation of true-twin equivalence. By EPPA assumption, every partial automorphism of $G \cong Q$ extends to an automorphism of $H$, and as every automorphism of $H$ permutes the true-twin classes, so the induced automorphism of $Q$ extends the corresponding partial automorphism of $Q$. Thus $Q$, and hence $G$, is homogeneous, again a contradiction.

Thus we have proved that each pair $\{x,y\}\subseteq X$ is contained in some triple outside $\Delta(G)$. It remains to characterize the fibres of the canonical projection $\nu: H \rightarrow \Delta(G)$ in terms of the pure graph structure of $H$. Now, paired vertices $x_0,x_1$ in the Taylor double have no common neighbour, so the distance between them (in the natural graph metric) is at least three. Choose $y\neq x$ and $z$ such that $\{x,y,z\}\notin\Delta(G)$. The six vertices over this triple induce a $6$-cycle, in which $x_0$ and $x_1$ are opposite, so the distance between them is three. 

Conversely, for vertices $x_i$ and $y_j$ from different fibres $\widetilde x$, $\widetilde y$, either they are adjacent or they are non-adjacent. In the latter case, choose any non-triple of $\Delta(G)$ through the distinct vertices $\nu(x_i)$, $\nu(y_j)$, and denote its third element by $z \in X$. Inspecting the $6$-cycle induced on $\widetilde x \cup \widetilde y \cup \widetilde z$ we see that the distance between $x_i$ and $y_j$ is two. Thus for each $x_i \in H$ there is a unique vertex $x_{1-i}$ of distance three from $x_i$ and the distance-three pairs are precisely the fibres of $\nu$.%
\end{proof}

\begin{Corollary}\label{cor:aut_double_twograph}
Suppose that $G$ is a non-homogeneous graph with associated two-graph $\Delta(G)$ non-trivial and assume that its Taylor double $H = D(G)$ is an EPPA witness for $G$. Then every automorphism $\sigma \in \Aut(H)$ induces a unique two-graph automorphism $\alpha \in \Aut(\Delta(G))$.  
\end{Corollary}

\begin{proof}
Let $\sigma \in \Aut(H)$ be an automorphism of $H$. By Lemma \ref{lem:fibre-rigidity} the graph automorphism $\sigma$, preserving distances of $H$, in particular maps pairs of distance three to pairs of distance three in $H$. The associated two-graph is the one obtained by projection of these pairs to a set $X$ such that 6-cycles are mapped to non-edges and disjoint pairs of triangles are mapped to edges of the two-graph, defining the projection $\nu : H \rightarrow \Delta(G)$. Then $\alpha: \Delta(G) \rightarrow \Delta(G)$ is the unique bijection such that  $\nu \circ \sigma = \alpha \circ \nu$.
\end{proof}

\begin{lemma}\label{lem:2trans}
Assume that $G$ is a non-homogeneous graph, that its Taylor double $H$ is an EPPA witness for $G$ and that $(X,\Delta(G))$ is the associated non-trivial two-graph. Then the group induced by $\Aut(H)$ on the fibres is $\Aut(\Delta(G))$, and this group is $2$-transitive on $X$.
\end{lemma}
\leanverifiedat{EPPAIII/TwoGraphs/TaylorTwoGraphGroup.lean}{184}%

\begin{proof}
Every automorphism of $H$ preserves fibres by Lemma~\ref{lem:fibre-rigidity}. It therefore induces a permutation of $X$, and this permutation preserves whether the six vertices over any particular triple form two triangles or a $6$-cycle. Hence it preserves the two-graph relation and lies in $\Aut(\Delta(G))$ (Corollary~\ref{cor:aut_double_twograph}). Conversely, every automorphism of $\Delta(G)$ lifts to $H$ by Theorem~\ref{thm:mallowssloane}. Thus the induced group is exactly $\Aut(\Delta(G))$.

Because $G$ is non-homogeneous, it is neither complete nor empty. EPPA implies that the induced group is transitive on the ordered edges of $G$, and separately transitive on the ordered non-edges of $G$. Hence these two sets are either one common orbit or two distinct orbits. In the latter case every induced permutation would preserve $G$. But then every partial automorphism of $G$, after extending to $H$ and descending to the fibres, would extend to an automorphism of $G$, contradicting non-homogeneity. Therefore the two orbits coincide. The induced group is transitive on all ordered pairs of distinct points, i.e. it is $2$-transitive.
\end{proof}

Now we can prove the equivalence of (2) and (3) in Theorem~\ref{theorem:imprimitive}.

\begin{theorem}
\label{theo:eppahomtwograph}
Let $(X,\Delta)$ be a two-graph, and $H$ the corresponding Taylor double.
Then $H$ is an EPPA witness for every graph in the switching class associated with $\Delta$ if and only if $(X,\Delta)$ is homogeneous.
\end{theorem}
\leanverifiedat{EPPAIII/TwoGraphs/FourWayAllOrders.lean}{25}%

\begin{proof}
Suppose first that $(X,\Delta)$ is homogeneous, let $G$ be a graph in the switching class associated to $\Delta$ and $f$ a partial automorphism of $G$. 
Then $f$ is also a partial automorphism of the two-graph $(X,\Delta)$. 
Because $(X,\Delta)$ is homogeneous, $f$ extends to an automorphism $\alpha$ of $(X,\Delta)$.
The automorphism~$\alpha$ lifts to an automorphism of the Taylor double $H$. 
Since $f$ preserves the edges of $G$, we can choose this lift to extend $f$ on $G$.
So the partial automorphism $f$ of $G$ extends to an automorphism of $H$.

Conversely, suppose that $H$ is an EPPA witness for every graph in the switching class $\mathcal{S}$ of~$\Delta$. If $(X,\Delta)$ is trivial, then every permutation of $X$ is an automorphism of $(X,\Delta)$, and thus $(X,\Delta)$ is homogeneous. We may therefore assume that $(X,\Delta)$ is non-trivial. Choose any partial automorphism $f$ of $\Delta$. By Lemma~\ref{lemma:gtg}, there is a graph $G$ in $\mathcal{S}$ such that $f$ is a partial automorphism of $G$. 

In case $G$ is a homogeneous graph the mapping $f$ can be extended to an automorphism~$\alpha$ of $G$. Thus $\alpha$ is also an automorphism of the two-graph $(X,\Delta)$ extending $f$.
Otherwise we assume that $G$ is non-homogeneous. Hence by Lemma \ref{lem:2trans} and the assumption that $H$ is an EPPA witness for $G$, $f$ extends to an automorphism of $H$ preserving the fibres of the projection $\tau$, hence inducing an automorphism of the two-graph extending~$f$. In either case $(X,\Delta)$ is a homogeneous two-graph.
\end{proof}

Next, we classify the homogeneous two-graphs, i.e., we prove the equivalence of (3) and~(4) in Theorem~\ref{theorem:imprimitive}. 

\begin{Proposition}\label{prop:two-graph-decendent}
Let $(X,\Delta)$ be a two-graph, and let $\Gamma_x$ be the unique graph in its switching class with a vertex $x$ isolated. 

Then $(X,\Delta)$ is homogeneous
if and only if the induced subgraph $\Delta(x)$ of $\Gamma_x$ on the vertex set $X \setminus \{x\}$ is homogeneous but not a union of more than one complete graph of size more than one, or its complement.
\end{Proposition}
\leaninterfaceat{EPPAIII/TwoGraphs/TwoGraphOrderFromGardiner.lean}{45}%
\leanexternal{the descendant classification uses Gardiner and the two named finite models}%

\begin{proof}
We use the fact that the switching class of any two-graph $(X,\Delta)$ has a unique member $\Gamma_x$ in which $x$ is an isolated vertex (see Section \ref{background:two-graphs}), and that $(X,\Delta)$ and $\Gamma_x$ determine each other: since $\{y,z\}$ is an edge of $\Gamma_x$ if and only if $\{x,y,z\}\in\Delta$, and a two-graph is determined by the triples containing a point (as $\{u,v,w\}\in\Delta$ if and only if an odd number of $\{x,u,v\}$, $\{x,u,w\}$ and $\{x,v,w\}$ belong to $\Delta$).

Now let $\Delta(x)$ be the graph with vertex set $X\setminus \{x\}$ induced by the graph $\Gamma_x$. Suppose first that $\Delta(x)$ is complete, empty, $C_5$ or $R_3$. That is, $\Delta(x)$ satisfies the latter condition of the proposition. We first need to observe that isolating a point different from $x$ in the two-graph gives an isomorphic graph $\Delta(x^\prime)$. For $\Delta(x)$ complete or empty, this is obvious; for the others, it is a short calculation. We only have to check one point $x^\prime$ different from $x$, since these two graphs are vertex-transitive. Indeed if $\Delta(x)$ is a $C_5$, switch around the two neighbours of any $x^\prime$ on the cycle in $\Gamma_x$ to obtain $\Gamma_{x^\prime}$ with $\Delta(x^\prime)$ a $C_5$. Similarly in the case $\Delta(x)$ is an $R_3$.
Now choose a graph isomorphism from the associated $\Gamma_x$ to $\Gamma_{x^\prime}$ taking $x$ to $x^\prime$, following the end of the last paragraph, note this map is also an isomorphism of the corresponding two-graph $\Delta$, determined by both $\Gamma_x$ and $\Gamma_{x^\prime}$. In short, all two-graphs satisfying the latter condition of the proposition are vertex-transitive.

Now take any isomorphism $f$ between induced sub-two-graphs of $(X,\Delta)$. By vertex-transitivity of $(X,\Delta)$, we can assume that there is a common point $x$ and that $f(x)=x$. Now the graphs obtained in these two substructures by isolating $x$ are isomorphic, and since graphs that are complete, empty, $C_5$ or $\gridth$ are homogeneous, there is an isomorphism carrying one to the other; extending it to fix $x$ gives the required two-graph automorphism.

Conversely, suppose that $(X,\Delta)$ is homogeneous. Then the graph obtained by isolating a vertex $x$ is homogeneous, since any partial automorphism can be extended (fixing $x$) to a two-graph isomorphism. So this graph is one of a disjoint union of complete graphs, its complement, $C_5$ or $\gridth$. 
Considering the first two possibilities, since the complement of a homogeneous graph or two-graph is homogeneous, we may assume that $\Delta(x)$ is a disjoint union of, say, $l$ cliques of size $k$. If $k=1$ then $\Delta(x)$ (and hence $(X,\Delta)$) is empty, so we suppose that $k>1$. If $l=1$ then $\Delta(x)$ (and hence $(X,\Delta)$) is complete; so suppose that $l>1$. Let $C$ be one of these cliques, and $y$ a vertex of $C$. To find $\Delta(y)$, we switch the graph $\Gamma_x$ with respect to the neighbours of $y$, then $\Delta(y)$ is the graph induced on $X\setminus \{y\}$. The neighbours of $y$ in $\Delta(x)$ are the vertices of $C\setminus\{y\}$, so after switching we have $x$ joined to the $k-1$ vertices of $C\setminus \{y\}$. But then any vertex of $C\setminus\{y\}$ is joined to the remaining vertices of this set, the vertex $x$, and the vertices in the complement of $C$. Hence, as $l,k >1$, this $\Delta(y)$ is not regular and in particular is not isomorphic to $\Delta(x)$, a contradiction. Hence $\Delta(x)$ must be one of a complete or empty graph, $C_5$ or $\gridth$.
\end{proof}

\begin{theorem}\label{theo:uhtwographsclassification}
The homogeneous two-graphs on $n$ points are the complete two-graphs, the empty two-graphs, and unique non-trivial examples with either $n=6$, or $n=10$ vertices.
\end{theorem}
\leaninterfaceat{EPPAIII/TwoGraphs/TwoGraphOrderFromGardiner.lean}{75}%
\leanexternal{The six- and ten-point list invokes Gardiner and named finite-model verification; this is not an unconditional internal classification theorem}%

\begin{proof}
This simply follows the analysis of the associated homogeneous graphs $\Delta(x)$ that are in correspondence with homogeneous two-graphs, as obtained at the end of the proof of Proposition~\ref{prop:two-graph-decendent}. Clearly $\Delta(x)$ being complete or empty corresponds to the associated two-graph being complete or empty, respectively. The non-trivial examples are the unique (as explained in the first paragraph of the proof of the proposition) homogeneous two-graphs with $\Delta(x)$ either the 5-cycle $C_5$, in which case $n=6$, or $\Delta(x)$ is $\gridth$, in which case $n=10$.
\end{proof}

From this we prove the equivalence of (2) and (4) in Theorem~\ref{theorem:imprimitive}.

\begin{Corollary}
A Taylor double $H$ is an EPPA witness for all graphs in its associated switching class if and only if $H$ is one of the following:
\begin{enumerate}
\item A disjoint union of 2 complete graphs on $n$ vertices $2 K_n$;
\item A complete bipartite graph $K_{n,n}$ minus the edges of a perfect matching between the two parts;
\item The icosahedron (with 12 vertices);
\item The Johnson graph $J(6,3)$ (with 20 vertices) whose vertices are $3$-sets from $[6]$ with two vertices adjacent if the intersection of the $3$-sets has precisely $2$ elements.
\end{enumerate}
\end{Corollary}
\leaninterfaceat{EPPAIII/Primitive/SmallWitnessNamedClassification.lean}{103}%
\leaninterfaceat{EPPAIII/Primitive/SmallWitnessNamedClassification.lean}{152}%

\begin{proof}
This follows from putting together Theorems \ref{theo:eppahomtwograph} and \ref{theo:uhtwographsclassification} with the following observations.

The first two families are the Taylor doubles associated to the complementary families of trivial two-graphs, which are homogeneous two-graphs by Theorem~\ref{theo:uhtwographsclassification}.

We see that the non-trivial example (3), the icosahedron, corresponds to the unique non-trivial homogeneous two-graph on $n=6$ vertices. Indeed observe that the unique graph in the switching class that has an isolated vertex induces a $C_5$ on the remaining 5 vertices, always embedded in the icosahedron as an apex together with the almost antipodal $C_5$. Hence corresponding precisely with the case appearing in the proof of Theorem~\ref{theo:uhtwographsclassification} where for every $x$, $\Delta(x)$ is $C_5$.

Similarly note for the remaining non-trivial example (4), the Johnson graph $J(6,3)$, the unique element of the switching class with an isolated point $x$ induces $\gridth$ on half of the vertices of $J(6,3)\setminus \{x,x^\prime\}$. For instance taking $x$ to be the vertex of $J(6,3)$ represented as any fixed 3-set of $[6]$, note that the graph induced on the 9 vertices consisting of 3-sets sharing precisely one member with $x$ is isomorphic to $\gridth$.
So this is the (unique) Taylor double that corresponds to the case appearing in the proof of Theorem~\ref{theo:uhtwographsclassification} where for every $x$, the graph $\Delta(x)$ is $\gridth$.
\end{proof}

\subsection{Graphs for which the Taylor double is an EPPA witness}\label{sec:doublecoveriseppawitness}

In this section, we study the case that $H$ is a Taylor double of some non-homogeneous graph $G$ in its associated switching class for which $H$ is an EPPA witness. We prove the equivalence of (1) and (2) in Theorem~\ref{theorem:imprimitive} via Proposition~\ref{prop:one-for-all}.

Recall as mentioned previously, by construction of the Taylor double, every graph switching equivalent to $G$ appears as a transversal of $H$. By convention $G$ is embedded in $H$ as the transversal denoted by $T_\emptyset$ to the system of blocks of pairs of distance three in $H$, and for any subset $S$ of $V(G)$ the transversal $T_S$ is the graph induced on the subset of $H$ by selecting the paired element $x^\prime$ of $H$ instead of $x$ for every $x \in S$.

\begin{lemma}\label{lem:second-transversal}
Suppose that $G$ is a non-homogeneous graph with $\Delta(G)$ non-trivial and that its Taylor double $H$ is an EPPA witness for $G$, embedded as the transversal $T_\emptyset$ of $H$. Then there exists a nonempty proper subset $S\subsetneq X$ such that $H$ is also an EPPA witness for the graph induced on the transversal $T_S$.
\end{lemma}
\leanverifiedat{EPPAIII/TwoGraphs/SecondTransversal.lean}{126}%

\begin{proof}
Choose a partial automorphism $p$ of $G$ which does not extend to an automorphism of $G$. Its domain is a nonempty proper subset of $G$. Let $h\in\Aut(H)$ extend $p$. Since by Lemma~\ref{lem:fibre-rigidity} the fibres of the projection to $\Delta(G)$ are invariant under $\Aut(H)$, the image $h(G)$ is also a transversal of $H$, say $T_S$.

We cannot have $S=\emptyset$, because then $h(G)=G$ and $h|_G$ would be an automorphism of $G$ extending $p$, contrary to assumption. We cannot have $S=X$, because every point in the nonempty domain of $p$ is a vertex of $T_\emptyset$ and is sent by $p$ and hence also $h$ to another vertex of $T_\emptyset$, whereas $T_X$ is disjoint from $T_\emptyset$. Thus $S$ is nonempty and proper.

Finally, since $H$ is an EPPA witness for $G$ and $h\in\Aut(H)$, it is also an EPPA witness for $h(G)=T_S$.
\end{proof}

\begin{lemma}\label{lem:separation}
Assume that $\Aut(\Delta(G))$ is $2$-transitive and that the associated Taylor double $H$ is an EPPA witness for both $T_\emptyset=G$ and $T_S$, where $\emptyset\neq S\subsetneq X$. Then for every distinct $a,b\in X$ there exists a transversal $T_R$ for which $H$ is an EPPA witness and $a \in R \Leftrightarrow b \not \in R$.
\end{lemma}
\leanpartialat{EPPAIII/TwoGraphs/Separation.lean}{119}%

\begin{proof}
Choose $u\in S$ and $v\notin S$. By $2$-transitivity, take $\alpha\in\Aut(\Delta(G))$ with $\alpha(u)=a$ and $\alpha(v)=b$, and let $\widehat\alpha\in\Aut(H)$ be any lift.

Both $\widehat\alpha(T_\emptyset)$ and $\widehat\alpha(T_S)$ are EPPA transversals. They differ in their choice of representative precisely over the points of $\alpha(S)$. Since $a\in\alpha(S)$ and $b\notin\alpha(S)$, exactly one of these two transversals has the form $T_R$ with $a\in R\Leftrightarrow b\notin R$.
\end{proof}

\begin{Proposition}\label{prop:one-for-all}
Let $G$ be a finite non-homogeneous graph, let $\Delta(G)$ be its associated two-graph, and let $H$ be its Taylor double. Assuming $H$ is an EPPA witness for the natural transversal, having $G$ induced on $T_\emptyset$, then $\Delta(G)$ is a homogeneous two-graph. 

Consequently $H$ is an EPPA witness for every graph in the switching class of $G$.
\end{Proposition}
\leanverifiedat{EPPAIII/TwoGraphs/AllTransversalEppa.lean}{160}%

\begin{proof}
If $\Delta(G)$ is trivial, it is homogeneous and there is nothing to prove. Assume therefore that it is non-trivial. Lemmas~\ref{lem:fibre-rigidity} and~\ref{lem:2trans} show that the fibres are invariant and $\Aut(\Delta(G))$ is $2$-transitive. Lemma~\ref{lem:second-transversal} gives a non-empty proper $S\subsetneq X$ for which $T_S$ is also an EPPA transversal, and Lemma~\ref{lem:separation} then provides an EPPA transversal separating any prescribed pair of base points.

Suppose, for a contradiction, that $\Delta(G)$ is not homogeneous. Choose a partial automorphism $f \colon A \to B$
of $\Delta(G)$ which does not extend to $\Aut(\Delta(G))$, with $|A|$ minimal. Since $\Aut(\Delta(G))$ is $2$-transitive, every partial automorphism on at most two points extends, so $|A|\ge3$.

Choose $a\in A$ and put $R=A\setminus\{a\}$. By minimality, $f|_R$ extends to some $\alpha\in\Aut(\Delta(G))$. Note that, for all $r\in R$ we have $\alpha^{-1}f(r)=r$ and in case $\alpha^{-1}f(a)=a$ we are done, so may suppose that $\alpha^{-1}f(a)=b$ for some $b\notin R\cup\{a\}=A$. %

For any distinct $r,s\in R$, preservation of the two-graph by $\alpha^{-1}f$ means that the graph induced by $G$ on the triples $\{a,r,s\}$ and $\{b,r,s\}$ has the same parity of number of edges. Consequently, as these triples share the pair $\{r,s\}$, if $a$ and $b$ have the same type over $r$ then they have the same type over $\{r,s\}$, whence, on repetition, the same type over $R$. Otherwise the remaining possibility is that $a$ and $b$ have complementary types over $r$, and as above also complementary types over $R$.

In case $a$ and $b$ have the same type in $G$ over $r$, as they have also the same type over $R$ in $G$, the map fixing $R$ pointwise and sending $a$ to $b$ is a partial automorphism of $G$. As $H$ is an EPPA witness for $G$, this extends to an automorphism of $H$. %
Since fibres are invariant, the induced automorphism $\gamma$ of $\Delta(G)$ extends $\alpha^{-1}f$, so that $\alpha \circ \gamma$ extends $f$, contradicting the choice of $f$.

The case remains that $a$ and $b$ have complementary types in $G$ over $R$. By Lemma~\ref{lem:separation}, choose a transversal $T_W$ with $a\in W\Leftrightarrow b\notin W$ and such that $H$ is an EPPA witness for $T_W$. %
For every $r\in R$, switching with respect to $W$ changes exactly one of the adjacencies to $r$ from $a$ and $b$. Thus $a$ and $b$ have the same type over $R$ in the graph induced on the transversal $T_W$; the map fixing $R$ and sending $a$ to $b$ is a partial automorphism of $T_W$. Since $T_W$ is also an EPPA transversal by Lemma~\ref{lem:separation}, this partial automorphism extends to an automorphism of $H$. Descending to the invariant fibres, via Corollary~\ref{cor:aut_double_twograph}, gives an automorphism $\gamma$ of $\Delta(G)$ extending $\alpha^{-1}f$, so that $\alpha\circ\gamma$ extends $f$, again contradicting the choice of $f$.
Hence $\Delta(G)$ is homogeneous. The final assertion follows from the equivalent condition of Theorem~\ref{theo:eppahomtwograph}.
\end{proof}

\subsection{When the Taylor double is necessarily a small EPPA witness}\label{sec:when_taylor_double}

In the following, we consider the case that $G$ has an imprimitive EPPA witness $H$ of order precisely~$2n$.

\begin{lemma}\label{lemma:doublecover}
Suppose that $G$ is a graph on $n$ vertices that is not $C_5$, $\gridth$, a disjoint union of cliques (not necessarily of equal size), or the complement of the latter graphs. Suppose that $G$ has a transitive EPPA witness $H$ of order precisely $2n$ that is imprimitive. 
Then $\Aut(H)$ has a system of imprimitivity with blocks of size 2, $G$ contains precisely one vertex from each block, and, up to complementation within all blocks, $H$ is the Taylor double of~$G$.
Moreover, $\Aut(H)$ acts transitively on ordered edges connecting vertices in distinct blocks of $V(H)$, and the same holds for the non-edges.
\end{lemma}
\leaninterfaceat{EPPAIII/BlockSystems/ImprimitiveClassification.lean}{23}%
\leaninterfaceat{EPPAIII/BlockSystems/ImprimitiveGlobalClassification.lean}{72}%

\begin{proof}
By Theorem~\ref{thm:gardiner}, the excluded graphs contain all finite homogeneous graphs, so $G$ is not homogeneous.
The first part of this proof uses arguments similar to~\cite[Proposition~2.1]{EPPAII}.
Let $P$ be a nontrivial system of imprimitivity, i.e., a nontrivial $\Aut(H)$-invariant partition of $V(H)$. 
Note that all edges of~$G$ lie in the same orbit under $\Aut(H)$. Moreover, they either all lie inside parts of $P$, or each of them connects two different parts of~$P$. 
An analogous statement holds for the non-edges. 

\begin{claim}
There are $n$ blocks consisting of $2$ vertices, and $G$ contains precisely one vertex from each.
\end{claim}
\leanverifiedat{EPPAIII/BlockSystems/TransitivePartition.lean}{95}%

\begin{proof}
We first show that both the edges and non-edges of $G$ connect vertices of different blocks.
Suppose that both the edges and the non-edges of $G$ connect vertices that lie in the same part $\Pi$ of $P$. Then $\Pi$ is an EPPA witness for $G$. 
But as all parts of $P$ have the same size, $\Pi$ has at most $n$ elements. 
This is a contradiction to $G$ not being homogeneous.  
Suppose that all edges of $G$ are contained within parts of~$P$, but that every non-edge connects two distinct parts. Then the graph induced on each part is a clique, so $G$ is a disjoint union of cliques.
This contradicts the assumption. 
The case that all non-edges of~$G$ are contained within a part of~$P$, and the edges connect vertices in different parts is analogous.

Thus both edges and non-edges of $G$ connect vertices in different blocks. 
In particular, each block contains at most one vertex of $G$. 
Note that as every part contains at least two vertices, we have at most $n$ parts.  
As $|H| = 2n$ and $|G| =n $, it follows that there are precisely~$n$ parts each consisting of two vertices and~$G$ contains precisely one vertex from each. 
\end{proof}

For $v \in V(G)$, let $v_0, v_1 \in V(H)$ be the corresponding vertices in~$H$. 
We now think of $H$ as having a top and a bottom layer (induced by the vertices $\{v_1 \colon v \in V(G)\}$ and $\{v_0 \colon v \in V(G)\}$, respectively), where the vertices in the
bottom layer induce $G$. 

We have three types of (ordered) edges in $H$: edges within the
bottom layer, which we call \emph{bottom edges}, within the top layer (\emph{top edges}), and edges connecting a vertex at the
top and a vertex at the bottom from different blocks (\emph{cross edges}).
Similarly for the non-edges in $H$.

Let $O_E$ and $O_N$ denote the $\Aut(H)$-orbits of the edges and non-edges of $G$, respectively.
Furthermore, let $O_1$ be the orbit of $\Aut(H)$ on pairs of blocks that contain an edge from $O_E$, and let $O_2$ be the orbit on pairs of blocks that contain a non-edge from $O_N$.

\begin{claim}\label{claim:orbit}
All cross edges are contained in $O_E$, and all cross non-edges in $O_N$.
Furthermore, we have $O_1 = O_2$, so $\Aut(H)$ acts transitively on pairs of blocks.
\end{claim}
\leanverifiedat{EPPAIII/BlockSystems/OrderedInterblockOrbits.lean}{43}%

 \begin{proof}
By EPPA, the action of $\Aut(H)$ on the blocks is transitive on ordered pairs
whose bottom vertices are adjacent in $G$, and separately on those whose
bottom vertices are non-adjacent. If these were distinct orbits, every
automorphism of $H$ would induce an automorphism of $G$ on the blocks.
By EPPA, this would make $G$ homogeneous, a contradiction. Thus the action
on the blocks is $2$-transitive.

For distinct $x,y\in V(G)$, put $\varepsilon=1$ if $\{x,y\}\in E(G)$,
and $\varepsilon=0$ otherwise. Again by EPPA, including interchange of
$x$ and $y$, the adjacency matrix between their blocks has the form
\[
\begin{pmatrix}
\varepsilon & a_\varepsilon\\
a_\varepsilon & b_\varepsilon
\end{pmatrix},\qquad a_\varepsilon,b_\varepsilon\in\{0,1\},
\]
where the entries depend only on $\varepsilon$. Since the action on
pairs of blocks is transitive, the number $m$ of edges between two
blocks is constant, and hence
\[
m=1+2a_1+b_1=2a_0+b_0.
\]
The three possible values are $m=1,2,3$. If $m=1$, the unique
edge between any two blocks joins vertices in the same layer.
If $m=3$, the unique non-edge between any two blocks does so.
In either case this exceptional relation is preserved by every
automorphism of $H$, forcing it either to preserve both layers or
to interchange them globally. An automorphism mapping one bottom
vertex to a bottom vertex therefore preserves the whole bottom
layer. By EPPA, $G$ would be homogeneous, a contradiction.

Thus $m=2$, which forces $(a_1,b_1)=(0,1)$ and
$(a_0,b_0)=(1,0)$. This is exactly the Taylor double pattern
between distinct blocks. Simultaneously interchanging the two
vertices in every block is consequently an automorphism of $H$.
Above any ordered pair of distinct blocks, it interchanges the two
edges and also the two non-edges. Combining this with $2$-transitivity
on blocks shows that all ordered edges between distinct blocks form
one orbit, and likewise for the non-edges. In particular, all cross
edges belong to $O_E$, all cross non-edges to $O_N$, and $O_1=O_2$.
\end{proof}

\begin{claim}\label{claim:taylorconclusion}
Between distinct blocks, $H$ has the edges of the Taylor double of $G$.    
\end{claim}
\leanverifiedat{EPPAIII/DoubleCover/CompleteTaylor.lean}{75}%

\begin{proof}
The case $m=2$ established in the proof of Claim~\ref{claim:orbit}
is precisely the Taylor double adjacency pattern between distinct blocks.
Since $H$ is vertex-transitive and the block system is invariant, the
edges within the blocks are either all present or all absent. Thus
only a uniform matching between mates may be added.
\end{proof}

Moreover, this shows that all edges of $H$ (except for possibly those within a block) are contained in $O_E$. 
Moreover, every edge of $G$ can be reversed by an automorphism of $H$. 
This shows that $\Aut(H)$ acts transitively on ordered edges connecting different blocks of $H$. 
The analogous statement follows for the non-edges.
\end{proof}

\part{Proof of classification}\label{part:III}

\section{Classification in the imprimitive case}\label{sec:imprimitive_class}

If $H$ is imprimitive, the remaining case is that $H$ is an imprimitive EPPA witness of order~$2n$ for a disjoint union of cliques of order $n$ (or the complement thereof), or for $C_5$ or $\gridth$.

\begin{lemma}\label{thm:sKt_witnesses}
Suppose that $G \cong s K_t$ ($s \ge 1, t \ge 1$), and let $H$ be a transitive imprimitive EPPA witness of $G$ of order $2st$. Assume that the maximal cliques $C_1, \dots, C_s$ of $G$ and the maximal cliques $D_1, \dots, D_s$ of $H \setminus G$ all have size~$t$ and together form a partition of $V(H)$, as in Definition~\ref{def:connection_matrix}.
Then, up to reordering of the cliques and the vertices within each clique, the connection matrix $A$ of $H$ satisfies one of the following:
\begin{enumerate}
\item all diagonal entries of $A$ are equal to some fixed $X \in \{0, 1, M, \overline{M}\}$ and all off-diagonal entries are equal to some fixed $Y \in \{0, 1\}$.
\item $s = t = 2$ and $A = \begin{pmatrix} M & M \\ M & \overline{M} \end{pmatrix}$.
		In this case $H$ is the Wagner graph (see Figure~\ref{fig:g8}).
\end{enumerate}
\end{lemma}
\leanverifiedat{EPPAIII/CliqueCovers/AllParametersClassification.lean}{27}%
\leanverifiedat{EPPAIII/CliqueCovers/CoverAutomorphismLift.lean}{145}%
\leanverifiedat{EPPAIII/CliqueCovers/CoverVertexTransitivity.lean}{69}%
\begin{proof}%
Put $B=V(H)\setminus V(G)$, and call edges between $G$ and $B$ \emph{cross-edges}.
Vertex-transitivity makes $H$ regular. Since both halves induce $sK_t$, every vertex has the same number of neighbours in the other half.

We first consider the degenerate parameters. If $s=1$, every vertex of $B$ has, say, $k$ neighbours in $G=K_t$. The extensions of $S_t=\Aut(G)$ realise its entire orbit of $k$-subsets among the $t$ outside vertices. Hence $\binom tk\le t$, so $k\in\{0,1,t-1,t\}$. In the two middle cases each profile occurs exactly once, giving a matching or its complement; in the other cases the cross relation is empty or complete. If $t=1$, the same argument with $\Aut(G)=S_s$ and $|B|=s$ gives $k\in\{0,1,s-1,s\}$, hence an empty, complete, matching, or complementary-matching cross relation. Both give case~(1).

Next suppose that $H$ is a disjoint union of cliques. Each component contains at most one $C_i$ and at most one $D_j$, since different cliques in either half are nonadjacent. Each component therefore has $t$ or $2t$ vertices. By vertex-transitivity all components have the same size, so $H$ is either $2sK_t$, or $sK_{2t}$ with a perfect pairing of the $C_i$ and $D_j$. Again we have case~(1).

For the remaining claims we may assume $s,t\ge2$ and $H$ is not a disjoint union of cliques. For $w\in B$, let
\[
 P(w)=(N_H(w)\cap C_1,\ldots,N_H(w)\cap C_s).
\]
Every automorphism of $G$ extends to $H$, preserves $B$, and transports these profiles. In particular, the whole $\Aut(G)=S_t\wr S_s$-orbit of each $P(w)$ occurs among the $st$ outside vertices, regardless of whether the extensions are chosen coherently.

\begin{claim}\label{claim:regularity}
For every pair $(C_i, D_j)$, the bipartite graph between $C_i$ and $D_j$ is $k$-regular for some $k$.
\end{claim}
\leanpartialat{EPPAIII/CliqueCovers/ProperPartialPositions.lean}{110}%
\begin{proof}
Call a coordinate of $P(w)$ \emph{partial} if its size is between $1$ and $t-1$, and write $p$ for the number of partial coordinates. If $2\le p<s$, the orbit of $P(w)$ has at least $\binom sp t^p>st$ elements. If $p=s\ge2$, it has at least $t^s>st$ elements, except when $s=t=2$. Thus either every profile has no partial coordinate, some profile has exactly one, or $s=t=2$ and some profile has two.

Suppose first that a profile has exactly one partial coordinate, of size $k$, and $r$ other coordinates are full. Its orbit has size
\[
 s\binom tk\binom{s-1}{r}\le st.
\]
It follows that $k\in\{1,t-1\}$ and $r\in\{0,s-1\}$. The orbit has exactly $st$ distinct profiles, so these are all the vertices of $B$, each uniquely labelled by the partial coordinate $i$ and one vertex of $C_i$ (present or omitted). The extensions of $\Aut(G)$ act on these labels by the natural wreath-product action. Its two orbits on unordered pairs of distinct outside vertices are the pairs with equal partial index (of size $s\binom t2$) and those with different partial indices (of size $\binom s2t^2$). The latter is strictly larger. Since $H[B]=sK_t$ has exactly $s\binom t2$ edges, its edges are precisely the equal-index pairs. Thus, after indexing $D_i$ by the partial coordinate, the entries $C_i\!\times\!D_i$ are matchings or their complements, and all other entries are empty or complete. In particular every entry is regular.

Suppose next that every outside profile has no partial coordinate. Then any two vertices of a selected $C_i$ are true twins in $H$. True-twin classes have a common size $a\ge t$ by vertex-transitivity. Their quotient $Q$ is regular, of positive degree because $H$ is not a union of cliques. The $s$ different classes containing $C_1,\ldots,C_s$ are independent in $Q$. In a regular graph of positive degree, an independent set contains at most half the vertices (count its incident edges). Hence
\[
 s\le \frac{|Q|}{2}=\frac{st}{a},\qquad\text{so}\quad a=t.
\]
The classes containing $C_i$ are exactly the $C_i$; the other classes have size $t$ and must be the $D_j$, since true twins are adjacent and distinct $D_j$ are anticomplete. Thus every $C_i\!\times\!D_j$ entry is empty or complete, and is regular.

Finally, if a profile has two partial coordinates, then $s=t=2$ and its orbit consists of the four profiles selecting one vertex from each $C_i$. These exhaust $B$. Under $\Aut(2K_2)$ the unordered pairs of profiles have orbits of sizes four (differing in one coordinate) and two (differing in both). As $H[B]=2K_2$ has two edges, its two $D_j$ are the opposite-corner pairs. Each $C_i\!\times\!D_j$ is a perfect matching, and hence regular.
\end{proof}

\begin{claim}\label{claim:connections}
The bipartite graph between $C_i$ and $D_j$ is either empty, complete, a perfect matching, or the complement of a perfect matching.
\end{claim}
\leanpartialat{EPPAIII/CliqueCovers/Claim39OrbitBridge.lean}{183}%
\begin{proof}
In the three exhaustive profile cases established in the proof of Claim~\ref{claim:regularity}, the entries are respectively empty/complete, matching/complementary matching on one paired diagonal and empty/complete off it, or matchings throughout. The degenerate and cluster cases were treated before the claim.
\end{proof}

\begin{claim}
After reordering the cliques $D_1, \dots, D_s$ and the vertices within each clique, all diagonal entries of the connection matrix~$A$ are equal to some $X \in \{0, 1, M, \overline{M}\}$ and all off-diagonal entries are equal to some $Y \in \{0, 1, M, \overline{M}\}$, except possibly when $t = 2$, where entries that are matchings may appear as $M$ or $\overline{M}$.
\end{claim}
\leanpartialat{EPPAIII/CliqueCovers/NonclusterEqualCliqueConclusion.lean}{34}%
\begin{proof}
In the no-partial-coordinate case, each outside clique $D_j$ is a true-twin class and has a set $R_j\subseteq[s]$ of selected cliques to which it is joined completely. As all vertices of $B$ have degree $t-1$ within $B$ and $H$ is regular, $|R_j|=r$ is independent of $j$. The family of these $s$ masks is invariant under the full $S_s$-action on the selected cliques. Thus $\binom sr\le s$, so $r\in\{0,1,s-1,s\}$. If $r=0$ or $s$, all entries are equal. Otherwise the masks are all the singletons or all their complements, once each: relabel $D_j$ by the distinguished coordinate, giving uniform diagonal and off-diagonal entries $0$ or $1$.

In the one-partial-coordinate case, pair $D_i$ with its partial coordinate $C_i$, as in the proof of Claim~\ref{claim:regularity}. The diagonal entries are all matchings or all complementary matchings, while the off-diagonal entries are uniformly empty or complete. The coordinates within each paired $C_i,D_i$ can be aligned independently, so the diagonal entries become the same $M$ or $\overline M$; this does not affect the empty or complete off-diagonal entries.

In the remaining case $s=t=2$, all four entries are matchings; their possible different labellings are covered by the stated $t=2$ exception. The cluster and degenerate cases already have the uniform forms.
\end{proof}

For $s=2$, if $Y\in\{M,\overline M\}$ and $X\in\{0,1\}$, swapping the cliques on one side places the matching entries on the diagonal. In the nonexceptional profile cases we have already obtained $Y\in\{0,1\}$.

\begin{claim}
If an off-diagonal entry of $A$ lies in $\{M,\overline{M}\}$, then either $H$ belongs to case~(1), or $s=t=2$ and, after reordering, $A = \begin{pmatrix} M & M \\ M & \overline{M} \end{pmatrix}$, yielding case~(2).
\end{claim}
\leanpartialat{EPPAIII/CliqueCovers/WagnerHostConclusion.lean}{102}%
\leanverifiedat{EPPAIII/CliqueCovers/WagnerSufficiency.lean}{199}%
\leanverifiedat{EPPAIII/CliqueCovers/WagnerSufficiency.lean}{217}%
\begin{proof}
In the no-partial-coordinate and one-partial-coordinate cases, the preceding normalisations give case~(1), with $Y\in\{0,1\}$, regardless of the initial ordering of the $D_j$. The only remaining possibility is $s=t=2$ with the four profiles $(0,0),(0,1),(1,0),(1,1)$. The outside cliques are $D_1=\{(0,0),(1,1)\}$ and $D_2=\{(0,1),(1,0)\}$. In these coordinates the four cross entries are, in order, $M,M,M,\overline M$, giving the exceptional matrix from Case (2). Its graph is the Wagner graph.
\end{proof}

In every nonexceptional case, the previous claims already yield the required common diagonal type $X$ and a common off-diagonal type $Y\in\{0,1\}$. This completes the proof.
\end{proof}

\begin{lemma}\label{lem:sKt_outside}
Suppose that $G\cong sK_t$ ($s,t\ge1$) and let $H$ be a non-homogeneous, transitive EPPA witness of $G$ of order $2st$. Then $H\setminus G\cong sK_t$.
\end{lemma}
\leaninterfaceat{EPPAIII/CliqueCovers/NonclusterAllParameters.lean}{27}%
\begin{proof}
Put $B=V(H)\setminus V(G)$. As $H$ is regular and $|B|=|G|$, counting degrees in the two halves gives
\[
 |E(H[B])|=|E(G)|=s\binom t2.
\]
If $s=1$, this forces $H[B]\cong K_t$, and if $t=1$, it forces $H[B]$ to be independent. Hence assume $s,t\ge2$. Since $H$ is transitive and non-homogeneous, it is not a disjoint union of cliques.

Let $C_1,\ldots,C_s$ be the maximal cliques of $G$. For $w\in B$, consider the profile
\[
 P(w)=(N_H(w)\cap C_1,\ldots,N_H(w)\cap C_s).
\]
Every automorphism of $G$ extends to $H$ and preserves $B$. Thus its whole $\Aut(G)=S_t\wr S_s$-orbit occurs among the $st$ outside profiles.

Call a coordinate of a profile \emph{partial} if it has between $1$ and $t-1$ vertices. If some profile has $p\ge2$ partial coordinates, its orbit has at least $\binom sp t^p$ elements. This exceeds $st$, except when $s=t=p=2$. In that case the four profiles, each containing one vertex from each $C_i$, exhaust $B$. The induced action on their unordered pairs has orbits of sizes $4$ and $2$, according to whether the profiles differ in one or both coordinates. Since $H[B]$ has two edges, these are precisely the latter pairs, and $H[B]\cong2K_2$.

Otherwise, suppose some profile has exactly one partial coordinate, of size $k$, and $r$ full coordinates. Its orbit has size
\[
 s\binom tk\binom{s-1}r\le st.
\]
Consequently $k\in\{1,t-1\}$ and $r\in\{0,s-1\}$, and the orbit consists of $st$ distinct profiles. They label the outside vertices by a partial coordinate $i$ and one vertex of $C_i$, either present or omitted. Since the profiles are distinct, the extensions of $\Aut(G)$ induce the natural wreath-product action on these labels. Its orbits on unordered pairs have sizes $s\binom t2$ (equal partial coordinate) and $\binom s2t^2$ (different partial coordinates). The second is strictly larger, so the edge count forces the first orbit to be the edges of $H[B]$. Thus $H[B]\cong sK_t$.

It remains to consider the case where all outside profiles have only empty or full coordinates. Then every $C_i$ lies in a true-twin class of $H$. By transitivity all such classes have the same size $a\ge t$. Their quotient $Q$ is regular and has positive degree, since $H$ is not a disjoint union of cliques. The $s$ classes containing $C_1,\ldots,C_s$ are independent in $Q$, so
\[
 s\le\frac{|Q|}{2}=\frac{st}{a},
\]
which forces $a=t$. Hence $B$ is the union of $s$ true-twin classes of size $t$. The edges within these classes already account for all $s\binom t2$ edges of $H[B]$, so there are no edges between them. This proves $H[B]\cong sK_t$.
\end{proof}

\begin{lemma}\label{lemma:different_cliques}
Suppose that $G$ is a graph of order $n$ which is a disjoint union of $s$ cliques and let $H$ be a non-homogeneous, transitive EPPA witness of $G$ of order precisely $2n$ which is imprimitive. 
If the cliques of $G$ are not all of the same size, then $s = 2$ and either $H \cong 2 K_n$ is the Taylor double of $G$, or the Taylor double with an additional matching between points with the same preimage. 
The switching class of $G$ then contains all graphs which are a disjoint union of two cliques of overall size $n$ as well as $K_n$.
\end{lemma}
\leaninterfaceat{EPPAIII/BlockSystems/Section6NonhomogeneousInterfaces.lean}{64}%
\leanverifiedat{EPPAIII/BlockSystems/ImprimitiveNamedSufficiency.lean}{29}%

\begin{proof}
Let $P$ be a nontrivial system of imprimitivity for $H$ and choose $P$ with blocks of minimal cardinality. 
For every block $\Pi$, the graph $H[\Pi]$ is primitive. 
As $G$ is not homogeneous, $V(G)$ is not contained in a single block.
\medskip

\noindent\textbf{Case 1: Every maximal clique of $G$ is contained in a block.}
\medskip

\begin{claim}\label{claim:different_cliques_block_clique}
Every block in $P$ induces a clique.
\end{claim}
\leanverifiedat{EPPAIII/BlockSystems/UnequalCliqueClaim313.lean}{113}%
\begin{proof}
Each block contains at most one maximal clique of $G$.
Let~$\Pi$ be a block in which more than half of the vertices are contained in $G$ (this exists as $|G| \geq |H| /2$ and not all maximal cliques of $G$ have the same size by assumption). 
Then $H_\Pi$ is an EPPA witness for $G_\Pi = G[V(G) \cap \Pi]$.
By Proposition~\ref{prop:rank3}, using that $H_\Pi$ is primitive, $H_\Pi$ is a rank~3 graph or a clique.
As $G_\Pi$ is a clique of size larger than $|H_\Pi|/2$, it easily follows that $H_\Pi$ is a clique.
Thus any block in~$P$ induces a clique. 
\end{proof}

\begin{claim}\label{claim:different_cliques_crossedges}
Every edge connecting vertices of different blocks has one end in $V(G)$ and the other in $V(H) \setminus V(G)$.
\end{claim}
\leanverifiedat{EPPAIII/BlockSystems/Claim314CrossEdges.lean}{155}%
\begin{proof}
Let $E'$ be the set of edges connecting vertices of different blocks. 
Since $G$ is a disjoint union of cliques and each is contained in a block, every edge of $E'$ incident to a vertex of $G$ has the other end in $V(H) \setminus V(G)$.
Since every vertex of $H$ is incident to $k-1$ vertices in the block it is contained in (where $k$ denotes the size of a block), each vertex is incident to the same number $d'$ of edges in $E'$. 
By the above, we have $n d'$ edges with one end in $V(G)$ and the other in $V(H) \setminus V(G)$. 
Since every vertex in $H \setminus G$ is incident to at most $d'$ edges and $|H \setminus G| = n$, there cannot be other edges in $E'$, so every edge in $E'$ has one end in $V(G)$ and the other in $V(H) \setminus V(G)$. 
\end{proof}

\begin{claim}\label{claim:different_cliques_s2}
The number of maximal cliques in $G$ is $s = 2$.
\end{claim}
\leanverifiedat{EPPAIII/BlockSystems/UnequalCase1TwoBlocks.lean}{32}%
\begin{proof}
Let $\Pi$ and $\Pi'$ be distinct blocks each containing a vertex of $G$.
Let $k = |V(G) \cap \Pi| $ and $k' = |V(G) \cap \Pi'|$. 
Since $G$ is a disjoint union of cliques, selecting one vertex from each maximal clique yields an independent set. 
Any permutation of this independent set is a partial automorphism of $G$, and thus extends to an automorphism of $H$. 
Consequently, the extensions induce a $2$-transitive action on the blocks containing vertices of $G$.
Let $Q$ be the graph on $P$ in which two blocks are adjacent if an edge of $H$ joins them.
As $H$ is transitive, $Q$ is regular, of degree $d>0$: otherwise Claim~\ref{claim:different_cliques_block_clique} would make $H$ a disjoint union of equal-sized cliques, contrary to our assumption.
By Claim~\ref{claim:different_cliques_crossedges}, blocks disjoint from $G$ are pairwise nonadjacent in $Q$.
If no two blocks meeting $G$ were adjacent either, $Q$ would be a regular bipartite graph of positive degree, so its two parts would have the same number, say $s$, of blocks.
Writing $m$ for their common size, $|H|=2sm=2|G|$ would imply $|G|=sm$, so every block meeting $G$ would be filled by $G$.
Since the blocks induce cliques, all maximal cliques of $G$ would then have size $m$, a contradiction.
Thus some pair of blocks meeting $G$ is adjacent, and $2$-transitivity now gives an edge between every such pair.
By EPPA, any two ordered pairs of vertices of $G$ in different blocks can be mapped to one another by an automorphism of $H$.
Consequently, every vertex of $G$ has the same number $r$ of neighbours in any other block meeting $G$.
Since every pair of such blocks is adjacent in $Q$, we have $r>0$.
By Claim~\ref{claim:different_cliques_crossedges}, the number of edges between $\Pi$ and $\Pi'$ is $r(k+k')$.
As this number is independent of the pair of blocks by the above $2$-transitivity, $k+k'$ is constant.
If $s \geq 3$, this forces all maximal cliques of $G$ to have the same size, a contradiction. Thus $s=2$.

Suppose that some block $U$ is disjoint from $G$.
By Claim~\ref{claim:different_cliques_crossedges}, blocks disjoint from $G$ are pairwise nonadjacent in $Q$.
Since $Q$ is regular of positive degree and the two blocks meeting $G$ are adjacent, $U$ must be the only block disjoint from $G$, and $Q$ is a triangle.
Let $d'$ be the common number of neighbours of a vertex of $H$ in other blocks, as in the proof of Claim~\ref{claim:different_cliques_crossedges}.
Since an edge joins $U$ to a block meeting $G$, Claim~\ref{claim:different_cliques_crossedges} gives $d'>r$.
On the other hand, every neighbour of a vertex of $\Pi\setminus V(G)$ in another block belongs to $V(G)\cap\Pi'$, and similarly with $\Pi$ and $\Pi'$ interchanged.
Counting the edges between these sets gives
\[
 d'(m-k)=rk',\qquad d'(m-k')=rk,
\]
where $m$ is the common size of a block.
Since $k\neq k'$, subtracting these equalities gives $d'=r$, a contradiction.
Thus every block meets $G$.
\leanverifiedat{EPPAIII/BlockSystems/Case1NoUnoccupied.lean}{92}%
\end{proof}

This shows that $H$ has precisely two blocks. 
By Claim~\ref{claim:different_cliques_block_clique}, both invariant blocks $B$ and $B'$ induce cliques.
Note that by transitivity, the cross edges form a regular bipartite graph.
If there are no cross edges, then $H \cong 2K_n$, which is the Taylor double of $G$.
Otherwise let $d'>0$ be their common degree, as in Claim~\ref{claim:different_cliques_crossedges}.
Put $k=|V(G)\cap B|$ and $k'=|V(G)\cap B'|$.
Since both blocks have size $n$, we have $k+k'=n$ and $k\neq k'$.
By Claim~\ref{claim:different_cliques_crossedges}, the graph consisting only of the cross edges has no edges between the two sets
\[
(V(G)\cap B)\cup(B'\setminus V(G))\quad\text{and}\quad
(V(G)\cap B')\cup(B\setminus V(G)),
\]
which have orders $2k$ and $2k'$, respectively.
Suppose $d'\geq2$.
Every two vertices of $V(G)\cap B$ have a common neighbour in $B'\setminus V(G)$: this holds for some pair since $d'\geq2$, and hence for every pair by EPPA.
As every vertex of $B'\setminus V(G)$ has a neighbour in $V(G)\cap B$, the first set induces a connected subgraph of the graph of cross edges; similarly for the second.
Thus these are its connected components.
But the graph of cross edges is transitive, so its connected components have the same order, giving $k=k'$, a contradiction.
Consequently $d'=1$, so the cross edges form a perfect matching and $H$ is the Taylor double of $G$ with an additional matching.
\leanverifiedat{EPPAIII/BlockSystems/UnequalCase1DegreeOne.lean}{55}%
\leanverifiedat{EPPAIII/BlockSystems/UnequalCase1Matching.lean}{26}%

\medskip 

\noindent\textbf{Case 2: The maximal cliques of $G$ are not contained in a block.}
\medskip

Since some maximal clique of $G$ meets two blocks, an edge of $G$ joins distinct blocks, and by EPPA every edge does. Taking a vertex of another maximal clique gives a non-edge joining distinct blocks; again by EPPA, every non-edge does.
Thus there are at least $n$ blocks, and as every block contains at least 2 vertices, we have exactly $n$ blocks of size~$2$, and $G$ contains precisely one vertex from each block.
In this case, we can conclude as in Claims~\ref{claim:orbit} and~\ref{claim:taylorconclusion} that $H$ is the Taylor double of $G$, potentially with an additional matching (since in this proof, we only use that the graph in question is not homogeneous). 
\leaninterfaceat{EPPAIII/BlockSystems/UnequalCase2Taylor.lean}{115}%

\begin{claim}\label{claim:different_cliques_s2_case2}
The number of maximal cliques in $G$ is $s = 2$.
\end{claim}
\leanverifiedat{EPPAIII/BlockSystems/UnequalThreeComponents.lean}{45}%
\begin{proof}
Write $G=\dot\bigcup_{i=1}^s K_{k_i}$ and $n=\sum_i k_i$.
In the Taylor double, the number of triangles through a vertex above the $i$-th clique is
\[
 T_i=\sum_j\binom{k_j}{2}+(k_i-1)(n-k_i-1).
\]
Adding the matching between mates creates no triangles, since mates have no common neighbour.
Hence $T_i-T_j=(k_i-k_j)(n-k_i-k_j)$.
If $s\ge3$, choose $i,j$ with $k_i\neq k_j$; then $n-k_i-k_j>0$, contradicting vertex-transitivity.
Thus $s=2$.
\end{proof}

In both cases, we have $s=2$ and $H$ corresponds to the Taylor double of $G$ or the Taylor double with an additional matching between points with the same preimage. 
\end{proof}

\begin{Remark}
We showed in Section~\ref{sec:imprimitive} that Taylor doubles are EPPA witnesses only in very specific situations. 
\end{Remark}

If $G$ is the complement of a disjoint union of cliques, we obtain the complementary cases. 
Finally, we consider the two remaining special cases. 

\begin{lemma}
\label{lem:C5_10vertex}
Let $H$ be a transitive imprimitive EPPA witness on 10 vertices for $G = C_5$.
Then, up to complements, either $H$ is a disjoint union of two copies of $C_5$ or
it has 5 blocks of imprimitivity of size 2 and is one of the following graphs:
\begin{enumerate}
  \item the Taylor double of $C_5$,
  \item the prism $C_5 \bx K_2$ (two copies of $C_5$ joined by a perfect matching),
  \item the complement of the 2-clique extension of $C_5$.
\end{enumerate}
See Figure~\ref{fig:C5}.
\end{lemma}
\leanverifiedat{EPPAIII/BlockSystems/CycleFiveFinalImprimitiveClassification.lean}{26}%
\leanverifiedat{EPPAIII/BlockSystems/ImprimitiveSmallModelSufficiency.lean}{248}%
\begin{proof}
Let $H$ and $G$ be as in the statement and let $V' = V(H) \setminus V(G)$.
Since $H$ is a transitive graph on $10$ vertices, every nontrivial block of imprimitivity has size $2$ or $5$.
As $\Aut(C_5)$ is primitive and its automorphisms extend to $H$, the intersections of the blocks with $V(G)$ are either singletons or all of $V(G)$. Thus the blocks meet $G$ as described below.

\begin{claim}\label{claim:C5_Vprime}
The induced subgraph on $V'$ is isomorphic to $C_5$.
\end{claim}
\leanverifiedat{EPPAIII/BlockSystems/CycleFiveEmptyFullConclusion.lean}{141}%
\begin{proof}
We consider the cases that the blocks have size $2$ or $5$.

\begin{enumerate}
	\item \textbf{Blocks have size 5:} Then there are exactly two blocks; since $|G| = 5$, they must be $V(G)$ and $V'$. Since $H$ is vertex-transitive, there is an automorphism of $H$ swapping $V(G)$ and $V'$ setwise. Thus $V'$ induces a graph isomorphic to $G = C_5$.

	\item \textbf{Blocks have size 2:} Then there are $5$ blocks, each of size $2$, each containing exactly one vertex of $V(G)$ and one of $V'$. 
Since every automorphism of $G$ extends to $H$ and preserves $V'$ setwise, the extensions of $\Aut(G)$ act on $V'$. 
Because $\Aut(G)$ acts transitively on $V(G)$, it acts transitively on the blocks, and therefore acts transitively on $V'$. Thus the induced subgraph $H[V']$ is vertex-transitive.
Let $d$ denote the common degree of $H$. Since $G = C_5$ has $5$ edges, the sum of internal degrees in $V(G)$ is $10$. Thus there are $5d - 10$ cross-edges from $V(G)$ to $V'$. Since $V'$ has $5$ vertices of total degree $d$, the sum of internal degrees within $V'$ is $5d - (5d - 10) = 10$. This means~$H[V']$ has exactly $5$ edges. Since $H[V']$ is vertex-transitive on $5$ vertices with $5$ edges, it must be $2$-regular, and the unique such graph is $C_5$. \qedhere
\end{enumerate}%
\end{proof}

By Claim~\ref{claim:C5_Vprime}, $V'$ induces $C_5$. The cross-edges between $V(G)$ and $V'$ form a $d_{\text{cross}}$-regular bipartite graph with $d_{\text{cross}} = d - 2$. Complementing both $H$ and the selected $C_5$, then relabelling the selected copy by a self-complementing permutation of $C_5$, replaces $d_{\text{cross}}$ by $5 - d_{\text{cross}}$. Hence, up to complements, we may assume $d_{\text{cross}} \leq 2$.

Consider the remaining cases:
\begin{enumerate}
	\item If $d_{\text{cross}} = 0$, $H$ is a disjoint union of two copies of $C_5$.
	\item If $d_{\text{cross}} = 1$, the cross-edges form a perfect matching.
Index each vertex of $V'$ by its unique neighbour in $G$. The EPPA extensions of the rotations of $C_5$ act on these labels by the same rotations.
Since $H[V']$ has five edges, it is, in these labels, either $C_5$ or its complement.
The resulting hosts are the prism $C_5 \bx K_2$ and the Petersen graph, respectively.
The latter is primitive and hence excluded.
\leanverifiedat{EPPAIII/BlockSystems/CycleFiveMatchingImprimitive.lean}{68}%
	\item If $d_{\text{cross}} = 2$, the cross-edges form a $2$-regular bipartite graph. The rotations of $C_5$ have two orbits of size $5$ on two-element subsets, consisting of edges and diagonals. EPPA preserves the multiset of outside neighbourhoods, which has size $5$. Hence one orbit occurs, each profile once. This excludes a $C_4\dcup C_6$ cross graph, so the cross graph is a single $10$-cycle. 
\leanverifiedat{EPPAIII/BlockSystems/CycleFiveOutsideProfileSaturation.lean}{49}%
Index $V'$ by these distinct pair profiles. The EPPA extensions force the induced graph on these labels to be invariant under the dihedral action, hence it is the indexed $C_5$ or its complement (it has five edges by Claim~\ref{claim:C5_Vprime}). The complementary possibility is not vertex-transitive: the numbers of ordered adjacent pairs in the neighbourhood of a selected and an outside vertex would be $4$ and $2$, respectively, for adjacent-pair profiles, or $2$ and $4$ for diagonal-pair profiles. Thus the outside graph is the indexed $C_5$. The adjacent-pair profiles now give the Taylor double after shifting the outside labels by $3$ modulo $5$; the diagonal-pair profiles give the complement of the $2$-clique extension after shifting by $1$ modulo $5$. \qedhere
\leanverifiedat{EPPAIII/BlockSystems/CycleFiveDoubleClassification.lean}{270}%

\end{enumerate}
\end{proof}
\begin{lemma}
\label{lem:R3_18vertex}
Let $H$ be a transitive, imprimitive EPPA witness on 18 vertices for $G = \gridth$.
Then, up to complements, either $H$ is a disjoint union of two copies of $\gridth$ or one of the following graphs (see Figure~\ref{fig:R3}):
\begin{enumerate}
    \item the matching double cover $\gridth \bx K_2$,
    \item the complement-matching double cover of $\gridth$ (i.e., $\gridth \dcup \overline{\gridth}$ connected by a perfect matching that induces an isomorphism from $\gridth$ to $\overline{\gridth}$),
    \item the complement of the 2-clique extension of $\gridth$,
    \item the Taylor double of $\gridth$.
\end{enumerate}
\end{lemma}
\leanverifiedat{EPPAIII/BlockSystems/RookThreeFinalImprimitiveClassification.lean}{48}%
\leanverifiedat{EPPAIII/BlockSystems/ImprimitiveSmallModelSufficiency.lean}{99}%
\begin{proof}
Let $H$ and $G$ be as in the statement and let $V' = V(H) \setminus V(G)$.

\begin{claim}\label{claim:R3_blocks}
Every nontrivial block of imprimitivity of $H$ has size $2$ or $9$.
\end{claim}
\leanverifiedat{EPPAIII/BlockSystems/RookThreeActualBlocks.lean}{21}%
\begin{proof}
Let $B_1, \dots, B_m$ be the blocks of $H$ that intersect $V(G)$.
Since every automorphism of $G$ extends to $H$ (by the EPPA property) and preserves $V(G)$ setwise, the group $\Aut(G)$ acts on the blocks of $H$. Thus, the non-empty intersections $B_i \cap V(G)$ form a system of imprimitivity for the action of $\Aut(G)$ on $V(G)$.

However, $G$ is a primitive graph. 
To see that, observe that the stabiliser of a vertex in $\Aut(\gridth)$ has orbits on the remaining $8$ vertices of sizes $4$ and $4$, meaning it is impossible to form a non-trivial block of imprimitivity dividing $9$.
Since $\Aut(G)$ preserves no non-trivial partition of its vertices, the intersection size $c = |B_i \cap V(G)|$ must be either $1$ or $|G| = 9$.

If $c = 9$, then $V(G)$ is entirely contained within a single block. Since $|H| = 18$ and~$H$ is imprimitive, this block must have size $9$.
If $c = 1$, then $V(G)$ intersects $9$ distinct blocks ($m = 9$). 
Since the blocks partition $V(H)$ and all blocks have the same size, the total number of blocks must be at least $9$. As $|H| = 18$, the blocks must have size exactly $18/9= 2$.
Therefore, the blocks of $H$ must have size $2$ or $9$.
\end{proof}

\begin{claim}\label{claim:R3_Vprime}
The induced subgraph on $V'$ is isomorphic to $\gridth$.
\end{claim}
\leanverifiedat{EPPAIII/BlockSystems/RookThreeImprimitiveOutsideConclusion.lean}{68}%
\begin{proof}
We consider the two cases given by Claim~\ref{claim:R3_blocks}:
\begin{enumerate}
\item \textbf{Blocks have size 9:} As in Claim~\ref{claim:C5_Vprime}, $H$ is partitioned into exactly two blocks $V(G)$ and $V'$. Since $H$ is vertex-transitive, an automorphism swaps them setwise, so~$V'$ induces a graph isomorphic to $\gridth$.

\item \textbf{Blocks have size 2:} Then there are $9$ blocks, each containing exactly one vertex of $V(G)$ and one of $V'$. 
Since every automorphism of $G$ extends to $H$ and preserves~$V'$ setwise, the extended group acts on $V'$. Because it acts transitively on $V(G)$, it acts transitively on the blocks, and therefore acts transitively on $V'$, meaning $H[V']$ is vertex-transitive. In fact, since the assignment $v \mapsto B_v$ is a bijection, $\Aut(G)$ acts faithfully on the blocks, and thus $\Aut(\gridth)$ acts faithfully on $V'$.
Let $d$ denote the common degree of $H$. Since $G = \gridth$ has $18$ edges, the sum of internal degrees in $V(G)$ is $36$. Thus there are $9d - 36$ cross-edges from $V(G)$ to $V'$. Since $V'$ has $9$ vertices of total degree $d$, the sum of internal degrees within $V'$ is $9d - (9d - 36) = 36$. This means that~$H[V']$ has exactly $18$ edges. 
Thus, $H[V']$ is a $4$-regular graph on $9$ vertices. Since $H[V']$ admits an action of $\Aut(\gridth)$ (which has point-stabiliser orbits of sizes $4$ and $4$), the only $4$-regular graphs it can induce are $\gridth$ itself and its complement (which is isomorphic to $\gridth$). Thus $H[V']$ is isomorphic to $\gridth$. \qedhere
\end{enumerate}%
\end{proof}

By Claim~\ref{claim:R3_Vprime}, $V'$ induces $\gridth$, which is $4$-regular. Let $d$ denote the common degree of~$H$. Since $G = \gridth$ is $4$-regular and every vertex of $V(G)$ has $d - 4$ cross-edges, double-counting gives that every vertex of $V'$ also has $d - 4$ cross-edges, consistent with $H[V']$ being $4$-regular.
The cross-edges between $V(G)$ and $V'$ form a $d_{\text{cross}}$-regular bipartite graph with $d_{\text{cross}} = d - 4$. Complementing both $H$ and the selected $\gridth$, then relabelling the selected graph by a self-complementing permutation of $\gridth$, replaces $d_{\text{cross}}$ by $9 - d_{\text{cross}}$. Hence, up to complements, we may assume $d_{\text{cross}} \leq 4$.
Consider the cases:
\begin{enumerate}
        \item If $d_{\text{cross}} = 0$, $H$ is a disjoint union of two copies of $\gridth$.
	\item If $d_{\text{cross}} = 1$, the cross-edges form a perfect matching $\sigma\colon V(G) \to V'$. Since every automorphism of $G$ extends to $H$ and fixes $V'$ setwise, it must permute the matching edges, i.e., it acts on $V'$ via $\sigma$ in the same way it acts on $V(G)$. Thus $\sigma$ intertwines the action of $\Aut(G)$ on $V(G)$ and on $V'$, so $\sigma$ is an isomorphism of $\gridth$ (yielding the matching double cover $\gridth \bx K_2$) or an isomorphism from $\gridth$ to its complement (yielding the complement-matching double cover, which exists because $\gridth$ is self-complementary).
\leanpartialat{EPPAIII/BlockSystems/RookThreeSingletonOutside.lean}{141}%
\leanverifiedat{EPPAIII/BlockSystems/RookThreeMatchingModels.lean}{140}%
	\item The case $d_{\text{cross}} \in \{2,3\}$ is not possible. Under the $72$ automorphisms of $\gridth$, the orbits on two-element subsets have sizes $18,18$, and those on three-element subsets have sizes $6,6,36,36$. By EPPA, the multiset of neighbourhoods in $G$ of the nine vertices in $V'$ is invariant. No such invariant multiset of size nine exists for either degree.
\leanverifiedat{EPPAIII/BlockSystems/RookThreeEppaCrossDegree.lean}{28}%
	\item If $d_{\text{cross}} = 4$, consider the $4$-subsets $P(w)=N_H(w)\cap V(G)$, $w\in V'$. By EPPA, each $\Aut(G)$-orbit of such a profile is realised among the nine outside vertices. The orbits on $4$-subsets of the $3\times3$ rook's graph have sizes $9,9,36,36,36$. Hence the nine profiles are distinct and constitute one of the two size-nine orbits: the open neighbourhoods or the strict non-neighbourhoods of the nine rook vertices. Label the unique vertex with the corresponding profile by $w_x$ for each $x\in V(G)$. Every EPPA extension of $g\in\Aut(G)$ then sends $w_x$ to $w_{g(x)}$. Consequently $H[V']$, in these labels, is invariant under $\Aut(G)$ and is $4$-regular; it is $\gridth$ or $\overline{\gridth}$. The complementary outside graph is excluded by vertex-transitivity: the ordered adjacent-neighbour-pair counts at selected and outside vertices would be $20,24$ for open-neighbourhood profiles, or $24,20$ for strict non-neighbourhood profiles. With $H[V']\cong\gridth$ in the canonical labels, the two cross-profile orbits give the complement of the $2$-clique extension of $\gridth$ and its Taylor double, respectively.
\leanverifiedat{EPPAIII/BlockSystems/RookThreeDegreeFourConclusion.lean}{35}%
		\qedhere
\end{enumerate}
\end{proof}

The following result summarises the previous results for the case that $G$ is homogeneous or a disjoint union of cliques, and $H$ is non-homogeneous.

\begin{Proposition}\label{prop:imprimitive_summary}
Let $G$ be a homogeneous graph or a disjoint union of cliques. Let $H$ be a non-homogeneous, imprimitive, transitive EPPA witness for $G$ with $|H| \leq 2|G|$.
Then $|H| = 2|G|$ and, up to taking complements, one of the following holds:
\begin{enumerate}
    \item\label{case:skt} $G \cong sK_t$ ($s, t \ge 1$), and $H$ is a generalised clique cover of $G$ not isomorphic to $2sK_t$,
    \item\label{case:diffcliques} $G \cong K_l \dcup K_k$ ($l \neq k$), and $H$ is $2K_{l+k}$ connected by a perfect matching,
    \item\label{case:wagner} $G \cong 2K_2$, and $H$ is the Wagner graph,
    \item\label{case:homog} $G$ is homogeneous, and $H$ is $2G$ or the Taylor double of $G$,
    \item\label{case:c5} $G \cong C_5$, and $H$ is the prism $C_5 \bx K_2$ or the complement of the 2-clique extension of $C_5$,
    \item\label{case:r3} $G \cong \gridth$, and $H$ is $\gridth \bx K_2$, the complement of the $2$-clique extension of $\gridth$, or $\gridth \dcup \overline{\gridth}$ connected by a perfect matching.
\end{enumerate}
\end{Proposition}
\leaninterfaceat{EPPAIII/BlockSystems/ImprimitiveProposition617.lean}{227}%
\leaninterfaceat{EPPAIII/BlockSystems/ImprimitiveGlobalClassification.lean}{152}%
\leanverifiedat{EPPAIII/BlockSystems/ImprimitiveNamedSufficiency.lean}{114}%

\begin{proof}
Suppose first that $|H| < 2|G|$. Since $H$ is an imprimitive transitive EPPA witness, Proposition~\ref{prop:rank3} implies that $H$ is a clique, an independent set, or an imprimitive rank~3 graph. 
In the rank~3 case, let $\sim$ be the nontrivial invariant block equivalence. Since $\Aut(H)$ is transitive on ordered edges and on ordered non-edges, whether $u\sim v$ for distinct vertices depends only on adjacency. Nontriviality forces this relation to agree with adjacency or non-adjacency, so $H$ is a disjoint union of cliques or its complement. Vertex-transitivity forces the clique components to have equal sizes, and such graphs are homogeneous. The clique and independent-set cases are homogeneous as well. 
This contradicts the assumption that $H$ is non-homogeneous.

We must therefore have $|H| = 2|G|$. 
\leanverifiedat{EPPAIII/BlockSystems/ImprimitiveStrictOrder.lean}{51}%
Since $H$ is vertex-transitive and non-homogeneous, it cannot be a disjoint union of cliques: otherwise vertex-transitivity would force its clique components to have equal sizes, and such a graph is homogeneous.
If $G$ is a disjoint union of cliques of equal size ($G \cong sK_t$), Lemma~\ref{lem:sKt_outside} gives $H\setminus G\cong sK_t$, so Lemma~\ref{thm:sKt_witnesses} applies and shows that $H$ is a generalised clique cover of $G$ (excluding $2sK_t$, which is homogeneous), or $G \cong 2K_2$ and $H$ is the Wagner graph. 
\leaninterfaceat{EPPAIII/BlockSystems/Section6NonhomogeneousInterfaces.lean}{32}%
If $G$ is a disjoint union of cliques of differing sizes, the analysis preceding Lemma~\ref{lem:C5_10vertex} establishes that it must be $G \cong K_l \dcup K_k$ with $l \neq k$, and $H$ must be $2K_{l+k}$ connected by a perfect matching. This covers Cases~\ref{case:skt}, \ref{case:diffcliques}, and~\ref{case:wagner} in the statement of this proposition.

If $G$ is a homogeneous graph, Theorem~\ref{thm:gardiner} implies $G$ is either of the form $sK_t$ (or its complement), $C_5$, or $\gridth$. 
The case $G \cong sK_t$ is a disjoint union of cliques and is covered by Case~\ref{case:skt}. 
If $G \cong C_5$, Lemma~\ref{lem:C5_10vertex} exactly enumerates the four possibilities for $H$. The resulting graphs are $2C_5$, the Taylor double of $C_5$, the prism $C_5 \bx K_2$, and the complement of the 2-clique extension of $C_5$ (Cases~\ref{case:homog} and~\ref{case:c5}). 
If $G \cong \gridth$, Lemma~\ref{lem:R3_18vertex} establishes exactly the five possibilities. The resulting graphs are $2\gridth$, the Taylor double of $\gridth$, $\gridth \bx K_2$, the complement of the 2-clique extension of $\gridth$, and $\gridth \dcup \overline{\gridth}$ connected by a perfect matching (Cases~\ref{case:homog} and~\ref{case:r3}). 
If $G$ is the complement of $sK_t$, apply the equal-clique case to $(\overline G,\overline H)$; simultaneous complementation preserves EPPA. This gives the corresponding complementary alternatives, as allowed in the statement. 
\end{proof}

\section{General techniques}\label{sec:generaltechniques}

In this section, we present preliminary results on the structure of EPPA witnesses that are used in the classification of the primitive case in Section~\ref{sec:classification}. 

\subsection{Subconstituents of strongly regular graphs}

Let $H$ be a connected transitive strongly regular graph (so $H$ has diameter~2) and suppose that $H \in \ep$. 
In this section, we determine the structure of the subconstituents of~$H$. 
Recall that for $i \in \{1,2\}$ and $v \in V(H)$, the \emph{$i$-th subconstituent} $H_i^v$ of $H$ is the subgraph induced by the vertices of distance $i$ to $v$ in~$H$. As the isomorphism type of $H_i^v$ is independent of $v$, we usually simply write $H_i$. 

\begin{lemma}\label{lemma:eppaneighbor}
Let $H$ be a connected transitive strongly regular graph that is an EPPA witness for an induced subgraph~$G$. 
Let $v \in V(G)$ and set $G_i = H[V(H_i^v) \cap V(G)]$ for $i = 1, 2$. 
Then $H_i^v$ is an EPPA witness for~$G_i$. 
\end{lemma}
\leanverifiedat{EPPAIII/Primitive/Subconstituents.lean}{107}%

\begin{proof}
Let $\varphi$ be a partial automorphism of $G_1$. 
Additionally fixing $v$ yields a partial automorphism of $G$ as all vertices of $G_1$ are adjacent to $v$. 
Let $\hat{\varphi} \in \Aut(H)$ be the corresponding extension. 
As $v$ is fixed, $\hat{\varphi}$ preserves the set $V(H_1) = N_H(v)$. 
In particular, it restricts to an automorphism of $H_1^v$ that extends $\varphi$.
Similarly, we argue for partial automorphisms of~$G_2$. 
\end{proof}

We also use the group-theoretic version of the same argument.

\begin{Corollary}\label{cor:local-section}
Let $H$ be an EPPA witness for an induced subgraph $G$, let $v\in V(G)$,
and let $X$ be an induced subgraph of one of the two subconstituents
$G_i=G[V(H_i^v)\cap V(G)]$. Then $\Aut(X)$ is a section of
$\Aut(H)_v$.
More generally, if $U\subseteq V(G)\setminus V(X)$ and every automorphism
of $X$, extended by the identity on $U$, is a partial automorphism of $G$,
then $\Aut(X)$ is a section of $\Aut(H)_{(U)}$.
\end{Corollary}
\leanverifiedat{EPPAIII/Primitive/LocalSections.lean}{152}%

\begin{proof}
Let $A\leq\Aut(X)$ be the group in question (in the first assertion take
$A=\Aut(X)$ and also fix $v$). Every element of $A$, together with the
prescribed fixed vertices, extends by EPPA to an automorphism of $H$.
Let $\Theta$ be the subgroup of the corresponding pointwise stabiliser
which preserves $V(X)$ setwise. Restricting $\Theta\to\Aut(X)$ has image
containing $A$. 
Taking the inverse image of $A$ and quotienting by the kernel of the restriction map shows that $A$ is a section.\qedhere
\end{proof}

The following result, which relates the value of $\kappa$ for a strongly regular graph $H$ to that of its subconstituents, is the basis for the inductive approach in Section~\ref{sec:classification}.

\begin{Proposition}\label{prop:local}
	Let $H$ be a connected transitive strongly regular graph, and let $H_1$ and $H_2$ be the subconstituents of~$H$. 
    Then 
    \[\kappa(H) \leq 1 + \kappa(H_1) +  \kappa(H_2).\] 
    If $H \in \ep$, there exists $\alpha \in \{1,2\}$ with $H_\alpha \in \ep$.
    If in this case both $|H_1|$ and $|H_2|$ are even, then one of the following holds: 
    \begin{enumerate}
        \item $H_\alpha$ is a rank~3 graph, a clique, or an independent set, or, 
        \item $\kappa(H_1) = |H_1|/2$ and $\kappa(H_2) = |H_2|/2$. In particular, both subconstituents of $H$ are contained in $\ep$.
    \end{enumerate} 
\end{Proposition}
\leanverifiedat{EPPAIII/Primitive/EvenLocalRankThree.lean}{68}%

\begin{proof}
	Let $G$ be an induced subgraph of $H$ with $|G| = \kappa(H)$, and fix $v \in V(G)$. For $i = 1,2$, let $G_i = H[V(H_i^v) \cap V(G)]$. 
	By Lemma~\ref{lemma:eppaneighbor}, $H_i^v \cong H_i$ is an EPPA witness for $G_i$. In particular, we have $|G_i| \leq \kappa(H_i)$, so 
    \[\kappa(H) = |G| = 1 + |G_1| + |G_2| \leq 1 + \kappa(H_1) + \kappa(H_2).\]
	
	Now assume $H \in \ep$, that is, $\kappa(H) \geq |H|/2$.
Since $|H| = 1 + |H_1| + |H_2|$, it is impossible for both $|H_1|$ and $|H_2|$ to be odd, because that would force both $|H|$ and the regular degree $|H_1|$ to be odd, violating the handshake lemma on $H$.
    Suppose that both $|H_1|$ and $|H_2|$ are even.
    Then $|H|$ is odd and $H \in \ep$ forces $\kappa(H) > |H|/2$.
    By Proposition~\ref{prop:rank3}, $H$ is complete, empty, or a rank~3 graph. 
    In particular, both subconstituents are transitive.
    Then $|H|/2 \le 1 + \kappa(H_1) + \kappa(H_2)$ implies $\kappa(H_1) + \kappa(H_2) \ge |H_1|/2 + |H_2|/2 - 1/2$. Since~$\kappa$ has integral values, we have $\kappa(H_1) + \kappa(H_2) \geq |H_1|/2 + |H_2|/2$.
    Thus $\kappa(H_\alpha) > |H_\alpha|/2$ for some $\alpha \in \{1,2\}$, or $\kappa(H_1) = |H_1|/2$ and $\kappa(H_2) = |H_2|/2$.
    In the former case, $H_\alpha$ is a rank~3 graph, a clique, or an independent set by Proposition~\ref{prop:rank3}.
  
    Now let $|H_1|$ and $|H_2|$ have different parity. 
    Without loss of generality, assume that $|H_1|$ is even and $|H_2|$ is odd.
    Write $|H_1| =2m$ and $|H_2| =2l -1$, so $|H| = 2m+2l$.
    If $|G_1| \leq m-1$ and $|G_2| \leq l-1$, we have $|G| = 1 + |G_1|+|G_2| \leq 1 + m-1 + l-1 = m+l-1< |H|/2$, which contradicts $H \in \ep$. 
    Thus $|G_1| \geq m = |H_1|/2$ or $|G_2| \geq l > |H_2|/2$, and hence $H_1 \in \ep$ or $H_2 \in \ep$. 
\end{proof}

\subsection{Neighbourhoods and an application to geometric graphs}

In this section, we derive tools that will be applied to graphs stemming from polar spaces and other geometric objects in Section~\ref{sec:classification}.
We first prove an auxiliary lemma concerning the neighbourhood of a fixed vertex. 

\begin{lemma}\label{lemma:boundneighboringset}
	Let $H$ be an EPPA witness for an induced subgraph $G$. Suppose that $U \subseteq V(G)$ is a set of vertices such that $\Aut(H)_{(U)} = 1$. Then $|G| \leq 2^{|U|} + |U|.$ 
\end{lemma}
\leanverifiedat{EPPAIII/Primitive/NeighbourhoodBound.lean}{37}%

\begin{proof}
	Assume $|V(G) \setminus U| > 2^{|U|}$. By the pigeonhole principle, there exist distinct vertices $v_1, v_2 \in V(G) \setminus U$ having the same neighbours in $U$. Exchanging $v_1$ and $v_2$ and fixing $U$ pointwise is a partial automorphism of $G$ that cannot be extended to an automorphism of~$H$. 
    This is a contradiction. 
\end{proof}

The results will provide the set $U$ used in the previous lemma for graphs stemming from finite geometries.

\begin{lemma}\label{lemma:subsetspv}
Let $q = p^r$ for a prime number $p$ and $r \geq 1$, and let $\Delta$ be a subgroup of $\GammaL_n(q)$. 
Let $X \subseteq \F_q^n$ and let $Y \coloneqq \langle X \rangle_{\F_q}$ be the subspace spanned by $X$. 
Set $y \coloneqq \dim Y$. Then one of the following holds: 
	\begin{enumerate}
		\item There exists a proper subfield $F$ of $\F_q$ and an $\F_q$-basis $\{x_1, \dots, x_y\} \subseteq X$ of $Y$ with $X \subseteq \langle x_1, \dots, x_y \rangle_F$. 
        Then $|X| \leq \sqrt{q}^y$.
		\item There exist $x_1, \dots, x_s \in X$ with $s \leq y+ \log_2(r)$ such that $\Delta_{(x_1, \dots, x_s)}$ fixes $Y$ pointwise. 
	\end{enumerate}
\end{lemma}
\leanverifiedat{EPPAIII/Primitive/SemilinearStabilizer.lean}{18}%

\begin{proof}
	Assume that (i) does not hold. 
    Let $\{x_1, \dots, x_y\} \subseteq X$ be a basis of $Y$. 
	Then $\Delta_{(x_1, \dots, x_y)}|_{Y}$ is a subgroup of the Galois group $\Gal(\F_q/\F_p)$ of $\F_q$ over $\F_p$, the latter acting on the coordinates of the vectors with respect to the fixed basis $\{x_1, \dots, x_y\}$. 
	As (i) is violated, there exists $x_{y+1} \in X \setminus\langle x_1, \dots, x_y \rangle_{\F_p}$. 
	Suppose that there exists a proper subfield $F_{y+1}$ of $\F_q$ such that $x_{y+1}\in \langle x_1, \dots, x_y \rangle_{F_{y+1}}$. Then there exists $x_{y+2} \in X \setminus \langle x_1, \dots, x_y \rangle_{F_{y+1}}$. 
	Continuing this way, we obtain a proper chain $\F_p \subsetneq F_{y+1} \subsetneq F_{y+2} \subsetneq \dots \subsetneq \F_q$ of subfields of $\F_q$ and corresponding points $x_{y+1}, x_{y+2}, \dots \in X$. 
	Clearly, the chain of subfields contains at most $\log_2(r)$ proper extensions of $\F_p$.
	In particular, we find $x_1, \dots, x_s \in X$ with $s \leq y + \log_2(r)$ such that $\Delta_{(x_1, \dots, x_s)}$ fixes $Y$ pointwise. 
\end{proof}

\subsection{Clique extensions} 
Recall that for $\ell \in \N$, the \emph{$\ell$-clique extension} of a graph~$G$ is the graph $\hat{G} \cong G[K_\ell]$ with vertex set $[\ell] \times V(G)$ and $(i,v) \sim (j,w)$ if $v \sim w$ or $i \neq j$ and $v = w$. 
We consider the projection map $\pi \colon \hat{G} \to G$, $(i,x) \mapsto x$. 
For an induced subgraph $S$ of $\hat{H}$, it is easily seen that $\pi(S)$ is an induced subgraph of $H$. 
We call distinct vertices $v,w \in V(G)$ \emph{twins} if $v$ and $w$ have the same neighbours in $V(G) \setminus \{v,w\}$. 

\begin{lemma}\label{lemma:cliqueextension}
Let $\ell \in \N$. Let~$H$ be a graph without twins, and $\hat{H}$ its $\ell$-clique extension. If $\hat{H}$ is an EPPA witness for an induced subgraph~$\hat{G}$, then~$H$ is an EPPA witness for $\pi(\hat{G})$.
\end{lemma}

\leanverifiedat{EPPAIII/Primitive/CliqueExtension.lean}{125}%

\begin{proof}
Let $\alpha$ be a partial automorphism of $\pi(\hat{G})$ with domain $D \subseteq V(\pi(\hat{G}))$. For $d  \in D$, choose $i \in [\ell]$ such that $(i,d) \in V(\hat{G})$ and define $\hat{\alpha}\left((i,d)\right) = (i',\alpha(d))$, where $i'$ is chosen such that $(i',\alpha(d)) \in V(\hat{G})$.
We claim that this defines a partial automorphism of~$\hat{G}$. Clearly,~$\hat{\alpha}$ is injective as $\alpha$ is injective. Let $d, d' \in D$ and $i,j \in [\ell]$. If $(i,d)\sim (j,d')$, then by assumption $d \neq d'$, so $d \sim d'$. We then have $\alpha(d) \sim \alpha(d')$ in $H$ and hence $\hat{\alpha}((i,d)) = (i',\alpha(d)) \sim (j', \alpha(d')) = \hat{\alpha}((j,d'))$.
Similarly, we argue if $(i,d)$ and $(j,d')$ are non-adjacent. 

Let $\hat{\beta} \in \Aut(\hat{H})$ be an extension of $\hat{\alpha}$. Note that for fixed $v \in V(H)$, any two vertices from $[\ell] \times \{v\}$ are twins in $\hat{H}$. 
As $H$ does not contain twins, no other pair of vertices can be twins. Thus~$\hat{\beta}$ permutes the sets $[\ell] \times \{v\}$ for $v \in V(H)$. Then $\beta \colon H \to H$, $h \mapsto \pi(\hat{\beta}(i,h))$ yields the same map for every $i \in [\ell]$. 
It is easily seen that $\beta$ defines an automorphism of $H$ that extends $\alpha$. Thus $H$ is an EPPA witness for $\pi(\hat{G})$. 
\end{proof}

\begin{Corollary}\label{cor:kappacliqueextension}
Let $\ell \in \N$. 
Let $H$ be a graph without twins, and let $\hat{H}$ be the $\ell$-clique extension of $H$. 
Then $\kappa(\hat{H}) \leq \ell \kappa(H)$. 
For a connected subgraph $\hat{G}$ of $\hat{H}$ for which $\hat{H}$ is an EPPA witness, we have $|\hat{G}| \leq \max\{\ell, \kappa(H)\}$. 
\end{Corollary}
\leanverifiedat{EPPAIII/Primitive/CliqueExtension.lean}{235}%

\begin{proof}
Assume that in $\hat{G}$, there are vertices $(i,v)$, $(j,v)$, and $(i',w)$ for $i,j,i' \in [\ell]$ with $i \neq j$ and adjacent $v,w \in V(H)$. 
Fixing $(i,v)$ and mapping $(j,v)$ to $(i',w)$ is a partial automorphism of $\hat{G}$. 
However, we have seen in the proof of Lemma~\ref{lemma:cliqueextension} that $\Aut(\hat{H})$ preserves the partition into the sets $[\ell]\times \{u\}$ for $u \in V(G)$, so this is a contradiction.	
Thus every connected component of $\hat{G}$ is a clique of size at most $\ell$, or contains at most one vertex from each set $[\ell] \times \{v\}$. 
We thus obtain $|\hat{G}| \leq \ell |\pi(\hat{G})| \leq \ell \kappa(H)$ as $H$ is an EPPA witness for $\pi(\hat{G})$ by Lemma~\ref{lemma:cliqueextension}.
If $\hat{G}$ is connected, it is either a single clique or contains at most one vertex from each set $[\ell] \times \{v\}$ for $v \in V(G)$. 
In the former case, we have $|\hat{G}| \leq \ell$.
In the latter, $\pi(\hat{G}) \cong \hat{G}$ and as~$H$ is an EPPA witness for $\pi(\hat{G})$ by Lemma~\ref{lemma:cliqueextension}, we have $|\hat{G}| \leq \kappa(H)$.
\end{proof}

\subsection{Further reduction results}\label{sec:local-recognition-reductions}

We will use the following reduction for (complement-) triangular subconstituents. 

\begin{Proposition}\label{prop:locally-triangular-recognition}
Let $H$ be a connected strongly regular graph. 
\begin{enumerate}
    \item If $H_1\cong T(m)$, then $H$ is $K_{2,2,2,2}$, the complement of the
Clebsch graph, the half-graph of the folded $m$-cube for $m\in\{8,10\}$, or
the half-graph of the graph of cosets of the extended binary Golay code.
\item If $H_1\cong\overline{T(m)}$ and $m \geq 5$, then $H = \overline{T(m+2)}$ or $m  = 6$ and $H = \NO^-_6(2)$.
\end{enumerate}
\end{Proposition}
\leanpartialat{EPPAIII/Primitive/LocalKneserRecognition.lean}{42}%

\begin{proof}
The triangular statement is Makhnev's classification~\cite{MAK01}. 
Now assume that $H_1$ is complement-triangular. 
Let $(v,k,\lambda,\mu)$ denote the parameters of $H$.
The connected locally complement-triangular graphs are classified in~\cite[Theorem~2]{HAL85}. 
These are the stated triangular graphs, together with two exceptional graphs which are locally $\overline{T(5)}$, and three which are locally $\overline{T(6)}$. 
The exceptional locally $\overline{T(5)}$ graphs have orders $63$ and $65$, respectively.
Since~$H$ is locally $\overline{T(5)}$, we have $k = 10$ and $\lambda = 3$, which yields
$60=(|H|-11)\mu$. 
This excludes both possibilities. 
The locally $\overline{T(6)}$ exceptions have orders $32$ and $36$, the latter graph being $\NO_6^-(2)$. 
In this case, we have
$k=15$ and $\lambda=6$, which yields $120=(|H|-16)\mu$. 
This excludes the graph of order $32$.
\end{proof}

\begin{lemma}\label{lem:srg-generalised-cover-homogeneous}
A strongly regular generalised clique cover, or the complement of one, is
homogeneous.
\end{lemma}
\leanverifiedat{EPPAIII/Primitive/StronglyRegularCovers.lean}{519}%

\begin{proof}
Let $H$ be a strongly regular generalised clique cover of $s K_t$ for $s,t \in \N$, so $|H| = 2st$.
We use the notation from Definition~\ref{def:generalizedcover}. 
In particular, we have $X\in\{0,1,M,\overline M\}$ and $Y\in\{0,1\}$.
Note that if a generalised clique cover has at most four vertices, it is a disjoint union of cliques of equal size or the complement, and thus homogeneous. 

The cases $(X,Y) = (0,0)$ and $(X,Y) = (1,0)$ yield
$H = 2sK_t$ and $H = sK_{2t}$, respectively. 
For $(X,Y) = (0,1)$ and $s > 1$, comparing the two types of non-edges (those within the copy of $sK_t$ and those in between) gives $(s-2)t=0$, so $s = 2$ and hence $H = s K_{2t}$. 
If $s = 1$, then $H = 2 K_t$.
For $(X,Y) = (1,1)$, comparing an edge inside a clique with
a cross-edge gives $t-2+st=2(t-1)$, hence $s=1$ unless $t=1$. 
Thus $H = K_{2t}$ or $H = K_{s,s}$, respectively.
For $(X,Y) = (M,0)$, we obtain $t=1$, so $H = s K_2$, or $s=1$. 
In this latter case comparing the two edge types as above yields $t=2$.
For $(X,Y) = (M,1)$, the same argument yields $st=2$ and thus $H = C_4$ unless $t=1$.
In this case, $H = K_{s,s}$.
For $(X,Y) = (\overline M,0)$, we obtain $t=1$ or $s=1$, and thus $H = 2s K_1$ or $H = \overline{t K_2}$.
Finally, for $(X,Y) = (\overline M,1)$, we again obtain $s = 1$ or $t = 1$. 
In the first case, we have $H = \overline{t K_2}$.
If $t=1$, the two non-edge types force $s\le2$.
Thus in all cases $H$ is a disjoint union of equal cliques or its complement. The complementary case is analogous.
\end{proof}

\section{Classification}\label{sec:classification}

In this section, we classify the finite transitive graphs $H$ which are EPPA witnesses for induced subgraphs $G$ of at least half of their order, thus proving the main theorem (Theorem~\ref{thmintro:classification}).
The proof considers a counterexample $\hc$ of minimal order and derives a contradiction.

This section is structured in the following way: 
In Section~\ref{sec:red}, we present several reduction steps on the structure of the minimal counterexample~$\hc$ and its subconstituents. 
In particular, it allows us to assume that~$\hc$ is a rank~3 graph. 
In the following subsections, we go through the classification of rank~3 graphs, following the presentation in~\cite[Chapter~11]{BRO22}.
The rank 3 graphs are sorted by the rank 3 groups they are constructed from. 
They are categorised into three types: wreath product, groups with a simple socle, and affine groups. In the second case, we distinguish the cases where the socle is alternating, a simple group of classical Lie type, a simple group of exceptional Lie type, or a sporadic simple group.
(The notion of the socle of a group is only used for the case distinction, we will not actually need it.)
Note that graphs constructed from different groups may be isomorphic as the group used to construct the graph is not necessarily its full automorphism group (it is, however, guaranteed to be a subgroup of the automorphism group).

\subsection{Properties of a minimal counterexample}\label{sec:red}
Throughout, we assume that~$\hc$ is a counterexample of minimal order to Theorem~\ref{thmintro:classification}. 
We fix $\gc$ to be an induced subgraph of~$\hc$ with $|\gc|\geq |\hc|/2$ for which $\hc$ is an EPPA witness and let $\gc_i = \hc[V(\gc) \cap V(\hc_i)]$ for $i = 1,2$.
Clearly, $\hc$ is not homogeneous.
If~$\hc$ is imprimitive, then $\hc$ is in the list of graphs in Theorem~\ref{thmintro:classification} by Theorem~\ref{theorem:imprimitive}, Lemma~\ref{lemma:doublecover}, and Proposition~\ref{prop:imprimitive_summary}. This is a contradiction. Hence~$\hc$ is primitive. 
By Proposition~\ref{prop:rank3}, $\hc$ is a rank 3 graph.
As also the complement of $\hc$ is a counterexample of minimal order to Theorem~\ref{thmintro:classification}, we may assume $k \leq \frac{|\hc|-1}{2}$, where $k$ denotes the vertex degree in~$\hc$. 

Throughout, we fix $\vc \in V(\gc)$ and let $\hc_1$ and $\hc_2$ be the subconstituents of $\hc$ with respect to $\vc$.
Both $\hc_1$ and $\hc_2$ are transitive as~$\hc$ is a rank~3 graph.
By Proposition~\ref{prop:local}, there is $\alpha \in \{1,2\}$ such that $|\gc_\alpha| \geq |\hc_\alpha|/2$.
As $\hc$ is a counterexample of minimal order, $\hc_\alpha$ is one of the graphs listed in Theorem~\ref{thmintro:classification}.

We first exclude the possibility that $\hc_\alpha$ is one of the small exceptional graphs in Theorem~\ref{thmintro:classification}.

\begin{table}[htbp]
\centering
\small
\setlength{\tabcolsep}{3pt}
\begin{tabular}{|p{4.0cm}|c|c|c c c c|p{1.75cm}|c c c c|p{1.75cm}|}
\hline
candidate & $|V|$ & deg & \multicolumn{5}{c|}{as first subconstituent} & \multicolumn{5}{c|}{as second subconstituent} \\
\cline{4-13}
subconstituent(s) & & & $v$ & $k$ & $\lambda$ & $\mu$ & rank--3 graph & $v$ & $k$ & $\lambda$ & $\mu$ & rank--3 graph \\
\hline
$C_5$ & 5 & 2 &  &  &  &  & -- &  &  &  &  & -- \\
\hline
$R_3$ & 9 & 4 & $16$ & $9$ & $4$ & $6$ & $\overline{R_4}$ & $16$ & $6$ & $2$ & $2$ & $R_4$ \\
\hline
$2C_5$ & 10 & 2 &  &  &  &  & -- &  &  &  &  & -- \\
\hline
$2R_3$ & 18 & 4 &  &  &  &  & -- &  &  &  &  & -- \\
\hline
Taylor double of $C_5$ & 10 & 4 & $36$ & $10$ & $4$ & $2$ & $R_6$ & $21$ & $10$ & $3$ & $6$ & $\overline{T(7)}$ \\
$C_5[\overline{K_2}]$ &  &  &  &  &  &  &  &  &  &  &  &  \\
\hline
Taylor double of $R_3$ & 18 & 8 & $37$ & $18$ & $8$ & $9$ & $P(37)$ & $55$ & $36$ & $21$ & $28$ & $\overline{T(11)}$ \\
$R_3[\overline{K_2}]$ &  &  & $100$ & $18$ & $8$ & $2$ & $R_{10}$ & $\mathbf{35}$ & $\mathbf{16}$ & $\mathbf{6}$ & $\mathbf{8}$ & $\overline{O_6^+(2)}$ \\
\hline
Wagner graph & 8 & 3 & $17$ & $8$ & $3$ & $4$ & $P(17)$ & $15$ & $6$ & $1$ & $3$ & $\overline{T(6)}$ \\
 &  &  & $25$ & $8$ & $3$ & $2$ & $R_5$ &  &  &  &  &  \\
\hline
$C_5 \bx K_2$ & 10 & 3 & $21$ & $10$ & $3$ & $6$ & $\overline{T(7)}$ & $16$ & $5$ & $0$ & $2$ & Clebsch \\
\hline
$R_3 \bx K_2$ & 18 & 5 &  &  &  &  & -- &  &  &  &  & -- \\
$R_3 \dcup \overline{R_3}$ + matching &  &  &  &  &  &  &  &  &  &  &  &  \\
\hline
icosahedron & 12 & 5 & $25$ & $12$ & $5$ & $6$ & $P(25)$ & $28$ & $15$ & $6$ & $10$ & $\overline{T(8)}$ \\
 &  &  & $49$ & $12$ & $5$ & $2$ & $R_7$ &  &  &  &  &  \\
\hline
$R_4$ & 16 & 6 & $\mathbf{35}$ & $\mathbf{16}$ & $\mathbf{6}$ & $\mathbf{8}$ & $\overline{O_6^+(2)}$ & $25$ & $8$ & $3$ & $2$ & $R_5$ \\
\hline
Clebsch graph & 16 & 5 &  &  &  &  & -- & $27$ & $10$ & $1$ & $5$ & $\overline{\text{Schl\"afli}}$ \\
\hline
Johnson $J(6,3)$ & 20 & 9 & $41$ & $20$ & $9$ & $10$ & $P(41)$ & $66$ & $45$ & $28$ & $36$ & $\overline{T(12)}$ \\
 &  &  & $121$ & $20$ & $9$ & $2$ & $R_{11}$ & $\mathbf{36}$ & $\mathbf{15}$ & $\mathbf{6}$ & $\mathbf{6}$ & $\NO^-_6(2)$ \\
\hline
Schl\"afli graph & 27 & 16 &  &  &  &  & -- & $\mathbf{64}$ & $\mathbf{36}$ & $\mathbf{20}$ & $\mathbf{20}$ & $\overline{\VO^-_6(2)}$ \\
\hline
\end{tabular}
\caption{Rank--3 graphs whose parameters are compatible with the indicated graph(s) as a first or second subconstituent. Bold parameter sets require separate treatment. Consecutive graph names with blank order and degree share the preceding order--degree pair and therefore the same parameter screen.
See Section~\ref{sec:geometries} for a definition of the graphs $O_6^+(2), \VO_6^-(2)$ and $\NO_6^-(2)$.}
\label{tab:srg_extensions}
\end{table}

\begin{lemma}\label{lemma:smallconstituents}
	The subconstituent $\hc_\alpha$ is none of the following graphs or their complements: 
\begin{enumerate}
    \item $C_5$ or $\gridth$,
    \item $2C_5$ or $2\gridth$,
    \item Taylor double of $C_5$ or $\gridth$,
    \item one of the sporadic graphs in Theorem~\ref{thmintro:classification}\,(4),
\end{enumerate}
\end{lemma}
\leaninterfaceat{EPPAIII/Primitive/SmallConstituentCases.lean}{79}%

\begin{proof}
By assumption, $\hc$ is a primitive rank~3 graph that is a counterexample of minimal order to Theorem~\ref{thmintro:classification}.
By replacing $\hc$ by its complement, we may assume that $\hc_\alpha$ is one of the graphs in Theorem~\ref{thmintro:classification} (not a complement thereof).

Write $(v,k,\lambda,\mu)$ for the parameter set of $\hc$, and let $v_s$ and $k_s$ denote the order and regular degree of the candidate subconstituent $\hc_\alpha$.
If $\alpha=1$, then $k=v_s$ and $\lambda=k_s$, while if $\alpha=2$, then
$v-k-1=v_s$ and $k-\mu=k_s$. 
Together with~\eqref{eq:stronglyregular}, these equations leave only finitely many possible parameter sets.

Table~\ref{tab:srg_extensions} lists every rank~3 graph in~\cite[Table~11.8]{BRO22} whose parameters satisfy these necessary equations for one of the graphs in the statement of the lemma.
Thus the table is a parameter screen: an entry does not assert that the indicated rank~3 graph actually has $\hc_\alpha$ as its subconstituent.
Graphs with the same order and degree are grouped because they give identical parameter equations.
The source lists only the member with smaller valency from each complementary pair. When the two valencies are equal, this convention does not choose an orientation; we therefore apply the standard complement formula and test both parameter orientations, displaying those relevant to $\hc$.

Every non-bold entry is already disposed of by the general parts of the classification.
Indeed, Paley graphs, rook's graphs, triangular graphs, and their complements are either contained in Theorem~\ref{thmintro:classification} or are known not to belong to $\ep$ by~\cite[Theorems~2 and~3]{Eurocomb} (see also Section~\ref{sec:wreathproduct} and Lemma~\ref{lemma:paleypeisert}); the remaining non-bold sporadic graphs are themselves among the graphs in Theorem~\ref{thmintro:classification}, up to complementation.
Consequently, only the bold parameter sets require separate treatment.
They correspond to the graphs $\overline{O_6^+(2)}$, $\NO_6^-(2)$, and $\overline{\VO_6^-(2)}$.
These cases are excluded computationally with the methods described in Section~\ref{sec:computer}.
\end{proof}

\begin{Remark}\label{rem:table-subconstituent-check}
Table~\ref{tab:srg_extensions} is deliberately only a parameter screen.  The parameters of a strongly regular graph determine the orders and degrees of its two subconstituents, but they do not in general determine their isomorphism types.  Thus the existence of a rank~3 graph with a parameter set occurring in the table does not by itself imply that the candidate graph is actually its first or second subconstituent.

As an independent consistency check, we constructed each named rank~3 graph occurring in Table~\ref{tab:srg_extensions} (using the relevant complement when necessary), extracted its first and second subconstituents at a vertex, and compared the relevant one with the candidate graph by exact graph isomorphism.  Among the $30$ parameter-compatible candidate/position/host entries, $9$ are actual occurrences and $21$ are not. 
The actual occurrences are: $R_3$ as the first subconstituent of $\overline{R_4}$ and as the second subconstituent of $R_4$; $R_3[\overline{K_2}]$ as the second subconstituent of $\overline{O_6^+(2)}$; the Wagner graph as the first subconstituent of $P(17)$; $R_4$ as the first subconstituent of $\overline{O_6^+(2)}$ and as the second subconstituent of $R_5$; the Clebsch graph as the second subconstituent of $\overline{\text{Schl\"afli}}$; $J(6,3)$ as the second subconstituent of $\NO^-_6(2)$; and the Schl\"afli graph as the second subconstituent of $\overline{\VO^-_6(2)}$.  This computation is not used in the proof of Lemma~\ref{lemma:smallconstituents}; it only records which of the necessary parameter possibilities are genuine extensions.
\end{Remark}

Next, we show that neither subconstituent of the minimal counterexample is (complement-) triangular. 
We first consider two individual graphs. 

\begin{Example}[$2^8.S_{10}$ graph on 256 vertices]\label{ex:256}
Assume that $\hc$ is the rank~3 graph with parameters $(256, 45, 16, 6)$ whose point stabilisers are isomorphic to $S_{10}$ (see~\cite[Section~10.57]{BRO22}).
Its local graph is $T(10)$, $\hc_2$ has 210 vertices. 
By Theorem~\ref{thm:latticesintriangular}, we have $|\gc_1| \leq 25$, so $|\gc_2|\geq 102$. 
Fix $w \in V(\gc_2)$, so $\vc$ and $w$ are non-adjacent vertices in $V(\gc)$. 
We have $|\Aut(\hc)_{(\vc,w)}|  = 17280$ by the orbit-stabiliser theorem. Now $w$ has at most $25$ neighbours in $V(\gc)$ and thus at least $102-25-1 = 76$ non-neighbours in $\gc_2$. 
Fix such a non-neighbour $n_1$. 
The group $\Aut(\hc)_{(\vc,w)}$ acts on the non-neighbours of $w$ in $V(\hc_2)$, so $|\Aut(\hc)_{(\vc,w,n_1)}| \leq \lfloor17280/76\rfloor = 227.$
At least $75-25 = 50$ vertices in $\gc_2$ are neither adjacent to $w$ nor to $n_1$. 
Pick such a vertex $n_2$. Then $|\Aut(\hc)_{(\vc,w,n_1,n_2)}| \leq 227/50 < 5$. 
Repeating this argument once more yields a contradiction. 
\end{Example}
\leanverifiedat{EPPAIII/Primitive/LocallyTriangularExclusions.lean}{153}%

\begin{Example}[$2^{11}.M_{24}$ graph on 2048 vertices]\label{ex:m24}
Assume that $\hc$ is the $2^{11}.M_{24}$ graph on 2048 vertices (see~\cite[Section~10.84]{BRO22}) with point stabilisers isomorphic to the Mathieu group $M_{24}$.
Its local graph is $T(24)$ of order $276$.
Assume that $|\gc_1| \geq 134$. 
Then by Theorem~\ref{thm:latticesintriangular}, $\gc_1$ is a subgraph of an $r \times s$-lattice graph with $r + s \leq 24$. 
As $|M_{24}| = 244823040 $ is not divisible by $9!$, $M_{24}$ does not contain a section isomorphic to $S_9$.
In each row and column of the lattice, $\gc_1$ can thus contain at most 8 vertices. 
This yields $|\gc_1| \leq \min(r,s) \cdot 8 \leq 12 \cdot 8 =96$, which is a contradiction. 
Hence $|\gc_1| \leq 133$. 
This implies $|\gc_2| > |\hc_2|/2$ and Proposition~\ref{prop:rank3} yields that $\hc_2$ is a rank~3 graph, a clique, or an independent set. 
All three possibilities can be excluded from the parameters. 
This is a contradiction.
\end{Example}
\leanverifiedat{EPPAIII/Primitive/LocallyTriangularExclusions.lean}{202}%

\begin{lemma}\label{lem:no-triangular-subconstituent}
Neither subconstituent of the minimal counterexample $\hc$ is (complement-) triangular.
\end{lemma}
\leaninterfaceat{EPPAIII/Primitive/TriangularConstituentReduction.lean}{118}%

\begin{proof}
Assume the contrary.
By replacing $\hc$ by its complement we may assume that $\hc_1$ is (complement-) triangular. 
We apply Proposition~\ref{prop:locally-triangular-recognition}.
The imprimitive and Clebsch cases are already contained in
Theorem~\ref{thmintro:classification}, similarly the triangular graphs. 
The exceptional graph $\NO^-_6(2)$ was excluded in Lemma~\ref{lemma:smallconstituents}, the $64$-vertex locally triangular case (the complement of $\VO^+_6(2)$) can be excluded with the computational methods from Section~\ref{sec:computer}. 
The remaining two locally triangular possibilities, on $256$ and $2048$ vertices, were considered in Examples~\ref{ex:256} and~\ref{ex:m24}.
This is a contradiction.
\end{proof}

If $\hc_\alpha$ is a generalised clique cover (see Definition~\ref{def:generalizedcover}) or the complement thereof, we make the following observation:

\begin{Remark}
Assume that $\hc_\alpha$ is a non-homogeneous generalised clique cover or its complement, so $\kappa(\hc_\alpha) = |\hc_\alpha|/2$. 
Let $\hc_\beta$ be the other subconstituent. 
If $|\hc_\beta|$ is even, then $\hc_\beta \in \ep$ by Proposition~\ref{prop:local}. 
As the small cases have been excluded, $\hc_\beta$ is a disjoint union of cliques or the complement, or a generalised clique cover, or the complement thereof. 
\end{Remark}
\leaninterfaceat{EPPAIII/Primitive/CoverHalfReduction.lean}{14}%

We summarise the reductions in the following hypothesis, which will be made for the remainder of Section~\ref{sec:classification}.

\begin{Assumption}\label{ass:classification}
We assume that $\hc$ is a counterexample of minimal order to Theorem~\ref{thmintro:classification}, and that $\gc$ is an induced subgraph of $\hc$ with $|\gc| \geq |\hc|/2$. 
We fix $\vc \in V(\gc)$, let $\hc_1$ and $\hc_2$ be the subconstituents of $\hc$ with respect to $\vc$, and let $\gc_i = \hc[V(\gc) \cap V(\hc_i)]$ for $i = 1,2$.

By the previous results,~$\hc$ is a primitive rank~3 graph. 
There exists $\alpha \in \{1,2\}$ such that $|\gc_\alpha| \geq |\hc_\alpha|/2$. 
Moreover, $\hc_\alpha$ is a disjoint union of cliques of equal size or its complement (i.e., homogeneous), or a (complement of a) non-homogeneous generalised clique cover.
If neither $\hc_1$ nor $\hc_2$ is homogeneous, then one of the following cases occurs: 
\begin{enumerate}
    \item both $\hc_1$ and $\hc_2$ are generalised clique covers (or the complement) and $|\gc_i| = |\hc_i|/2$ for $i = 1,2$, or,
    \item $|\hc_1|$ and $|\hc_2|$ have different parity, and $|\hc_\alpha|$ is even.
\end{enumerate}
In the following, we write $(v,k,\lambda,\mu)$ for the parameters of $\hc$.
\end{Assumption}

\begin{Remark}\label{rem:factorialboundstabilizer}
Assume that $\hc_\alpha$ is a generalised clique cover or the complement.
If $\hc_\alpha$ is non-homogeneous, we have $\gc_\alpha \cong sK_t$ or the complement with $st = |\hc_\alpha|/2$ (case~(3)\,(b) in Theorem~\ref{thmintro:classification}), or $\gc_\alpha \cong K_{l_1} \dcup K_{l_2}$ with $l_1 + l_2 = |\hc_\alpha|/2$ and $\hc_\alpha$ is $2 K_{|\hc_\alpha|/2}$ connected by a perfect matching (case~(3)\,(c) in Theorem~\ref{thmintro:classification}).
In both cases, $\Aut(\gc_\alpha)$ contains a section isomorphic to the symmetric group on $\lfloor \sqrt{|\hc_\alpha|/2}\rfloor$ elements by Remark~\ref{rem:sectionwreath}, and 
by Corollary~\ref{cor:local-section}, $\Aut(\gc_\alpha)$ is a section of $\Aut(\hc)_{\vc}$. 
If $\hc_\alpha$ is homogeneous, $\hc_\alpha$ is $sK_t$ with $st = |\hc_\alpha|$ or the complement. 
Then $\gc_\alpha$ contains a clique or an independent set of size at least $\lfloor \sqrt{|\hc_\alpha|/2} \rfloor$.
By Corollary~\ref{cor:local-section}, $\Aut(\hc)_{\vc}$ has a section isomorphic to the symmetric group on $\lfloor \sqrt{|\hc_\alpha|/2} \rfloor$  elements.
In particular, in both cases $\lfloor \sqrt{\min\{k, v-k-1\}/2}\rfloor!$ divides $|\Aut(\hc)_{\vc}|$.
\end{Remark}

We now go through the list of rank~3 graphs, following~\cite[Section~11]{BRO22}. 
The graphs are sorted according to the socles of the corresponding rank~3 groups (which we only need for the case distinction, not for the actual proof).

\subsection{Wreath product}\label{sec:wreathproduct}

By \cite[Section 11.2]{BRO22}, the only rank~3 graphs in this case are the rook's graphs $R_n$. By \cite[Theorem~2]{Eurocomb}, we have $R_n \in \ep$ if and only if $n \leq 4$.
Since $R_n$ is homogeneous for $n \leq 3$ and the possibilities for $n = 4$ are covered by Theorem~\ref{thmintro:classification} (see~\cite[Theorem~2]{Eurocomb}), $\hc$ is not a rook's graph.

\subsection{Alternating socle}\label{sec:alternatingsocle}

The graphs in this class are described in \cite[Section 11.3.1]{BRO22}. The only infinite family are triangular graphs, which are covered by Theorem~\ref{thmintro:classification}.
As for individual examples, by \cite[Theorem 11.3.1]{BRO22}, we need to consider the graphs $O_6^+(2)$ and $\NO_8^+(2)$, as well as the unique rank~3 graph $K$ with parameters $(126,25,8,4)$.
The graph $O_6^+(2)$ is not in~$\ep$ by Lemma~\ref{lemma:smallconstituents}. 
The graph $\NO_8^+(2)$ will be treated in Lemma~\ref{lem:o2} below.
Now consider the graph $K$ on $126$ vertices. Its first subconstituent is $\gridfi$.
By~\cite[Theorem~2]{Eurocomb}, we have $\kappa(\gridfi) \leq 11$. 
The second subconstituent is not a rank~3 graph by \cite[Section~11.6]{BRO22}.
By Proposition~\ref{prop:local}, we obtain $K \notin \ep$.

\subsection{Classical simple socle}

These graphs are described in~\cite[Section~11.3.2]{BRO22}.
We first consider the infinite families and treat the individual examples at the end. 

\subsubsection{Grassmann graphs} Let $q = p^r$ for some prime number $p$ and $r \in \N$, and let $n \geq 4$. 
The vertices of the \emph{Grassmann graph} $G(n,q)$ in dimension $n$ over $\F_q$ are the 2-dimensional subspaces of $\F_q^n$. Two vertices are adjacent if the corresponding spaces intersect in a line.
In the equivalent projective formulation, the vertices are lines in $P(\F_q^n)$, and two vertices are adjacent if the corresponding lines intersect in a point.
For a discussion of the properties of these graphs, see~\cite[Section~3.5]{BRO22}.
The graphs $G(4,q) \cong O_6^+(q)$ will be considered in Lemma~\ref{lemma:polarspaces} below.

\begin{lemma}\label{lemma:grassmann}
The minimal counterexample~$\hc$ is not $G(n,q)$ for $n \geq 5$ and any prime power~$q$.
\end{lemma}
\leaninterfaceat{EPPAIII/Primitive/RankThreeCases.lean}{73}%

\begin{proof}
Assume that $\hc = G(n,q)$ for some $n \geq 5$ and a prime power $q$. 
Write $q = p^r$ for a prime number $p$ and $r \in \N$.
It suffices to show that neither subconstituent of $\hc$ is a disjoint union of cliques of equal size, a (non-homogeneous) generalised clique cover, or the complement of one of these graphs. 
This is then a contradiction to Hypothesis~\ref{ass:classification}.

From the geometric description, it is clear that both subconstituents of~$\hc$ are connected. 
We have \[
v = \frac{(q^n-1)(q^{n-1}-1)}{(q^2-1)(q-1)},\, k = (q+1)\left(\frac{q^{n-1}-1}{q-1}-1\right), \, \lambda = \frac{q^{n-1}-1}{q-1} + q^2 - 2.\] 
Note that $\Aut(\hc) \cong \PGammaL_n(q)$, so we have
\begin{equation}\label{eq:autgrass}
|\Aut(\hc)_{\vc}| = \frac{|\PGammaL_n(q)|}{|\hc|} = \frac{r q^{n(n-1)/2} \prod_{i=2}^n (q^i-1)}{\frac{(q^n-1)(q^{n-1}-1)}{(q^2-1)(q-1)}} \leq \frac{q^{n^2}}{q^{2n-4}} = q^{n^2-2n+4}.
\end{equation}

Fixing two vertices $u_1, u_2$ of $\gc$ (i.e., projective lines) fixes the point $p_0$ that they intersect in. 
Whenever we fix some vertices of a clique, the others must be independently permutable. 
In particular, the intersection of the subspaces corresponding to the other vertices with $u_1$ and $u_2$ must be linearly independent of $p_0$. 
Inductively, it follows that any clique in~$\gc$ has size at most $2n$.
Assume that for some $i \in \{1,2\}$, the subconstituent $\hc_i$ is a generalised clique cover of $s K_t$. 
By the induction hypothesis, we then have $\gc_i \cong s K_t$ or $\gc_i \cong K_{l_1} \dcup K_{l_2}$ with $l_1 + l_2 = st$. In the first case, we obtain $t \leq 2n$.
In the second, we have $l_1, l_2 \leq 2n$ and hence $st \leq 4n$, so $t \leq 2n$ since both subconstituents are connected.
If $\hc_i$ is the complement of a generalised clique cover of $sK_t$ or the complement of $sK_t$, we argue analogously to obtain $s \leq 2n$ (note that $\overline{sK_t}$ contains cliques of size~$s$). 
Thus $\max\{s,t\} \geq \min\{k,v-k-1\}/4n$ and hence $\Aut(\hc)_{\vc}$ contains a section isomorphic to $S_{\lfloor \min\{k,v-k-1\}/4n \rfloor}$. 
Inserting the parameters, we find $\lfloor \min\{k,v-k-1\}/4n \rfloor ! > |\Aut(\hc)_{\vc}|$ by \eqref{eq:autgrass} if $(n,q) \notin \{(5,2),(6,2),(5,3)\}$, which is a contradiction.
For $n = 5$ and $q = 2$, we have $|\hc| = 155$, $|\hc_1| = 42$, and $|\hc_2| = 112$. 
Moreover, $|\Aut(\hc)_{\vc}| = 64512$, so $\Aut(\hc)_{\vc}$ does not contain a section isomorphic to $S_5$. 
Hence the largest clique and the largest independent set in $\gc_i$ have size at most 4, so $s,t \leq 4$. 
For $n = 5$ and $q = 3$, we have $|\hc_1| = 156$ and $|\hc_2| = 1053$. 
If $\hc_1$ is a generalised clique cover, then since $|\hc_1|$ is divisible by $13$, the above argument yields that $\Aut(\hc)_{\vc}$ contains a section isomorphic to $S_{13}$, but $|\Aut(\hc)_{\vc}| \leq 3^{7} < |S_{13}|$ by~\eqref{eq:autgrass}, which is a contradiction.
The second subconstituent can be treated analogously.
For $n = 6$ and $q = 2$, we have $|\hc_1| = 90$ and $|\hc_2| = 560$. 
To exclude that $\hc_1$ is a generalised clique cover, we check that for all $s,t \in \N$ with $st = 45$, we have $|S_s \wr S_t| > 2^{28} \geq |\Aut(\hc)_{\vc}|$ (see~\eqref{eq:autgrass}). 
The second subconstituent can be treated similarly. 

It follows that neither $\hc_1$ nor $\hc_2$ is a generalised clique cover or the complement thereof.
This is a contradiction to Hypothesis~\ref{ass:classification}.
\end{proof}

\subsubsection{Bilinear forms graphs} Let $m \geq 2$ and $q$ be a prime power. 
Write $q = p^r$ for a prime $p$ and $r \in \N$.
The vertices of the \emph{bilinear forms graph} $H_q(2,m)$ are the 2-dimensional subspaces of $\F_q^{m+2}$ that are disjoint from a fixed subspace of dimension~$m$. Two spaces are adjacent if they intersect in a line. 
See~\cite[Section~3.4.1]{BRO22} for more details.
We have $H_q(2,2) \cong \VO_4^+(q)$. These graphs will be treated below in Lemma~\ref{lemma:vo}.

\begin{lemma}\label{lemma:bilinearforms}
The minimal counterexample $\hc$ is not $H_q(2,m)$ for any $m \geq 3$ and any prime power $q$.
\end{lemma}
\leaninterfaceat{EPPAIII/Primitive/BilinearExclusion.lean}{68}%

\begin{proof}
Assume $\hc = H_q(2,m)$. 
We have $v =  q^{2m}$, $k = (q+1)(q^m-1)$, and $\lambda = q^m + (q-2)(q+1)$. 
Moreover, 
\begin{equation*}
\Aut(\hc) = \F_q^{2m} \rtimes (\GL_m(q) \circ \GL_2(q)) \rtimes C_r,
 \end{equation*}
where $\circ$ denotes the central product (see~\cite[Theorem~1]{skresanov2021}).
In particular, we have 
\begin{equation}\label{eq:autbilinear}
|\Aut(\hc)_{\vc}| = \frac{1}{q-1} q^{\frac{m(m-1)}{2}} \prod_{i = 1}^m (q^i-1) \cdot q (q-1) (q^2-1) r \leq q^{m^2 + 4}.
\end{equation}
From the geometric description, it follows that~$\hc_1$ is connected, and since $\hc_1$ has more non-edges than edges, it is not the complement of a disjoint union of cliques. 
If $\hc_1$ is a generalised clique cover (or the complement), then $k$ must be even. 
But then $q$ is odd and so $|\hc_2|$ is even. 
By Hypothesis~\ref{ass:classification}, then also $\hc_2$ is a generalised clique cover (or the complement). 

Thus it remains to consider the case that $\hc_2$ is a disjoint union of cliques, a generalised clique cover, or the complement of one of these graphs. 
If $(m,q) \neq (3,2)$, we have $\lfloor\sqrt{|\hc_2|/2}\rfloor! > q^{m^2 + 4} \geq |\Aut(\hc)_{\vc}|$ by~\eqref{eq:autbilinear}, which is a contradiction to Remark~\ref{rem:factorialboundstabilizer}.
For $(m,q) = (3,2)$, the subconstituent~$\hc_2$ has order~$42$. 
The argument of Remark~\ref{rem:factorialboundstabilizer} then shows that $\Aut(\hc)_{\vc}$ contains a section isomorphic to $S_7$, but $|\Aut(\hc)_{\vc}| = 2016< |S_7|$, which is impossible.
Thus~$\hc$ does not satisfy Hypothesis~\ref{ass:classification}, which is a contradiction.
\end{proof}

\subsubsection{Alternating forms graphs}
Let $q$ be a prime power. 
The \emph{alternating forms graph} $A(n,q)$ has as vertex set the $n \times n$ skew-symmetric matrices with zero diagonal over~$\F_q$, adjacent if the difference has rank 2. 
It is strongly regular for $n \in \{4,5\}$ (see~\cite[Section~3.4.2]{BRO22}).
For $n = 4$, it is the graph $\VO_6^+(q)$ that will be treated in Lemmas~\ref{lemma:vo} and~\ref{lem:o2}, so assume $n=5$. 

\begin{lemma}\label{lemma:alternatingforms}
The minimal counterexample~$\hc$ is not $A(5,q)$ for any prime power $q$.
\end{lemma}
\leaninterfaceat{EPPAIII/Primitive/AlternatingFiveExclusion.lean}{119}%

\begin{proof}
Assume $\hc = A(5,q)$ for some prime power $q$. 
Write $q = p^r$ for a prime number $p$. 
We have $v = q^{10}$, $k = (q^2+1)(q^5-1)$, $\lambda = q^5 + q^4 - q^2- 2$, and $\mu = q^2(q^2+1)$.
It is easy to see that both subconstituents of $\hc$ are connected.
They also have more non-edges than edges, and are thus not complements of disjoint unions of cliques.

If $q$ is odd, then both $\hc_1$ and $\hc_2$ have even order. 
If $\hc_1$ is a generalised clique cover or the complement, then by Hypothesis~\ref{ass:classification}, also $\hc_2$ is. 
If $q$ is even, then $\hc_1$ has odd order. 

In both cases, it thus suffices to consider the case that $\hc_2$ is a generalised clique cover or the complement. 
By~\cite[Theorem~1]{skresanov2021}, we have $\Aut(\hc)_{\vc} \leq \GammaL_5(q) / \{\pm 1\} \times (\F_q^\times / (\F_q^\times)^2)$, so $|\Aut(\hc)_{\vc}| \leq r q^{\binom{5}{2}} \prod_{i=1}^5 (q^i-1) \leq q^{26}$.
Note that \[
\sqrt{|\hc_2|/2} = \sqrt{(q^{10} - (q^2 + 1)(q^5-1) - 1)/2} \geq q^4.\]
By Remark~\ref{rem:factorialboundstabilizer} and Stirling's formula, $\Aut(\hc)_{\vc}$ thus contains a section of size at least 
\[
|S_{q^4}| \geq \left(\frac{q^4}{e}\right)^{q^4} \geq (q^2)^{q^4} \geq q^{32},
\]
using $q \geq 2$. 
This is a contradiction.
\end{proof}

\subsubsection{Affine polar graphs and related graphs}

Recall that for a prime power $q$, the vertex set of $\VO^\varepsilon_{2m}(q)$ are the points of $\F_q^{2m}$, and two vertices are adjacent if their difference lies on a quadric (see Section~\ref{sec:geometries}).
The graphs $\VD_{5,5}(q)$ and $\VSz(q)$ are defined in a similar way over $\F_q^{16}$ and $\F_q^4$, respectively (where in the latter case, we require $q = 2^{2e-1}$ for some $e \geq 2$). See~\cite[Section~3.3]{BRO22} for detailed descriptions of these graphs.
    
The graphs $\VO^\varepsilon_{2m}(2)$ are excluded in the next lemma, as they will be treated separately in Lemma~\ref{lem:o2} below.

\begin{lemma}\label{lemma:vo}
The minimal counterexample $\hc$ is not $\VO^\varepsilon_{2m}(q)$ for any $\varepsilon \in \{\pm 1\}$, $m \geq 1$ and any prime power $q \geq 3$, nor $\VD_{5,5}(q)$ for $q \geq 2$, nor $\VSz(q)$ if $q = 2^{2e-1}$ for $e \geq 2$.
\end{lemma}
\leanpartialat{EPPAIII/Primitive/AffineSemilinearExclusion.lean}{77}%

\begin{proof}
Assume the contrary and write $|\hc| = q^{t}$ with $t \in \{2m,16,4\}$, depending on the structure of~$\hc$. 
Write $q = p^r$ for a prime~$p$.
The graph $\VO_2^+(q) \cong R_q$ was considered in Section~\ref{sec:wreathproduct}, the graph $\VO^-_2(q)$ is edgeless. 
Thus we may assume $m \geq 2$ if $\hc = \VO_{2m}^\varepsilon(q)$. 
In all three cases, we have $\Aut(\hc)_{\vc} \leq \GammaL_{t}(q)$ by \cite[Theorem~1]{skresanov2021}.
First assume that there exist $u_1, \dots, u_{s} \in V(\gc)$ such that $\langle V(\gc) \rangle_{\F_q} = \langle \vc, u_1, \dots, u_s\rangle_{\F_q}$ and $V(\gc) \subseteq \langle \vc, u_1, \dots, u_{s}\rangle_{F'}$ for some proper subfield~$F'$ of $\F_q$. 
But then $|\gc| \leq \sqrt{q}^{t} < q^{t}/2$ (see Lemma~\ref{lemma:subsetspv}), which is a contradiction. 

First assume $\hc = \VO^\varepsilon_{2m}(q)$.
By Lemma~\ref{lemma:subsetspv}, we find $u_1, \dots, u_s \in V(\gc)$ with $s \leq 2m + \log_2(r) $ such that $\Aut(\hc)_{(\vc, u_1, \dots, u_s)} = 1$. 
Since $q \geq 3$, we have, using Lemma~\ref{lemma:boundneighboringset},
\[
|\gc| \leq (1+2m + \log_2(r)) + 2^{1+2m+\log_2(r)} < \frac{p^{2mr}}{2} = \frac{|\hc|}{2}, 
\]
which is a contradiction. 

Now assume $\hc = \VD_{5,5}(q)$. 
By~\cite[Theorem~1]{skresanov2021}, we have $\Aut(\hc)_{\vc} \leq \GammaL_{16}(q)$. 
As in the previous case, we find $u_1, \dots, u_s \in V(\gc)$ with $s \leq 16 + \log_2(r)$ such that $\Aut(\hc)_{(\vc,u_1, \dots, u_s)} = 1$, and thus obtain
\[
|\gc| \leq (1+16 + \log_2(r)) + 2^{1+16+\log_2(r)} < \frac{p^{16r}}{2} = \frac{|\hc|}{2}, 
\]
unless $r = 1$ and $ p = 2$. 
Thus now we consider $\hc = \VD_{5,5}(2)$. 
By~\cite[Section~3.3.3]{BRO22}, we have $\hc_1 =\Delta_{1/2}(O_{10}^+(2))$ (see Section~\ref{sec:halvedgraphs} for a description). 
In particular, $\hc_1$ is a rank~3 graph.
By Hypothesis~\ref{ass:classification}, $\hc_2$ is homogeneous, or a generalised clique cover or the complement. 
We have $\Aut(\hc)_{\vc} \leq \GL_{16}(2)$. 
Since $|\Aut(\hc)_{\vc}| < 177! = \lfloor \sqrt{|\hc_2|/2}\rfloor!$, we obtain a contradiction by Remark~\ref{rem:factorialboundstabilizer}.

Finally assume $\hc = \VSz(q)$ with $q = 2^{2e-1}$ for some $e \geq 2$.
Again,~\cite[Theorem 1]{skresanov2021} yields $\Aut(\hc)_{\vc} \leq \GammaL_4(q)$.
We thus obtain 
\[
|\gc| \leq (1+4 + 2e-1) + 2^{1+4 + 2e -1} < 2^{8e-5} = \frac{|\hc|}{2}.
\]
This contradiction concludes the proof.
\end{proof}

\subsubsection{Polar graphs and related graphs}\label{sec:polargraphs}
In this section, we consider polar graphs, that is, symplectic, orthogonal, and unitary graphs. 
They were defined in Section~\ref{sec:geometries}.
We first consider the case $q > 2$.

\begin{lemma}\label{lemma:polarspaces}
Let $q = p^f >2$ be a prime power.
The minimal counterexample $\hc$ is none of $\Sp_{2m}(q)$,
$O_{2m}^+(q)$, $O_{2m+1}(q)$, or $O_{2m+2}^-(q)$ for $m\geq1$, nor
$U_m(q)$ for $m\geq4$.
\end{lemma}
\leaninterfaceat{EPPAIII/Primitive/RankTwoPolarFamilyRecognition.lean}{62}%

\begin{proof}
Assume the contrary.
In the following, we distinguish the polar graphs in question according to their \emph{rank} $r$: 
the graphs $\Sp_{2m}(q)$, $O_{2m}^+(q)$, $O_{2m+1}(q)$, $O_{2m+2}^-(q)$, $U_{2m}(q)$, and $U_{2m+1}(q)$ have rank~$m$.
If $r = 1$, the corresponding graphs are edgeless and hence homogeneous, so assume $r\ge2$.
By~\cite[Sections~2.2 and~3.6]{BRO22}, a polar graph of rank $r$ and order
$(Q,t)$ has parameters
\[
 v=[r]_Q(tQ^{r-1}+1),\qquad
 k=Q[r-1]_Q(tQ^{r-2}+1),\qquad \mu=k/Q,
\]
where $[a]_Q=(Q^a-1)/(Q-1)$.  
For $\Sp_{2m}(q),O_{2m+1}(q),O^+_{2m}(q),O^-_{2m+2}(q),U_{2m}(q),U_{2m+1}(q)$, 
the value of $(Q,t)$ is $(q,q),(q,q),(q,1),(q,q^2),(q^2,q),(q^2,q^3)$, respectively.
The first subconstituent of $\hc$ is the $Q$-clique extension of the rank-$(r-1)$ polar graph with the same value of $(Q,t)$.

We distinguish the cases $r = 2$ and $r > 2$. 

\begin{claim}
The graph $\hc$ cannot have rank $2$. 
\end{claim}
\leaninterfaceat{EPPAIII/Primitive/PolarRankTwoExclusion.lean}{42}%

\begin{proof}
For a contradiction, assume $r = 2$.
The graph $O_4^+(q)=R_{q+1}$ was dealt with in
Section~\ref{sec:wreathproduct}. 
For $q>2$ only $O_4^+(3)=R_4$ lies in $\ep$.  
In every other rank-$2$ case, we have 
 $\hc_1=(t+1)K_Q$, $|\hc_2|=Q^2t$ and every vertex of $\hc_2$ has degree $(Q-1)(t+1)$ in $\hc_2$.

First assume $\hc_2\in\ep$, so $\hc_2$ is one of the graphs listed in Theorem~\ref{thmintro:classification}.
Substitution of the above orders and degrees in the triangular identity $8N=(d+4)(d+2)$ rules out the triangular cases, also after complementation.
If $\hc_2$ is a generalised clique cover, then~$q$ must be even.  
In this case, writing the clique-cover parameters as $(s,b)$ and substituting the eight
possible degrees from Definition~\ref{def:generalizedcover} leaves only
$\Sp_4(q)$ (equivalently $O_5(q)$), with $(s,b)=(q/2,q^2)$ or
$(q,q^2/2)$. 
These degree cases are $2sK_b$ and $sK_{2b}$, while the geometric second subconstituent is connected.
The homogeneous and sporadic cases can be excluded analogously. 
The only sporadic case that cannot directly be excluded by looking at the order is $|\hc_2|=27$ for $q=3$. 
In this case, $\hc_2$ is $8$-regular.
This is a contradiction, so $\hc_2 \notin \ep$.

Since $\hc_2\notin\ep$, we have
\begin{equation}\label{eq:polar-g1}
 |\gc_1|\ge Q(t+1)/2,
 \quad\text{and }|\gc_1|\ge Q(t+1)/2+1\text{ if }q\text{ is even}.
\end{equation}
Recall that $\gc_1$ is an induced subgraph of $\hc_1 = (t+1) K_Q$. 
Let $a_1, \dots, a_{t+1}$ denote the numbers of vertices of $\gc_1$ in the $(t+1)$ cliques of $\hc_1$, and let $m_j = |\{i \in \{1,\dots,t+1\} \colon a_i=j\}|$ be the number of components of order $j$ in $\gc_1$, for $1\leq j\leq Q$.
By Corollary~\ref{cor:local-section},
\begin{equation}\label{eq:polar-profile}
       |\Aut(\gc_1)|=\prod_{j=1}^{Q}(j!)^{m_j}m_j!
\end{equation}
divides 
\[
|\Aut(\hc)_{\vc}| = \begin{cases}
f q^4(q-1)(q^2-1) &\hc \in \{\Sp_4(q), O_5(q)\}\\
2f q^6(q-1)(q^4-1) & \hc = O^-_6(q) \\
2f q^6(q^2-1)^2 & \hc = U_4(q) \\
2f q^{10}(q^2-1)^2(q^3+1) & \hc = U_5(q). \\
\end{cases}
\]
(see~\cite[Sections~2.5--2.7]{BRO22}). 
The analogous divisibility condition holds after fixing selected vertices of~$\gc_1$.
Equations \eqref{eq:polar-g1} and~\eqref{eq:polar-profile} yield $|\Aut(\gc_1)|\ge(\lfloor Q/2\rfloor!)^{t+1}$, which already exceeds the order of $\Aut(\hc)_{\vc}$ for $\hc \in \{U_4(q),U_5(q)\}$ for every $q>2$, and for
$\hc \in \{O^-_6(q),\Sp_4(q),O_5(q)\}$ if $q\ge7$.  

Now assume $\hc = O^-_6(q)$ with $q \in \{3,4,5\}$.
The maximal power of $2$ dividing $|\Aut(\gc_1)|$ is at least $2^8$, $2^{20}$, or $2^{28}$ if $q = 3,4,5$, respectively, 
whereas the maximal power of $2$ dividing $|\Aut(\hc)_{\vc}|$ is 
$2^6$, $2^{14}$, and $2^7$, respectively.
This is a contradiction.
Now assume $\hc \in \{\Sp_4(5),O_5(5)\}$. 
If $\gc_1$ has two connected components of order at least $3$, then $|\Aut(\gc_1)|$ is divisible by $9$. 
Otherwise, \eqref{eq:polar-g1} forces $(a_1, \dots, a_6 ) = (5,2,2,2,2,2)$. 
Then again $|\Aut(\gc_1)|$ is divisible by $9$.
Since $|\Aut(\hc)_{\vc}| = 60000$, this is a contradiction.
Now assume $\hc \in \{\Sp_4(4), O_5(4)\}$. 
Then we have $|\Aut(\hc)_{\vc}| = 23040$ and $|\Aut(\hc)_{(\vc,w)}| = 1152$ for $w \in V(\hc)$ adjacent to $\vc$. 
Up to reordering the cliques, \eqref{eq:polar-profile} leaves the possibilities
\[(a_1, \dots, a_5) \in \{
 (4,3,2,2,0),\ (4,3,2,1,1),\ (4,2,2,2,1),\
 (3,3,2,2,1),\ (4,3,2,2,1)\}.
\]
In cases 1, 2, 4 and 5, choose the two vertices of a selected $K_2$; in case 3, choose one vertex of the selected $K_4$ and the singleton.
The pointwise
stabiliser of $\vc$ and this pair has order $384$ if the pair lies in one local
$K_4$, and $72$ otherwise. 
The corresponding stabiliser in $\Aut(\gc_1)$
has order $288$, $288$, $288$, $144$, $288$, respectively.  
None of these divides the required ambient stabiliser order.
Finally assume $\hc \in \{\Sp_4(3), O_5(3)\}$. 
Arguing analogously to the above, $\gc_1$ must be of the form
$2K_3$, $K_3\dcup K_2\dcup K_1$, or $K_3\dcup3K_1$.
In the second case, $\gc_1$ contains $2K_2$, but $\Aut(2K_2) = S_2 \wr S_2$ cannot be a section of the adjacent-pair
stabiliser, which has order $108$.  
The local actions in \cite[Section~10.16]{BRO22} exclude $K_3\dcup3K_1$ both if $\hc = \Sp_4(3)$ and $\hc = O_5(3)$, and also
$2K_3$ if $\hc = O_5(3)$.  
Hence only $\hc=\Sp_4(3)$ and $\gc_1 = 2K_3$ remains.
Counting vertex--line incidences, there are $n/2$ full lines of the generalised quadrangle
$GQ(3,3)$ inside~$\gc$, where $n=|\gc|$.  Every outside point meets each such
line once and every neighbour in $\gc$ is counted twice, so it has $n/4$
neighbours in $\gc$.  
Counting crossing edges in the $12$-regular graph gives
$6n=(40-n)n/4$, hence $n=16<20$, a contradiction.
\end{proof}

\begin{claim}
The graph $\hc$ cannot have rank $r \geq 3$.
\end{claim}
\leaninterfaceat{EPPAIII/Primitive/RankThreeFamilyReductions.lean}{150}%

\begin{proof}
Assume the contrary.
Neither subconstituent of $\hc$ is homogeneous.  
If $Q$ is even, both subconstituents have even order and are thus contained in $\ep$ by Hypothesis~\ref{ass:classification}.
If $Q$ is odd, the first subconstituent has even, the second odd order, which forces $\hc_1 \in \ep$. 
If $K$ is the rank-$(r-1)$ polar graph with the same $(Q,t)$, then $\hc_1$ is its $Q$-clique extension and Corollary~\ref{cor:kappacliqueextension} gives
\[
       |\hc_1|/2\le\kappa(\hc_1)\le Q\kappa(K),
\]
so $K\in\ep$.  
If $r-1\ge3$, minimality and Theorem~\ref{thmintro:classification} give a contradiction: the
parameters exclude the homogeneous and (complement-)triangular cases,
Lemma~\ref{lem:srg-generalised-cover-homogeneous} excludes a generalised
clique cover, and by using the order, $K$ can also not be one of the sporadic graphs listed in Theorem~\ref{thmintro:classification}.  
Hence $r=3$, and the rank-$2$ case forces $K=R_4$ and $Q=3$.

Finally the $3$-clique extension $\widehat{\gridf}$ is not in $\ep$.
Corollary~\ref{cor:kappacliqueextension} shows that a fibre containing more
than one selected vertex projects to an isolated vertex.  The projected graph
has at most $10$ vertices by~\cite[Theorem~2]{Eurocomb}, while the largest independent set in $\gridf$ has size $4$. 
Hence every induced subgraph $S$ for which $\widehat{\gridf}$ is an EPPA witness satisfies
$|S|\le10+2 \cdot 4 =18<24=|\widehat{R_4}|/2$, contradicting
$\hc_1\in\ep$.
\end{proof}
This completes the proof.
\end{proof}

Now we consider the case $q = 2$.
Note that $\Sp_{2m}(2) \cong O_{2m+1}(2)$ (see~\cite[Section~2.6.4]{BRO22}).
In this case, we have precise information about the subconstituents:
by \cite[Proposition~3.6.1]{BRO22}, we have 
\begin{alignat}{1}
	O^\varepsilon_m(2) &= 1 + O^\varepsilon_{m-2}(2)[K_2] + \VO^\varepsilon_{m-2}(2), \label{eq:o2}\\
	\VO_{2m}^\varepsilon(2) &= 1 + O^\varepsilon_{2m}(2) + \NO^\varepsilon_{2m}(2),\label{eq:vo2}\\
    \VO_{2m+1}(2) &= TO_{2m+1}(2)\label{eq:vo2odd}\\
	\NO^\varepsilon_{2m}(2) &= 1 + O_{2m-1}(2) + TO^{-\varepsilon}_{2m-2}(2).
    \label{eq:no2}
\end{alignat}

Here, the notation $1+A+B$ means that the first subconstituent is isomorphic to $A$ and the second to $B$, $TO_{2m-2}^{-\varepsilon}(2)$ denotes the Taylor extension of $O_{2m-2}^{-\varepsilon}(2)$ (see Definition~\ref{def:doubles}), and $O^\varepsilon_{m-2}(2)[K_2]$ is the 2-clique extension of $O^\varepsilon_{m-2}(2)$. 
Using these decompositions, we prove:

\begin{lemma}\label{lem:o2}
The minimal counterexample $\hc$ is not $O^\varepsilon_{m}(2)$, $\VO_{2m}^\varepsilon(2)$, or $\NO_{2m}^\varepsilon(2)$ for any $m \geq 1$ and $\varepsilon \in \{\pm 1\}$.
\end{lemma}
\leaninterfaceat{EPPAIII/Primitive/BinaryPolarExclusions.lean}{77}%

\begin{proof}
Some data for small parameters is listed in Tables~\ref{tab:smallcasesorthogonal} and~\ref{tab:smallcasesorthogonal2}. 
\begin{table}
\caption{Small cases for $O_{2m}^+(2)$, $\VO_{2m}^+(2)$ and $\NO^+_{2m}(2)$.}
\begin{tabular}{c|ccc}
   $m$  & $O^+_{2m}(2)$ & $\VO^+_{2m}(2)$ & $\NO^+_{2m}(2)$ \\
   \hline
1   & $2K_1$ &$C_4$&$ K_1$\\
  2   & $\gridth$&$\overline{\gridf}$&$K_{3,3}$\\
  3   & $\operatorname{SRG}(35,18,9,9)$ & $\operatorname{SRG}(64,35,18,20)$ & $\overline{T(8)}$\\
\end{tabular}
\label{tab:smallcasesorthogonal}
\end{table}
\begin{table}
\caption{Small cases for $O_{2m}^-(2)$, $\VO_{2m}^-(2)$ and $\NO^-_{2m}(2)$.}
\begin{tabular}{c|ccc}
   $m$  &  $O^-_{2m}(2)$ & $\VO^-_{2m}(2)$ & $\NO^-_{2m}(2)$\\
   \hline
1   & $\emptyset$ ($0$ vertices) &$4K_1$&$3K_1$\\
  2   &$5 K_1$&$\overline{\text{Clebsch}}$& Petersen\\
  3   &$\overline{\text{Schläfli}}$& $\operatorname{SRG}(64,27,10,12)$ & $\operatorname{SRG}(36,15,6,6)$\\
\end{tabular}
\label{tab:smallcasesorthogonal2}
\end{table}
The graphs $\NO_6^-(2)$, $O_6^+(2)$, and $\VO_6^{-}(2)$ were already computationally excluded in Lemma~\ref{lemma:smallconstituents}. 
The graph $\VO_6^+(2)$ is similarly excluded with the computational methods described in Section~\ref{sec:computer}.

First assume $\hc = O_m(2)$, where $m$ is odd. 
For $m \leq 3$, the graphs $O_m(2)$ are listed in Theorem~\ref{thmintro:classification} (see Table~\ref{tab:smallcasesorthogonal}); $O_5(2)\cong\overline{T(6)}$ is also covered, so $m \geq 7$. 
By~\eqref{eq:o2}, neither subconstituent of $\hc$ is homogeneous or a generalised clique cover (note that $\VO_{m-2}(2) = TO_{m-2}(2)$ has diameter~$3$).
This is a contradiction to Hypothesis~\ref{ass:classification}.

Similarly, we argue if $\hc = \NO_{2m}^\varepsilon(2)$ or $\hc = \VO_{2m}^\varepsilon(2)$ if $m \geq 4$, and $\hc = O_{m}(2)$ if $m \geq 4$ is even. 
The graphs $O_2^+(2)$, $O_4^{\pm}(2)$, $\VO_2^{\pm}(2)$, $\VO_4^{\pm}(2)$, $\NO_2^{\pm}(2)$, $\NO_4^{\pm}(2)$, $O_6^-(2)$, and $\NO_6^+(2)$ are covered by Theorem~\ref{thmintro:classification} (see Tables~\ref{tab:smallcasesorthogonal} and~\ref{tab:smallcasesorthogonal2}).
The graphs $O_6^+(2)$, $\NO_6^-(2)$ and $\VO_6^\varepsilon(2)$ are not in $\ep$ by the above.
This is a contradiction.
\end{proof}

\subsubsection{The graphs $\Delta(X,\Omega)$}
For an embedded polar space of rank~$2$, the graph $\Delta(X,\Omega)$
is the collinearity graph of the dual generalised quadrangle.  In
particular (see~\cite[Sections~2.6--2.7 and~3.2]{BRO22}), we have
\[
 \Delta(\Sp_4(q))\cong O_5(q),\qquad
 \Delta(O_5(q))\cong\Sp_4(q),\qquad
 \Delta(U_4(q))\cong O_6^-(q),\qquad
 \Delta(O_6^-(q))\cong U_4(q).
\]
Thus the strongly regular graphs of this type have already been covered
by Lemmas~\ref{lemma:polarspaces} and~\ref{lem:o2}.  

\subsubsection{Halved graphs}\label{sec:halvedgraphs}
For a bipartite graph $B$ with parts $V_1$ and $V_2$, the \emph{halved graph} $B_{1/2}$ is the graph with vertex set $V_1$, and two vertices being adjacent if they have distance~2 in~$B$.
We consider the halved graphs of $\Delta(O_8^+(q))$ and $\Delta(O_{10}^+(q))$ defined in the previous section.
Both are strongly regular. 
However, $\Delta_{1/2}(O_8^+(q))$ is isomorphic to~$O_8^+(q)$ (see~\cite[Proposition~3.2.3]{BRO22}), which was considered in Lemmas~\ref{lemma:polarspaces} and~\ref{lem:o2}. 

\begin{lemma}\label{lemma:halvedgraphs}
The minimal counterexample $\hc$ is not $\Delta_{1/2}(O_{10}^+(q))$ for any prime power $q$.
\end{lemma}
\leaninterfaceat{EPPAIII/Primitive/HalfSpinExclusion.lean}{36}%

\begin{proof}
Assume $\hc = \Delta_{1/2}(O_{10}^+(q))$ for a prime power $q$.
The parameters of $\hc$ are $v = (q^4+1)(q^3+1)(q^2+1)(q+1)$, $k = q(q^2+1)(q^5-1)/(q-1)$ and $\lambda = q-1 + q^2(q+1)(q^2+q+1)$.
By~\cite[Theorem~3.2.8]{BRO22}, $\Aut(\hc)$ is a subgroup of $\PGammaO_{10}^+(q)$. 
Inserting the parameters and using that 
\[
|\PGammaO_{10}^+(q)| = 2r q^{20} (q^5-1) \prod_{i = 1}^4 (q^{2i}-1) < q^{47}
\]
(see~\cite[Section~2.3]{BRO22}),
we obtain $|\Aut(\hc)_{\vc}| < \lfloor \sqrt{\min\{k,v-k-1\}/2}\rfloor !$ for $q \geq 3$, which is a contradiction to Remark~\ref{rem:factorialboundstabilizer}.

Now assume $q = 2$. 
In this case, we observe that $31$ divides both $|\hc_1| = 310$ and $|\hc_2| = 1984$. 
With this, the argument from Remark~\ref{rem:factorialboundstabilizer} yields that $\Aut(\hc)$ has a section isomorphic to $S_{31}$, but $|\Aut(\hc)| \leq |\PGammaO^+_{10}(2)| \leq 5 \cdot 10^{13} < 31!$. 
This is a contradiction.
\end{proof}

\subsubsection{\texorpdfstring{The graphs $\NO_m(q)$}{The graphs NO_m(q)}}
For $m \geq 1$ and $q \in \{3,4,8\}$, we now consider the additional rank~3 graphs arising from orthogonal polar spaces. 
See Section~\ref{sec:geometries} for the corresponding definitions.

\begin{lemma}\label{lemma:no2m+1}
The minimal counterexample $\hc$ is not $\NO_{2m+1}^\varepsilon(q)$ for $q \in \{3,4,8\}$ and $m \geq 1$.
\end{lemma}
\leaninterfaceat{EPPAIII/Primitive/RankThreeFamilyReductions.lean}{309}%

\begin{proof}
Assume $\hc = \overline{\NO_{2m+1}^\varepsilon(q)}$ with $q \in \{3,4,8\}$ and $m \geq 1$. 
We have $v = \frac{1}{2} q^m (q^m + \varepsilon)$, $k = \frac{1}{2} (q-2)q^{m-1}(q^m- \varepsilon)$ and $\lambda = \frac{1}{2} (q-2)^2 q^{2m-2} - \frac{1}{2} \varepsilon(3q-8)q^{m-1}$. 

We first consider some special cases for small $m$. 
Both $\overline{\NO_3^+(3)}  = 3 K_2$ and $\overline{\NO_3^-(3)} = K_3$ are homogeneous. 
The graphs $\overline{\NO_5^+(3)} = U_4(2)$ and $\overline{\NO_5^-(3)} \cong \NO_6^-(2)$ were considered in Lemma~\ref{lemma:polarspaces} and Lemma~\ref{lem:o2}, respectively.
For $q = 4$, we have $\overline{\NO_3^+(4)} \cong \overline{T(5)}$ and $\overline{\NO_3^-(4)} \cong K_6$, which are both contained in the statement of Theorem~\ref{thmintro:classification}.
The graph $\overline{\NO_5^+(4)}$ has $136$ vertices and degree $60$, so only the first subconstituent could be a generalised clique cover or its complement. 
However, for all $s,t \in \N$ with $st = 30$, we have $|S_s \wr S_t| > |\Aut(\overline{\NO_5^+(4)})|$.
Similarly, we argue for $\overline{\NO_5^-(4)}$: there, the first subconstituent has $68$, the second $51$ vertices, and assuming that the first is a clique cover leads to a contradiction.
For $q = 8$ and $m = 1$, the graph $\overline{\NO_3^+(8)}$ has parameters $(36, 21, 10, 15)$ and is dealt with computationally, the graph $\overline{\NO_3^-(8)}$ is complete. 

Now we move to the general case. 
First let $m \geq 4$, or $m = 3$ and $\varepsilon = 1$, or $m = 2$ and $q = 8$.
By~\cite[Proposition~2.7]{skresanov2021}, $\Aut(\hc)$ is a subgroup of the normaliser of $O_{2m+1}(q)$ in $\Sym(\F_q^{2m+1})$, which is $\PGammaO_{2m+1}(q)$. 
We have 
\[|\Aut(\hc)_{\vc}| \leq \frac{|\PGammaO_{2m+1}(q)|}{|\hc|} = \frac{r q^{m^2} \prod_{i = 1}^m (q^{2i}-1) }{\frac{1}{2}q^m (q^m + \varepsilon)} \leq \frac{q^{2m^2+m+1}}{\frac{1}{2} q^m (q^m + \varepsilon)} = \frac{2 q^{2m^2 +1}}{q^m + \varepsilon}.\]
Both $k$ and $v-k-1$ are at least $q^{2m-2}$. 
For $m \geq 5$ as well as $(m,q) \in \{(4,4),(4,8),(3,8)\}$ we thus have $\lfloor \sqrt{\min\{k,v-k-1\}/2} \rfloor! \geq |\PGammaO_{2m+1}(q)|$, which is a contradiction to Remark~\ref{rem:factorialboundstabilizer}.
The same follows for $m \in \{3,4\}$ as well as $m = 2$ and $q  = 8$ by using the exact values for~$k$ and $v-k-1$ (and that $k$ or $v-k-1$ is even if $\hc_1$ or $\hc_2$ is a generalised clique cover, respectively).

Now let $q \in \{4,8\}$, $m = 3$, and $\varepsilon = -1$. 
Then $\Aut(\hc) \leq \PGammaSp_6(q)$ by~\cite[Theorem~2]{WAN25}.
We have $|\PGammaSp_6(q)| = r q^9 \prod_{i = 1}^3 (q^{2i}-1) \leq q^{22}$ (where $q = 2^r$). 
With this, we obtain a contradiction as in the previous paragraph.
The only remaining case is $q = m = 3$ and $\varepsilon = -1$, so $\hc = \overline{\NO_7^-(3)}$. 
This graph is described in~\cite[Section~10.66]{BRO22}.
The first subconstituent is the rank~3 graph $\NO_6^-(3)$. 
It is neither homogeneous nor (the complement of) a generalised clique cover (see Lemma~\ref{lem:srg-generalised-cover-homogeneous}). 
The second subconstituent has 224 vertices and is not homogeneous. 
Thus Hypothesis~\ref{ass:classification} is not satisfied (if $\hc_2$ is a generalised clique cover, also $\hc_1$ needs to be one), which is a contradiction.
\end{proof}

\begin{lemma}\label{lemma:no2m3}
The minimal counterexample $\hc$ is not $\NO^\varepsilon_{2m}(3)$ for $m \geq 1$. 
\end{lemma}
\leaninterfaceat{EPPAIII/Primitive/NonsingularTernaryExclusion.lean}{20}%

\begin{proof}
Assume $\hc = \NO_{2m}^\varepsilon(3)$ for some $m \geq 1$.
The graphs $\NO^+_2(3) = K_1$, $\NO^-_2(3) = K_2$ and $\NO^+_4(3) = 3 K_4$ are homogeneous. Moreover, we have $\NO^-_4(3) = \overline{T(5)}$.
These graphs are covered by Theorem~\ref{thmintro:classification}, so let $m \geq 3$. 
We have $v = \frac{1}{2} 3^{m-1} (3^m-\varepsilon)$, $k =  \frac{1}{2} 3^{m-1} (3^{m-1} - \varepsilon)$ and $\lambda = \frac{1}{2} 3^{m-2} (3^{m-1} + \varepsilon)$.
The local graph $\hc_1$ is the complement of $\NO_{2m-1}^{-\varepsilon}(3)$, and thus not in $\ep$ by Lemma~\ref{lemma:no2m+1} (note that it is not homogeneous as $m \geq 3$).

The second subconstituent $\hc_2$ has $9^{m-1} -1$ vertices and degree $d = k - \mu = 3^{2m-3}$, independently of~$\varepsilon$.
In particular, we have $|\hc_2| = 3d -1$.
Assume that it is a generalised clique cover or the complement. 
First assume that it covers $\overline{sK_t}$ for some $s,t$. 
Then $3d -1 = |\hc_2| = 2st$. 
Every vertex is adjacent to at least $(s-1)t$ other vertices, so $d \geq (s-1)t = \frac{3d-1}{2}- t$, which yields $t \geq \frac{d-1}{2}$.
However, by using the Hoffman bound (see~\cite[Proposition~1.1.7]{BRO22}), it follows that the maximal size of cliques and independent sets of $\hc$ is bounded by $3^m + 1$ in all cases.
For $m \geq 4$, this is a contradiction.
For $m = 3$, we have $t \geq 13$ by the above. 
For $\varepsilon = 1$, we use that the precise Hoffman bound for independent sets in $\hc$ is $9$ to obtain a contradiction as above. 
For $\varepsilon = -1$, the maximal independent sets in $\hc_2$ are of size~$14$ (see~\cite[Section~10.41]{BRO22}), so $t \in \{13, 14\}$, but neither value divides $st = 40$. 
Thus this case does not occur.

Now assume that $\hc_2$ is a generalised clique cover of $sK_t$.
Again, we have $2st = |\hc_2|$.
The connection matrix implies $d  = t - 1 + x + (s-1)Yt$, where $x \in \{0, t, 1, t-1\}$ is the diagonal connection and $Y \in \{0, 1\}$ is the off-diagonal connection. 
Since $\hc_2$ is connected, $Y$ must be $1$ (if $Y=0$, we must have $ s = 1$, which implies $t \geq \frac{9^{m-1}-1}{2}$, contradicting the Hoffman bound). 
Substituting $st = (3d-1)/2$ into the degree equation $d = st - 1 + x$ yields $x < 0$, a contradiction. 
Thus $\hc_2$ is not a generalised clique cover or the complement.
\end{proof}

\subsubsection{\texorpdfstring{The graphs $\NU_n(2)$}{The graphs NU_n(2)}}
Let $n \geq 3$ and let $V$ be an $n$-dimensional $\F_4$-vector space endowed with a nondegenerate Hermitian form.
We consider the additional family of rank~3 graphs $\NU_{n}(2)$ defined on the non-isotropic points of the corresponding unitary geometry (see Section~\ref{sec:geometries}).

\begin{lemma}
The minimal counterexample $\hc$ is not $\NU_n(2)$ for $ n \geq 3$.    
\end{lemma}
\leaninterfaceat{EPPAIII/Primitive/BinaryUnitaryConstituents.lean}{166}%

\begin{proof}
Assume $\hc = \NU_n(2)$ for some $n \geq 3$.
The graph $\NU_3(2) \cong 4 K_3$ is homogeneous, and $\NU_4(2) = \overline{\Sp_4(3)}$ was already considered in Lemma~\ref{lemma:polarspaces}.
Hence $n \geq 5$.
The local graph~$\hc_1$ has odd order, and contains cliques of size $2^{n-1} -1$. 
It is easily seen not to be homogeneous. 
By \cite[Section~3.1.6]{BRO22}, $\hc_2 \cong \NU_{n-1}(2)$ is a non-homogeneous rank~3 graph and thus by Lemma~\ref{lem:srg-generalised-cover-homogeneous} not a generalised clique cover. 
This is a contradiction to Hypothesis~\ref{ass:classification}.
\end{proof}

\subsubsection{Individual examples}
Finally, we consider the remaining individual examples from \cite[Theorems~11.3.2 and~11.3.3]{BRO22}. 
These are the graphs $U_4(3)$,  $\NO^+_8(2)$, $\NO_8^+(3)$, the $G_2(2)$ graph, the Conway graph on 1408 vertices, the Gewirtz graph as well as the Hoffman--Singleton graph. 
For all but the last two graphs, it can be checked from the parameters that neither subconstituent nor its complement is homogeneous or strongly regular, and that neither subconstituent is a generalised clique cover or the complement.

\begin{Example}[Hoffman--Singleton graph]
Let $H$ be the Hoff\-man--Single\-ton graph.
It has parameters $(50,7,0,1)$ and point stabilisers isomorphic to $S_7$ (see~\cite[Section~10.19]{BRO22}).
Assume that $H$ is an EPPA witness for an induced subgraph $G$ with $|G| \geq 25$.
Fix a vertex $v \in V(G)$ and consider the subconstituents $H_1$ and $H_2$ with respect to $v$.
As $|H_1| = 7$, we have $|V(G) \cap V(H_2)| \geq 17$. 
As $|V(G) \cap V(H_1)| \leq 7$, there exist vertices $x,y \in V(G) \cap V(H_2)$ with the same neighbour $n \in V(H_1)$ (note that every vertex in $H_2$ has a unique neighbour in $H_1$). 
Then $x$ and $y$ are non-adjacent as $\lambda = 0$. 
The vertex $x$ has six neighbours in $H_2$, so there are at least 10 non-neighbours of $x$ in $V(G) \cap V(H_2)$. 
Out of these, at most five are adjacent to $n$, so there exists a non-neighbour $z \in V(G) \cap V(H_2)$ of $x$ that is non-adjacent to $n$.
Now fixing $v$ and $x$, and swapping $y$ and~$z$ defines a partial automorphism of $G$ that extends to an automorphism of $H$. However, fixing $v$ and $x$ implies that $n$ is fixed, which is a contradiction as $y$ and $n$ are adjacent, whereas $z$ and $n$ are not. 
Thus $H \notin \ep$.
\end{Example}

\begin{Example}[Gewirtz graph]
Let $H$ denote the Gewirtz graph.
It has parameters $(56,10,0,2)$ and point stabilisers isomorphic to $A_6.C_2^2$ (see~\cite[Section~10.20]{BRO22}).
Assume that~$H$ is an EPPA witness for an induced subgraph~$G$ with $|G| \geq 28$.
Fix $v \in V(G)$ and consider the subconstituents~$H_1$ and $H_2$ with respect to $v$. 
We have $|V(G) \cap V(H_1)| \leq 6$ as otherwise, the point stabiliser would contain a section isomorphic to $S_7$. 
Thus $|V(G) \cap V(H_2)| \geq 21$. 
By Remark~\ref{rem:Ramsey}, $G[V(G) \cap V(H_2)]$ contains a clique or an independent set of size at least $4$. 
Fixing $v$ and one of the four vertices~$u$, and arbitrarily permuting the remaining three is thus a partial automorphism of~$G$. 
Thus $S_3$ is a section of the non-edge stabiliser $\Aut(H)_{(v,u)}$, which has order 32, a contradiction.
Thus $H \notin \ep$.
\end{Example}

\subsection{Exceptional simple socle}
The graphs in this class are described in~\cite[Section~11.3.3]{BRO22}.
The only infinite family are the collinearity graphs of the shadow geometry of $E_{6,1}(q)$ for a prime power $q$. For their precise description, we refer to \cite[Section~4.9]{BRO22}. 

\begin{lemma}\label{lemma:e61q}
The minimal counterexample~$\hc$ is not a collinearity graph of the shadow geometry of $E_{6,1}(q)$ for a prime power $q$.
\end{lemma}
\leaninterfaceat{EPPAIII/Primitive/E6Constituents.lean}{119}%

\begin{proof}
Assume the contrary. 
Then $v = \frac{(q^{12}-1)(q^9-1)}{(q^4-1)(q-1)}$ and $k = q(q^3+1)\frac{q^8-1}{q-1}$.
The local graph $\hc_1$ is the $q$-clique extension of the collinearity graph of $D_{5,5}(q)$ (see~\cite[Section 4.9.1]{BRO22}). 
Since the latter is strongly regular and easily seen not to be homogeneous, it is also not a generalised clique cover by Lemma~\ref{lem:srg-generalised-cover-homogeneous}.
Then by Corollary~\ref{cor:kappacliqueextension} and the minimality assumption, we have $\kappa(\hc_1) \leq q \kappa(D_{5,5}(q)) < q |D_{5,5}(q)| = |\hc_1|$.
As $k$ is even, it thus follows from Hypothesis~\ref{ass:classification} that $\hc_2$ is a disjoint union of cliques, as $\hc_2$ has more non-edges than edges. 
By~\cite[Proposition~1.1.12]{BRO22}, $\hc_2$ is connected. 
This is a contradiction.
\end{proof}

Concerning individual examples, we only need to consider the $G_2(4)$ graph on 416 vertices (see~\cite[Section~10.68]{BRO22}). Its local graph is the Hall--Janko graph on $100$ vertices. 
The second subconstituent has $315$ vertices and is easily seen not to be homogeneous.
By Hypothesis~\ref{ass:classification}, $\hc$ is not the $G_2(4)$ graph. 

\subsection{Sporadic simple socle}
The corresponding graphs are listed in \cite[Table~11.3]{BRO22}. 
To find candidates that satisfy the assumptions on the subconstituents in Hypothesis~\ref{ass:classification}, we inspect the parameter sets.
To check that for a given graph, neither subconstituent is a generalised clique cover or its complement, we proceed as follows: in this case, either both subconstituents are generalised clique covers or both are complements of generalised clique covers (this is quickly seen not to be the case), or the subconstituents must have different parities, and the subconstituent $S$ of even order contains a clique or an independent set of size at least $\sqrt{|S|/2}$. By Remark~\ref{rem:Ramsey},  the point stabilisers in $\Aut(\hc)$ contain a section isomorphic to the symmetric group on $\sqrt{|S|/2}$ symbols.
In the given cases, this is impossible because the point stabilisers are too small.
The remaining candidate graphs are the $M_{22}$-graph on 77 vertices as well as the Higman--Sims graph on 100 vertices.

\begin{Example}[$M_{22}$-graph]
Assume that~$\hc$ is the $M_{22}$-graph with parameters $(77,16,0,4)$ (see~\cite[Section~10.27]{BRO22}).
The subconstituent $\hc_2$ has order 60. 
It is easily verified that it is neither homogeneous nor a rank~3 graph. 
Thus $|\gc_2| \leq  30$ and $|\gc_1| \geq 8$.
The latter vertices form an independent set, so $\Aut(\hc)_{\vc}$ contains a section isomorphic to $S_8$ (see Corollary~\ref{cor:local-section}). 
Thus $|S_8| = 40320 >  11520 = |\Aut(\hc)_{\vc}|$, which is a contradiction.
\end{Example}

\begin{Example}[Higman--Sims graph]
Assume that~$\hc$ is the Higman--Sims graph with parameters $(100,22, 0, 6)$ (see~\cite[Section~10.31]{BRO22}).
The local graph $\hc_1$ is an independent set, $\hc_2$ is the $M_{22}$-graph on 77 vertices. 
By the previous example, $|\gc_2| \leq 38$, so $|\gc_1| \geq 11$.
As the vertices of $\gc_1$ form an independent set, $\Aut(\hc)_{\vc}$ contains a section isomorphic to $S_{11}$ (see Corollary~\ref{cor:local-section}). But $|S_{11}| > |\Aut(\hc)_{\vc}| = 887040$, which is a contradiction.
\end{Example}

\subsection{Affine case}\label{sec:affinecase}

We now consider primitive affine groups of rank 3 and the corresponding graphs. 
The classification of the primitive affine rank~3 groups was completed in~\cite{rk3}.
The classification theorem with the corresponding graphs is given in~\cite[Theorem 11.4.1]{BRO22}. 
The graph classes that we need to consider are the following:
\begin{enumerate}
    \item Paley graphs, Peisert graphs, and Van Lint--Schrijver graphs.\label{Paley}
    \item Graphs from groups in so-called extraspecial classes, listed in~\cite[Theorem~11.4.4]{BRO22} and~\cite[Table~11.5]{BRO22}.
    \item Graphs from groups in so-called exceptional classes. These graphs are listed in \cite[Theorem~11.4.3]{BRO22} and~\cite[Table 11.6]{BRO22}.
\end{enumerate}

The only infinite families in this list are the three families listed in \eqref{Paley}. 
Note that there are several other infinite families stemming from primitive affine rank~3 groups (see cases (A2)-(A11) in \cite[Theorem~11.4.1]{BRO22} and their description in \cite[Table~11.4]{BRO22}). 
However, all of them occurred in previous cases. 

\subsubsection{Paley graphs, Peisert graphs, and Van Lint--Schrijver graphs}
Let $q$ be a prime power with $q \equiv 1 \pmod{4}$. The
\emph{Paley graph} $P(q)$ has vertex set $\F_q$ and $a,b \in \F_q$ are adjacent if $a-b$ is a nonzero square in $\F_q$. 
Let $p \equiv 3 \pmod{4}$ be a prime number and let $q = p^{2t}$ for some $t \geq 1$. The \emph{Peisert graph} has vertex set $\F_q$ and $x,y$ are adjacent if $y-x \in \{\omega^{4i} \colon i \in \Z\} \cup \{\omega^{4i+1} \colon i \in \Z\}$, where $\omega$ denotes a primitive root of unity in $\F_q$. 
Now let $q = p^r$ be a prime power, let $e$ be an odd prime dividing $q-1$ and assume that $p$ is primitive modulo~$e$. Write $q = em+1$. 
Let $\omega$ be a primitive element of $\F_q$. 
Let $j \in \{0, \dots, e-1\}$ and set $D = \{\omega^{ie + j} \colon i \in \{0, \dots, m-1\}\}$.
The \emph{Van Lint--Schrijver graph} has vertex set $\F_q$ and $x,y \in \F_q$ are adjacent if $y-x \in D$.

\begin{lemma}\label{lemma:paleypeisert}
The minimal counterexample $\hc$ is not a Paley, Peisert, or Van Lint--Schrijver graph.
\end{lemma}
\leaninterfaceat{EPPAIII/Primitive/AffineLineCompletion.lean}{67}%

\begin{proof}
Assume that $\hc$ is a Paley graph or a Peisert graph with $q > 9$ (the graphs on $5$ and $9$ vertices are homogeneous). 
First assume $q \notin \{7^2,3^4,23^2\}$.
It is well-known that in this case, we have $\Aut(\hc) \leq \AGammaL_1(q)$ and thus $\Aut(\hc)_{\vc} \leq \GammaL_1(q)$. 
Note that $\GammaL_1(q) \cong \F_q^\times \rtimes C_r$ does not have a section isomorphic to $S_4$ as the only cyclic normal subgroup of $S_4$ is the trivial group.
By Corollary~\ref{cor:local-section}, every clique or independent set in $\gc_i$ thus has size at most $3$, for $i=1,2$. 
By Remark~\ref{rem:Ramsey}, we have $|\gc_i| \leq 17$ for $i = 1,2$, so $|\gc| \leq 35$ and thus $|\hc| \leq 70$.
The remaining small graphs are all covered by our previous results. 
For $q = 7^2$, we have $|\Aut(\hc)_{(v,w)}| = 2$ for every pair of distinct vertices $v,w \in V(\gc)$. 
As $|\gc| \geq 24$, $\gc$ contains at least five vertices with the same neighbouring relation to $v$ and $w$, on which $\Aut(\hc)_{(v,w)}$ must thus act transitively. 
This is a contradiction. 
The same argument works for $q = 23^2$. For $q = 3^4$, the stabiliser of a pair of distinct vertices has order $4$. 
We can then argue as before.

Now assume that $\hc$ is a Van Lint--Schrijver graph. 
Then $\Aut(\hc) \leq \AGammaL_1(q)$ unless~$\hc$ is in a small list of exceptions given in \cite[Table~4]{GUO24}, which are already covered by our previous results.
In the general case, we argue as before to obtain a contradiction. 
\end{proof}

\begin{Remark}
If $q \equiv 1 \pmod{8}$, then $\kappa(P(q)) < q/2$ also follows directly from \cite[Theorem~3]{Eurocomb}.
\end{Remark}

\subsubsection{Extraspecial classes}
These graphs are listed in \cite[Theorem~11.4.4 and Table~11.5]{BRO22}.
Inspection of the parameters yields that none of these graphs has a subconstituent that is homogeneous or (the complement of) a generalised clique cover.
Thus by Hypothesis~\ref{ass:classification}, none of them can be a minimal counterexample to Theorem~\ref{thmintro:classification}.

\subsubsection{Exceptional classes}
These graphs are listed in \cite[Theorem 11.4.3 and Table~11.6]{BRO22}.
Using the parameter sets as well as the descriptions of the individual graphs, only four candidates remain, in the sense that they have a subconstituent of the structure required by Hypothesis~\ref{ass:classification}: the collinearity graph of $GQ(3,5)$ on 64 vertices, the Berlekamp--Van Lint--Seidel graph on $243$ vertices, a strongly regular graph with parameters $(256,45,16,6)$ and point stabilisers isomorphic to $S_{10}$, and a graph on 2048 vertices with point stabilisers isomorphic to $M_{24}$. 
The latter two were already  excluded in Examples~\ref{ex:256} and~\ref{ex:m24}, respectively.

\begin{Example}[Collinearity graph of $GQ(3,5)$]
Assume that $\hc$ is the collinearity graph of $GQ(3,5)$, a graph on $64$ vertices (see~\cite[Section~10.24]{BRO22}).
The graph $\hc_1$ is a disjoint union of six triangles. 
The point stabilisers of $\hc$ have order 2160, which is not divisible by $32$. 
Hence $\gc_1$ neither contains an induced subgraph isomorphic to $4K_2$ nor to $3K_2 \dcup 2 K_1$.
Since $|S_3 \wr S_3| = 6^4$ does not divide $2160$, $\gc_1$ does not contain $3 K_3$. 

If $|\gc_1| \geq 9 $, there are four possible isomorphism types for $\gc_1$: $2 K_3 \dcup K_2 \dcup K_1$, $2 K_3 \dcup 3 K_1$, $2 K_3 \dcup 4 K_1$, and $K_3 \dcup K_2 \dcup 4 K_1$. 
In the first case,~$\gc_1$ contains $3 K_2 \dcup K_1$ as an induced subgraph. 
Let $w$ be its singleton vertex. 
Then $\Aut(\hc)_{(\vc,w)}$ contains $S_2 \wr S_3$, but $|\Aut(\hc)_{(\vc,w)}| = 120$ is not divisible by $|S_2 \wr S_3| = 48$, which is a contradiction.
In the second case, fixing a singleton $w$ yields that $\Aut(\hc)_{(\vc,w)}$ contains the group $(S_3 \wr S_2) \times S_2$ of order 144, which is a contradiction.
In the last two cases, $\Aut(\gc_1)$ is $(S_3 \wr S_3) \times S_4$ and $S_3 \times S_2 \times S_4$, so of order $31104$ and $288$, respectively, which do not divide $|\Aut(\hc)_{\vc}| = 2160$, a contradiction.

It follows that $|\gc_1| \leq 8$.
The second subconstituent $\hc_2$ is not homogeneous. 
Thus $\hc$ does not satisfy Hypothesis~\ref{ass:classification}, a contradiction.
\end{Example}

\begin{Example}[Berlekamp--Van Lint--Seidel graph]
Assume that $\hc$ is the Berlekamp--Van Lint--Seidel graph (see~\cite[Section~10.55]{BRO22}).
It has parameters $(243,22,1,2)$, so $\hc_1 \cong 11 K_2$.
The point stabilisers have order $15840$, which is not divisible by $2^6$. 
In particular, $\gc_1$ cannot have an induced subgraph isomorphic to $4K_2$, as otherwise the point stabiliser would have a section isomorphic to $S_2 \wr S_4$. 
For the same reason, it cannot contain an independent set of size larger than 7. 
Taking both constraints together, $\gc$ can contain at most three edges and four additional singletons, so at most 10 vertices from $\hc_1$.
As $\hc_2$ is not a rank~3 graph by \cite[Section 11.6]{BRO22}, $\hc$ does not satisfy Hypothesis~\ref{ass:classification}, a contradiction.
\end{Example}

\subsection{\texorpdfstring{Proof of Theorem~\ref{thmintro:classification}}{Proof of Classification Theorem}}
We have now assembled all ingredients to complete the proof of our main theorem:

\begin{proof}[Proof of Theorem~\ref{thmintro:classification}]
Assume that $\hc$ is a counterexample of minimal order to Theorem~\ref{thmintro:classification}. 
By the reasoning in Section~\ref{sec:red}, we may assume that $\hc$ satisfies Hypothesis~\ref{ass:classification}. 
In particular,~$\hc$ is a primitive rank~3 graph. 
The arguments in Sections~\ref{sec:wreathproduct}~--~\ref{sec:affinecase} however show that no such graph is a counterexample to Theorem~\ref{thmintro:classification}.
This contradiction concludes the proof. 
\end{proof}

\section{Concluding remarks}\label{sec:conclusion}

\subsection{EPPA obstacles}
Given a graph $H$, we call an induced subgraph $G$ of $H$ an \emph{EPPA obstacle} if it is an inclusion-minimal subgraph for which $H$ fails to be an EPPA witness. 

Because the EPPA witnesses identified in Theorem~\ref{thmintro:classification} possess a high degree of symmetry (being close to homogeneous), we are able to provide a remarkably short explicit list of their EPPA obstacles. 
It is important to note that the property of being an EPPA obstacle for $H$ is only guaranteed to be closed under the action of $\Aut(H)$. Consequently, an EPPA obstacle does not necessarily act as a forbidden induced subgraph; it is possible for one embedding of a subgraph to act as an obstacle while another embedding does not.

The EPPA obstacles of a graph $H$ can be identified using two approaches. From a model-theoretic standpoint, these obstacles correspond directly to minimal amalgamation failures within the age of the graph; a partial automorphism that fails to extend is an instance where the amalgamation of two isomorphic substructures cannot be realised within $H$. Alternatively, from a group-theoretic perspective, they arise from inclusion-minimal induced subgraphs with a partial automorphism that is not the restriction of any element of $\Aut(H)$.

The following theorem characterises the EPPA obstacles for the graphs identified in Theorem~\ref{thmintro:classification}:
\begin{figure}
    \centering
    \includegraphics{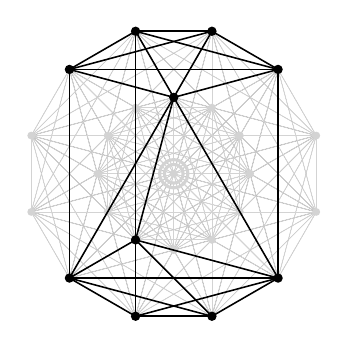}
	\caption{An obstacle for the Schläfli graph being an EPPA witness of its subgraph.}
    \label{fig:schlafli2}
\end{figure}
\begin{theorem}
  \label{thm:obstacles}
  Let $K_n - e$ denote the graph obtained from the complete graph $K_n$ by removing a single edge, and let $\overline{K_n - e}$ denote its complement (i.e., the disjoint union of a single edge and $n-2$ isolated vertices).

  \begin{enumerate}
    \item\label{item:taylorobstacle} 
    Let $H$ be a Taylor double whose natural pairs are preserved by $\Aut(H)$ and whose associated two-graph is homogeneous. Then $H$ is an EPPA witness for an induced subgraph $G$ if and only if $G$ does not contain both vertices of a natural pair and a vertex of another pair. Such a triple induces $\overline{K_3 - e}$, with the two vertices of the natural pair forming a non-edge. This includes the crown graphs $K_{n,n}$ with a perfect matching removed ($n\ge3$), the icosahedron and $J(6,3)$. The exceptional double $2K_n$ is homogeneous, so every induced subgraph has EPPA.
\leanverifiedat{EPPAIII/TwoGraphs/TaylorObstacleFull.lean}{38}%
    \item For $n\le4$, the triangular graph $T(n)$ is homogeneous, so every induced subgraph has EPPA.
\leanverifiedat{EPPAIII/Primitive/TriangularSmallHomogeneous.lean}{145}%
    For $n\ge5$, $T(n)$ is an EPPA witness for a subgraph $G$ if and only if $G$ satisfies the following two conditions:
            \begin{enumerate}
                \item $G$ does not contain $K_4 - e$ as an induced subgraph.
                \item $G$ does not contain an induced disjoint union of two triangles, one consisting of three edges of $K_n$ with a common endpoint and the other of the three edges of a triangle in $K_n$.
            \end{enumerate}
\leanverifiedat{EPPAIII/Primitive/TriangularLiteralObstacles.lean}{273}%
    \item The graph $\gridf$ is an EPPA witness of a subgraph $G$ if and only if $G$ does not contain a disjoint union of $K_2$ and a path with 2 edges as an induced subgraph.
\leanverifiedat{EPPAIII/Primitive/RookFourObstacle.lean}{172}%
    \item The Clebsch graph is an EPPA witness for a subgraph $G$ if and only if $G$ does not contain $\overline{K_5 - e}$ as an induced subgraph.
\leanverifiedat{EPPAIII/Primitive/ClebschObstacleFull.lean}{301}%
    \item The Schläfli graph is an EPPA witness for a subgraph $G$ if and only if $G$ does not contain $K_6 - e$, nor the graph depicted in Figure~\ref{fig:schlafli2}, as an induced subgraph.
\leanverifiedat{EPPAIII/Primitive/SchlafliObstacleFull.lean}{249}%
  \end{enumerate}
\end{theorem}

This structural characterisation yields an alternative approach to constructing maximal EPPA subgraphs. For a fixed graph $H$, we can construct an obstruction hypergraph $\mathcal{H} = (V(H), \mathcal{E})$, where the hyperedges in $\mathcal{E}$ are precisely the vertex sets of all EPPA obstacles in $H$. By definition, $H$ is an EPPA witness for an induced subgraph $G$ if and only if $V(G)$ contains no hyperedge from $\mathcal{E}$. Equivalently, the complement $V(H) \setminus V(G)$ must intersect every hyperedge, meaning it forms a \emph{vertex cover} (or \emph{transversal}) of the hypergraph $\mathcal{H}$. Therefore, identifying the maximal induced subgraphs for which $H$ acts as an EPPA witness is equivalent to finding the inclusion-minimal vertex covers of this obstruction hypergraph and taking their complements.

For the Taylor doubles in Theorem~\ref{thm:obstacles}, case~\ref{item:taylorobstacle}, with at least two natural pairs, the maximal induced subgraphs for which $H$ has EPPA are the full transversals and the individual natural pairs. The former give the usual switching classes; the latter are additional maximal EPPA subgraphs. For $H=2K_n$, the whole graph is the unique maximal EPPA subgraph. The families arising from the triangular, Clebsch and Schläfli graphs can similarly be viewed as ``higher-order'' generalisations of switching classes.

\section*{Acknowledgments}

David Bradley-Williams and Jan Hubi\v cka  were supported by project 25-15571S of the  Czech  Science Foundation (GA\v CR).
Sofia Brenner was partly supported by a postdoctoral fellowship from the German Academic Exchange Service (DAAD). 
David Bradley-Williams was also supported by a project that has received funding from the European Union (Project POCOCOP, ERC Synergy Grant No.~101071674). Views and opinions expressed are however those of the authors only and do not necessarily reflect those of the European Union or the European Research Council Executive Agency. Neither the European Union nor the granting authority can be held responsible for them.

\section*{Formal verification}
Parts of the arguments, including a conditional form of the main
classification theorem, have been formalised in Lean~4. This verification
is \emph{relative to} the published classification of finite rank~3
permutation groups~\cite{BRO22,rk3}, Gardiner's classification of finite
homogeneous graphs~\cite{Gardiner}, the required published
recognition and identification results, and explicit finite computational
checks described in Section~\ref{sec:computer}. These external inputs are formulated as hypotheses
within the Lean development. The external finite computational checks
used as hypotheses in the classification are not themselves certified
by Lean; the development also includes finite identities checked
directly by Lean.
The accompanying repository~\cite{EPPAIIILean2026} contains the formal
statements and their hypotheses, the specified Lean version and Mathlib
revision, automated build and axiom checks, and the computational tools.

The margin annotations link to the corresponding formal
statements and their verification status:
\textcolor{green!45!black}{\textsf{Lean\,\ensuremath{\checkmark}}}
means the linked statement has a Lean-checked proof under its explicit
hypotheses, \textcolor{green!55!black}{\textsf{Lean\,rel.}} marks a
verified related or conditional statement, and
\textcolor{orange!70!black}{\textsf{Lean\,part}} marks a formalised
component only. Each link targets a declaration in the cited
repository revision.

\section*{Use of AI tools}
The mathematical results of this paper were developed by the authors in work
beginning in late 2024 and continuing through 2026. The original computational
EPPA checker and the computational verification carried out in 2026 were
designed and implemented manually by the authors.

In May 2026, Google's Gemini 3.1 Pro and, following its release on 19 May,
Gemini 3.5 Flash were used to audit arguments and to cross-check the
computational verification of the main theorem. In particular, they assisted
in producing a script comparing the EPPA witnesses found using the AllTrans
catalogue of vertex-transitive graphs~\cite{HoltRoyle2020,RoyleHoltAllTrans2020}
with the classification in the main theorem, in identifying sporadic examples,
and in preparing a computationally checked table of strongly regular graph
parameters.

Gemini 3.1 Pro and Gemini 3.5 Flash were also used to prepare vertex layouts
for figures in May 2026. Some of these layouts were revised in November 2026
using Gemini 4 Carbon.

Later in 2026, OpenAI's GPT-5.5 and GPT-6, GPT-6.1 and GPT-6.2 models (including Sol and Astra)
were used to develop Lean formalizations of parts of the paper and to suggest
corrections. GPT-6 was also used to implement an independent EPPA checker,
whose results were cross-checked against the authors' original implementation.
GPT-6.2 also assisted in preparing the catalogue and research tools distributed
with the arXiv ancillary files.

All AI-generated suggestions were evaluated by the authors. Corrections and
other AI-assisted material included in the manuscript were verified and
incorporated manually by the authors, who take full responsibility for the
results and presentation.
\bibliographystyle{plain}
\bibliography{small_eppa_witnesses}
\end{document}